\documentclass[11pt,reqno]{amsart}
\usepackage{amsmath, amsthm, amssymb, setspace, graphics,  graphicx}
\usepackage[all]{xy}
\usepackage{url}

\usepackage{geometry}
\usepackage[breaklinks,hyperindex,hidelinks]{hyperref}

\newcommand{\tQ}{\tilde{\mathcal Q}}

\newcommand{\tP}{\tilde{\mathcal P}}

\newcommand{\lla}{\langle\!\langle}
\newcommand{\rra}{\rangle\!\rangle}
\newcommand{\Blla}{\Bigl\langle\!\!\!\Bigl\langle}
\newcommand{\Brra}{\Bigr\rangle\!\!\!\Bigr\rangle}
\newcommand{\Llla}{\left\langle\!\!\!\left\langle}
\newcommand{\Rrra}{\right\rangle\!\!\!\right\rangle}

\newcommand{\ocI}{\overline{\mathcal{I}}}

\usepackage{tensor}

\usepackage{mathrsfs}
\DeclareSymbolFontAlphabet{\mathrsfs}{rsfs}
\usepackage[mathscr]{eucal}

\def\sH{{\mathscr H}}

\def\sspan{{\mathrm{Span}}}

\newtheorem{dummy}{}[section]
\newtheorem{theorem}[dummy]{Theorem}
\newtheorem{proposition}[dummy]{Proposition}
\newtheorem{lemma}[dummy]{Lemma}
\newtheorem{corollary}[dummy]{Corollary}

\theoremstyle{definition}
\newtheorem{definition}[dummy]{Definition}

\newtheorem{remark}[dummy]{Remark}

\newcommand{\LG}{\mathrm{LG}}
\newcommand{\CY}{\mathrm{CY}}

\newcommand{\Cont}{\mathrm{Cont}}
\newcommand{\cO}{\mathcal{O}}
\newcommand{\q}{\mathfrak{q}}
\newcommand{\e}{{\varphi}}
\newcommand{\be}{\bar{\e}}

\newcommand{\red}{\mathrm{red}}
\newcommand{\eff}{\mathrm{eff}}
\newcommand{\st}{\mathrm{st}}

\newcommand{\bP}{\mathbb{P}}
\newcommand{\bQ}{\mathbb Q}

\newcommand{\CC}{\mathbb C}
\newcommand{\ZZ}{\mathbb Z}

\renewcommand{\t}{\mathtt s}

\newcommand{\Kcal}{\mathcal K}
\newcommand{\M}{\overline{\mathcal M}}
\newcommand{\A}{\mathcal A}

\newcommand{\PP}{\mathcal P}
\newcommand{\QQ}{\mathcal Q}
\newcommand{\X}{\mathcal X}
\newcommand{\Y}{\mathcal Y}
\newcommand{\Z}{\mathcal Z}

\newcommand{\sR}{\mathrsfs R}
\newcommand{\sU}{\mathrsfs U}
\newcommand{\fP}{\mathfrak P}
\newcommand{\zero}{\mathbf{0}}

\newcommand{\Aut}{\operatorname{Aut}}

\newcommand{\pt}{\mathrm{pt}}

\newcommand{\Res}{\operatorname{Res}}

\newcommand{\ev}{{\rm ev}}

\usepackage{array}
\newcolumntype{C}[1]{>{\centering\arraybackslash$}m{#1}<{$}}
\newlength{\mycolwd}
\newlength{\mycolwdm}
\newlength{\mycolwda}
\newlength{\mycolwdb}
\newlength{\mycolwdc}
\newlength{\mycolwdd}
\newlength{\mycolwddd}
\newlength{\mycolwddc}
\def\vir{{\rm vir}}

\begin{document}

	\title[All Genus LG/CY for quintics]{All Genus Landau--Ginzburg/Calabi--Yau Correspondence for Quintic 3-Folds}
	\author{Shuai Guo, Felix Janda and Yongbin Ruan}
        \begin{abstract}
     We prove the polynomial form of the Landau--Ginzburg/Calabi--Yau
          correspondence for quintic threefolds. For every $g\geq 2$, the normalized
          Gromov--Witten and Fan--Jarvis--Ruan--Witten potentials are evaluations
          of the same polynomial $P_g$ in five generators determined by genus-zero
          B-model data. Using localization for the logarithmic gauged linear sigma
          model, we identify the contributions of the two theories graph by graph
          in a polynomial ring on nine generators. We then use the holomorphic
          anomaly equations to show that the four extra generators cancel in the
          non-equivariant limit of the full graph sum.
        \end{abstract}

	\addtocontents{toc}{\protect\setcounter{tocdepth}{1}}

	\maketitle
	{\linespread{0.93}\selectfont\tableofcontents}

	\section{Introduction}

More than thirty years ago, a far-reaching
correspondence was proposed to connect two areas of physics, the
Landau--Ginzburg (LG) model and Calabi--Yau (CY) geometry~\cite{VW89, Wi93}.
Roughly speaking, it means that the geometry of certain Calabi--Yau
spaces can be understood via the LG model.
Here, the CY side is interpreted as a Calabi--Yau complete
intersection in a GIT quotient,
such as the famous quintic threefold $X_W\subset\bP^4$, defined by the vanishing of a single homogeneous polynomial of degree
five
\[
W = x^5_1+x^5_2+x^5_3+x^5_4+x^5_5.
\]
 {The above Fermat-type quintic polynomial appears naturally in another
context, namely in the Landau--Ginzburg (LG) singularity model.
Here $W$ is viewed as a holomorphic function on $\CC^5$.
In this context, CY manifolds are considered from the point of view of
Gromov--Witten (GW) theory, while LG models are interpreted in terms of
Fan--Jarvis--Ruan--Witten (FJRW) theory}.
For the quintic, we consider the LG model $(W,\langle J\rangle)$, where
$J=\exp(2\pi i/5)$ acts diagonally on $\CC^5$.

Two formulations of the Landau--Ginzburg/Calabi--Yau (LG/CY) correspondence
have been proposed.
The first,
proposed by Ruan~\cite{Ruan12}, relates the total descendant potentials
by Givental's quantization of the genus-zero symplectic transformation
(see \cite[Conjecture~3.2.1(2)]{ChRu10} for the quintic and
\cite[Theorem~3.3]{GuRo19b} for the genus-one case).
The second, the \emph{polynomial formulation}, is motivated by
the holomorphic limits of the B-model propagators at the large-radius
and Gepner points~\cite{BCOV94,HKQ09}.
For every $g>1$, it predicts that the normalized GW and FJRW
primary potentials are evaluations of
the same polynomial in a fixed finite set of generators.
The two formulations are expected to be equivalent.

In this paper, we prove the \emph{polynomial formulation} of the
LG/CY correspondence for quintic threefolds.
To describe the generators,
recall that for $\bullet=\CY$ or $\LG$ the genus-zero
theory is encoded in the
$I$-function $I^\CY(q,z)$ or $I^\LG(t,z)$. We write
\begin{equation}\label{eq:intro-I-function}
z^{-1}I^\bullet(z)=\sum_{j=0}^3 I_j^\bullet z^{-j}\phi_j.
\end{equation}
We use the ambient basis $\phi_j=H^j$ on the CY side and the
narrow basis $\phi_j=1_{J^{j+1}}$ on the LG side, where $H$ is the
hyperplane class.

For $g>1$, let $F_g^\bullet$ denote the
genus-$g$ primary potential at the non-equivariant mirror point
determined by $I^\bullet$.
The GW series $F_g^\CY$ for $X_W$ converges near $q=0$~\cite{GJR18P,CGL21},
and the FJRW series $F_g^\LG$ for $(W,\langle J\rangle)$
converges near $t=0$~\cite[Sect.~5.3]{CGYZ26}.

The genus-two calculation in~\cite{GJR17P} illustrates how the periods
$I_j^\CY$ enter the higher-genus theory.
Finite generation on the CY side was proved
in~\cite[Theorem~1.4]{GJR18P} and~\cite[Theorem~1]{CGL21}.
To compare the GW and FJRW potentials, we return to the
localization formula used in genus two, which applies to both theories.
For $g>1$, we write the CY potential as
\begin{align}
	\left(\frac{L^\CY}{I_0^\CY}\right)^{2g-2} F_g^\CY
	=P_g^\CY(\X_1,\X_2,\X_3,\Y,\PP,\QQ,\tP,\tQ,L),
\end{align}
where $P_g^\CY$ is a polynomial
in nine generators, each an explicit holomorphic function.
We write $\Y^\bullet=\Y_1^\bullet$ and suppress the superscript
$\bullet$ on $L^\bullet$ when the theory is clear.

In our genus-two calculation~\cite{GJR17P},
the terms involving the four extra generators $\PP,\QQ,\tP,\tQ$
canceled in the sum over localization graphs.
We show that this cancellation holds for every $g>1$
and that the same polynomial in the remaining five gives both normalized
potentials.

\begin{theorem} \phantomsection\label{mainthm}
	\begin{description}
		\item[(I)] For $\bullet=\CY$ or $\LG$, there exist five generators
		$\X_1^\bullet,\allowbreak \X_2^\bullet,\allowbreak \X_3^\bullet,\allowbreak \Y_1^\bullet,\allowbreak L^\bullet$ in which the normalized genus-$g$ potential is polynomial for every $g>1$. More precisely,
		\[
		  \left(\frac{L^\bullet}{I_0^\bullet}\right)^{2g-2} F_g^\bullet
		  =P_g^\bullet(\X_1^\bullet,\X_2^\bullet,\X_3^\bullet,\Y_1^\bullet,L^\bullet),
		  \qquad g>1.
		\]
		Here $L^\bullet$ is algebraic, and the other four generators are obtained
		from the genus-zero B-model periods and their derivatives
		(Definition~\ref{def:generators}).

		\item[(II)] Under the identification of generators
		\[ \qquad
		  \X_1^\LG\leftrightarrow\X_1^\CY,\quad
		  \X_2^\LG\leftrightarrow\X_2^\CY,\quad
		  \X_3^\LG\leftrightarrow\X_3^\CY,\quad
		  \Y_1^\LG\leftrightarrow\Y_1^\CY,\quad
		   {L^\LG\leftrightarrow L^\CY,}
		\]
		the two polynomials in \textup{(I)} agree for all $g>1$,
		\begin{equation}
		  P_g^\LG=P_g^\CY.
		\end{equation}
	\end{description}
\end{theorem}

We evaluate the common polynomial $P_g$ using the periods near
the large-radius point on the CY side and near the Gepner point on the LG side.

\subsection{Localization formula}

This article is part of our program to use the moduli spaces of the
logarithmic gauged linear sigma model (log GLSM)
\cite{CJRS22, CJR21, CJR-tropical, CJR22P, CJR-localization}
to compute higher-genus GW and FJRW invariants.
The log compactification of the GLSM
moduli space introduced in~\cite{CJR21} admits a reduced virtual cycle.
For the quintic threefold and its FJRW dual, the log GLSM moduli spaces
also admit a $\CC^*$-action. Localization expresses the invariants of
both theories as sums over decorated graphs.
We group these graphs by their stabilization. The vertices over $0$
carry $\t$-twisted invariants, and those over $\infty$ carry
\emph{effective invariants}~\cite{CJR22P}.

In~\cite{GJR18P} we proved finite generation
by a different method. A comparison of the reduced and canonical
virtual cycles allowed us to use the formal quintic, at the cost of
introducing many new effective invariants.
Here we work directly with the reduced virtual cycles in both theories.
The localization formula involves four extra generators
$\PP,\QQ,\tP,\tQ$ in addition to the five in Theorem~\ref{mainthm}.
With these generators we can compare the two theories before
summing over graphs.

At the vertices over $0$ we use Givental--Teleman reconstruction
to compare the twisted ancestor correlators.
This reduces the comparison to matching the quantum products
and the $R$-matrices.
The key geometric observation is that the effective invariants at $\infty$
on the two sides are related by the fifth-root comparison of
Sect.~\ref{sec:geo:lgcy} (Corollary~\ref{cor:match-Omega-eff}).
The specialized $S$-matrices at the flags over $\infty$ supply
precisely the factors needed to normalize the effective vertex contributions.
We can therefore compare the two graph sums without computing the
effective invariants explicitly.

We show that for each unmarked decorated stable graph
of genus $g\ge2$, the normalized CY and LG
contributions are evaluations of the same polynomial in nine formal generators.
We sum these polynomials over all graphs and take the constant term in
the equivariant parameter $\t$ to obtain the common polynomial $P_g$.

We then use the holomorphic anomaly equations for the full localization theory
to prove that the genus-two cancellation
holds in $P_g$ for every $g\ge2$.

\subsection{Equivariant LG/CY correspondence}

To compare the twisted theories at the vertices over $0$, we use
all nine generators and the same equivariant parameter $\t$ on both sides.
The parameter denoted by $t$ in~\cite{GJR17P} is $5\t$ here.
The twisted $I$-functions for GW theory on $\bP^4$ and for FJRW theory are
\begin{align}  \label{eq:twistedIfunction1}
	I^{\CY,\t}(q,z):=&\ z\sum_{d\geq 0} q^{\frac{H-\t}{z}+d}\frac{\prod_{k=1}^{5d}(5 H+kz -5\t)}{\prod_{k=1}^d (H+kz)^5} =  \sum_k  I^{\CY,\t}_k(q)  z^{1-k},
	\\ \label{eq:twistedIfunction2}
	I^{\LG,\t}(t,z):=&\    -\frac{z}{5}  \,  \sum_{a\geq 0}\frac{t^{ a+1}}{a!z^a}\!\!\!\prod_{\substack{0< k<\frac{a+1}{5} \\ \langle k \rangle = \langle \frac{a+1}{5}\rangle}} \!\! (kz - \t)^5 \phi_{\frac{a+1}{5}}  =\sum_k  I^{\LG,\t}_k(t)  z^{1-k}.
\end{align}
Here $\langle k\rangle$ denotes the fractional part of $k$.
In the twisted LG theory we use fractional sector labels in place of
the integer labels above. Thus $\phi_{m/5}$ denotes the sector of
$J^m$, with the index taken modulo one, and $\phi_{1/5}$ is the unit.

For $\bullet=\CY$ or $\LG$, we use the nine generators
\begin{align}\label{eq:intro-generators}
	\mathcal S^\bullet:=\bigl\{\X^\bullet_1, \X^\bullet_2, \X^\bullet_3, \Y^\bullet, \PP^\bullet, \QQ^\bullet, \tP^\bullet, \tQ^\bullet, L^\bullet\bigr\}
\end{align}
defined in terms of $L^\bullet$ and the coefficients of the twisted
$I$-functions and their derivatives. See Sect.~\ref{sec:twisted-LGCY} for their definitions.

The edges joining vertices over $0$ and $\infty$ give rise to three types of insertions.
For $2g-2+n>0$ and $(\delta_i,a_i)\in\{(1,0),(2,0),(1,1)\}$ for each $i$, set
\begin{align*}
	F^{\CY,\t}_{g,\vec \delta,\vec a} &:= \Llla \prod_{i=1}^n \frac{H^{4-a_i}}{(5\t-5H)(\frac{5\t-5H}{\delta_i} - \psi_i)} \Rrra^{\CY,\t}_{g,n}, \\
	F^{\LG,\t}_{g,\vec\delta,\vec a}
	&:= \Llla\prod_{i=1}^n
	\frac{5^{a_i}(5\t)^{\delta_i-1}\phi_{1-\delta_i/5}}
	     {\delta_i(\frac{5\t}{\delta_i}-\psi_i)^{1+a_i}}
	\Rrra^{\LG,\t}_{g,n}.
\end{align*}
Here the double brackets denote twisted descendant correlators at the mirror point
determined by $I^{\bullet,\t}$. For $n=0$, we recover the unmarked potential
$F^{\bullet,\t}_{g,\varnothing,\varnothing}=F_g^{\bullet,\t}$.
Write $|\vec\delta|=\sum_{i=1}^n\delta_i$ and set $t=q^{-1/5}$ on the CY side.

\begin{theorem} \phantomsection\label{mainthm1}
	\begin{description}
		\item[(I)] For $\bullet=\CY$ or $\LG$, the graph formula for the twisted theory
		gives a polynomial $P^{\bullet,\t}_{g,\vec\delta,\vec a}$ in the nine
		generators over $\mathbb Q(\t)$ such that
		\begin{equation}
		  \left(\frac{L^\bullet}{I_0^\bullet}\right)^{2g-2+n}
		  \left(\frac{L^\bullet}{t}\right)^{|\vec\delta|}
		  F^{\bullet,\t}_{g,\vec\delta,\vec a}
		  =P^{\bullet,\t}_{g,\vec\delta,\vec a}\bigl(\mathcal S^\bullet\bigr).
		\end{equation}

		\item[(II)] Under the termwise identification of the generators
		$\mathcal S^\CY$ and $\mathcal S^\LG$ in~\eqref{eq:intro-generators}, we have
		\[
		  P^{\CY,\t}_{g,\vec\delta,\vec a}=P^{\LG,\t}_{g,\vec\delta,\vec a}.
		\]

		\item[(III)] For $g>1$, the primary potentials are given by
		\[
		  F_g^\bullet=\lim_{\t\to0}\sum_\Gamma F_\Gamma^\bullet,
		\]
		where the sum runs over isomorphism classes of unmarked decorated stable
		graphs $\Gamma$ of genus $g$ and
		\[
		  F_\Gamma^\bullet
		  =\frac{1}{|\Aut(\Gamma)|}\,\mathrm{Contr}_\Gamma
		  \left(
		    \bigotimes_{v\in V_0(\Gamma)}
		      F^{\bullet,\t}_{g_v,\vec\delta_v,\vec a_v}
		    \otimes
		    \bigotimes_{v\in V_\infty(\Gamma)}
		      F^{\bullet,\infty}_{g_v,\vec\delta_v,\vec a_v}
		  \right).
		\]
		Here $F^{\bullet,\infty}$ denotes the effective vertex contribution
		including the forgotten $J$-insertions, and $\mathrm{Contr}_\Gamma$
		denotes contraction with the edge coefficients of Sect.~\ref{sec:graphwise-polynomial},
		summed over the flag labels $a_f$.
		The graph consisting of a single vertex over $0$ contributes $F_g^{\bullet,\t}$.

		\item[(IV)] For each graph $\Gamma$ in \textup{(III)}, the normalized contributions
		\[
		  \left(\frac{L^\bullet}{I_0^\bullet}\right)^{2g-2} F_\Gamma^\bullet
		\]
		are evaluations of the same polynomial in the nine formal generators
		over $\mathbb Q(\t)$. The constant term in $\t$ of the sum of these
		polynomials is $P_g$ of Theorem~\ref{mainthm} and is independent of
		$\PP,\QQ,\tP,\tQ$.
	\end{description}
\end{theorem}

\medskip
\noindent\textit{Related work.} There have been extensive works in the literature on the
LG/CY correspondence. Here is a partial list:
\begin{enumerate}
	\item The \emph{cohomological LG/CY correspondence} (the isomorphism
	of state spaces) has been proved in full generality by Chiodo--Ruan
	\cite{ChRu10}.
	\item Chiodo--Ruan~\cite{ChRu10} proved the genus-zero LG/CY
	correspondence for the quintic threefold (see also
	Ross--Ruan~\cite{RoRu17}). For Fermat Calabi--Yau orbifolds,
	see Chiodo--Iritani--Ruan~\cite{CIR14}. The case $G=G_{\mathrm{max}}$
	was treated by Iritani--Milanov--Ruan--Shen~\cite{IMRS16P} and
	the case $G=SL$ by Lee--Priddis--Shoemaker~\cite{LPS16}.

	\item There are various generalizations due to Clader \cite{Cl17},
	Acosta \cite{Ac14P}, Schaug \cite{SchaugT} and Silversmith
	\cite{Si16P}.
	\item Krawitz--Shen~\cite{KrSh11P} proved the first all-genus
	result for quotients of elliptic curves.
	For the maximal quotients of Fermat Calabi--Yau hypersurfaces,
	Iritani--Milanov--Ruan--Shen~\cite[Theorem~7.9]{IMRS16P} proved the
	all-genus LG/CY correspondence. After analytic continuation, the GW and
	FJRW generating functions are related by Givental's quantization of a
	symplectic transformation.
	The genus-one LG/CY correspondence
	for the quintic threefold was established by Guo--Ross~\cite{GuRo19b}.
		For higher-genus FJRW invariants of a Fermat cubic, see Li--Shen--Zhou~\cite{LSZ23}.
\end{enumerate}

\medskip
\noindent\textit{Organization of the paper.}
In Sect.~2 we review the log GLSM for both GW and FJRW theories.
Sect.~\ref{sec:localization} expresses the localization formula as a sum over decorated stable graphs.
Sect.~\ref{sec:twisted-LGCY} establishes the twisted ancestor correspondence, and
Sect.~\ref{sec:min-graphs} compares the effective vertices and their
incident flags
to identify the two graph sums term by term. Sect.~\ref{sec:independence} derives the holomorphic anomaly equations, proves independence of
the four extra generators and completes the proof of Theorem~\ref{mainthm}.

	\subsection*{Acknowledgments}

	The second and third authors wish to thank Qile Chen for the
	collaborations to develop the theory of log GLSM, which serves as the
	geometric foundation of the current article.
        The authors would also like to thank Yefeng Shen for helpful discussions.

	The three of us wish to thank the Institute for Advanced Study in Mathematics
	of Zhejiang University for its stimulating environment where major steps for this
	project were performed.
        The first author is supported by NSFC grant~12225101.
        The second author is partially supported by NSF grants DMS-1638352, DMS-1901748/DMS-2054830 and DMS-2239320/DMS-2422291.
        The third author is supported by NSFC grant~12531003.

        \subsection*{AI disclosure}
        Over the past few years, the authors have presented the main
        result in talks at several venues. The mathematical ideas behind the proof
        are entirely their own. AI tools were used to check the manuscript for
        errors and to polish the language.

	\section{Geometric Background}

	In this section, we discuss background material related to
	Gromov--Witten theory, FJRW theory and log GLSM.
	We start by reviewing the definitions of Gromov--Witten and FJRW
	theory of quintic threefolds Sect.~\ref{sec:geo:review}.
	Then, in Sect.~\ref{sec:geo:glsm}, we discuss how they are related
	via GLSM wall-crossing.
	In Sect.~\ref{sec:geo:twisted}, we discuss the related but more
	computable twisted theories.
	After that, in Sect.~\ref{sec:geo:log-glsm}, we review the
	logarithmic compactification of the GLSM, which becomes useful through
	its localization formula that we discuss in
	Sect.~\ref{sec:geo:localization}.

	Most discussions in this section naturally generalize to arbitrary
	hypersurfaces in ordinary projective space.

	\subsection{Gromov--Witten and FJRW theory of quintics}
	\label{sec:geo:review}

	Let $F_5$ be a quintic polynomial in $5$ variables
	$x_0, \dotsc, x_4$ whose zero locus is a smooth quintic hypersurface
	$X_5$ in $\bP^4$.
	The Gromov--Witten theory of $X_5$ takes place on the moduli space
	$\M_{g, n}(X_5, d)$ of genus-$g$, $n$-marked, degree-$d$ stable maps
	$f\colon C \to X_5$ to $X_5 \subset \bP^4$.
	The virtual fundamental class of \cite{BeFa97}
	\begin{equation*}
		[\M_{g, n}(X_5, d)]^\vir \in H_{2n}(\M_{g, n}(X_5, d)).
	\end{equation*}
	takes a central role in the definition of Gromov--Witten invariants.
	Finally, for the $i$th marking $p_i$, there is an evaluation map
	$\ev_i\colon \M_{g, n}(X_5, d) \to X_5$, $f \mapsto f(p_i)$, and a
	(descendant) cotangent line class $\psi_i \in H^2(\M_{g, n}(X_5, d))$,
	so that we can define the Gromov--Witten invariants
	\begin{equation*}
		\langle \tau_{a_1}(\phi_1), \dotsc, \tau_{a_n}(\phi_n)\rangle_{g, n, d}^\CY
		:= \int_{[\M_{g, n}(X_5, d)]^\vir} \prod_{i = 1}^n \psi_i^{a_i} \ev_i^*(\phi_i)
	\end{equation*}
	for any classes $\phi_1, \dotsc, \phi_n$ in the state space
	$\sH^{\CY+} := H^*(X_5)$.
	The pairing on $\sH^{\CY+}$ is the Poincar\'e pairing.
	We define the GW cohomological field theory (CohFT) by
	\begin{equation*}
		\Omega^\CY_{g, n}(\phi_1, \dotsc, \phi_n)
		= \sum_{d \ge 0} q^d \st_*\left(\prod_{i = 1}^n \ev_i^*(\phi_i) \cap [\M_{g, n}(X_5, d)]^\vir\right),
	\end{equation*}
	where $q$ is a formal variable, and where
	$\st\colon \M_{g, n}(X_5, d) \to \M_{g, n}$ is the forgetful map to the
	moduli space of curves.
	In this paper, we will restrict ourselves mostly to the case that the
	$\phi_i$ are ambient cohomology classes, or in other words, lie in the
	image of $\sH^\CY := H^*(\bP^4) \to H^*(X_5)$, and hence can be
	written in terms of powers of the hyperplane class $H$.

	FJRW invariants of $F_5$ are defined in a very different way.
	The target geometry is the singularity in affine space defined by
	$W\colon \CC^5 \to \CC$.
	The FJRW moduli space is the moduli space $\M_{g, \vec m}^{1/5}$ of
	$5$-spin curves
	$(\mathcal C, p\colon \mathcal L^{\otimes 5} \xrightarrow{\cong}
	\omega_{\mathcal C}^{\log})$ with monodromy of the spin structure
	$\mathcal L$ at the $i$th marking given by $\exp(2\pi\mathrm{i}m_i/5)$ for
	$m_i \in \{0, \dotsc, 4\}$.
	The choice of monodromy will play a role similar to the insertions in
	GW theory.
	The $i$th marking is called \emph{broad} if $m_i = 0$, and
	\emph{narrow} otherwise.
	In practice, we will restrict ourselves mostly to the case that all
	markings are narrow.
	We furthermore impose the congruence condition
	\begin{equation}
		\label{eq:modr}
		\sum_i m_i = 2g - 2 + n \pmod{5},
	\end{equation}
	since otherwise $\M_{g, \vec m}^{1/5}$ is empty.

	There is an analogue of the virtual class for FJRW theory (often
	called Witten's $5$-spin class)
	\begin{equation*}
		[\M_{g, \vec m}^{1/5}]^\vir \in H_{2(5d+n+2-2g)}(\M_{g, \vec m}^{1/5}),
	\end{equation*}
	where $d = \frac{2g - 2 + n - \sum_i m_i}5$.
	There are several definitions of Witten's $5$-spin class \cite{PoVa01,
		FJR08} in full generality (see also the discussion in
	\cite[Sect.~0.6]{PPZ15}).
	In this paper, we concentrate on the narrow case ($m_i \mathrel{\ne} 0$ for all
	$i$), which is the subject of the constructions \cite{CLL15, CJRS22}.
	We then define FJRW correlators via
	\begin{equation*}
		\langle \tau_{a_1}(\phi_{\frac{m_1}5}), \dotsc, \tau_{a_n}(\phi_{\frac{m_n}5})\rangle_{g, n}^\LG
		:= 5^{2 - 2g} \int_{[\M_{g, \vec m}^{1/5}]^\vir} \prod_{i = 1}^n \psi_i^{a_i},
	\end{equation*}
	where $\phi_{\frac 15}, \dotsc, \phi_{\frac 45}$ are formal
	symbols, and where $\psi_i$ are the cotangent line classes pulled back
	from the moduli of stable curves.\footnote{The pre-factor $5^{2 - 2g}$ in the definition of the FJRW
		correlators agrees with the conventions of \cite[Sect.~2.2]{GuRo19b},
		and differs from the one appearing in \cite{PoVa01}.}
	We define $\sH^{\LG, \mathrm{nar}}$ to be the span of
	$\phi_{\frac 15}, \dotsc, \phi_{\frac 45}$.
	The narrow part of the FJRW CohFT is defined via
	\begin{equation*}
		\Omega^\LG_{g, n}(\phi_{\frac{m_1}5}, \dotsc, \phi_{\frac{m_n}5})
		= 5^{2 - 2g} \st_* [\M_{g, \vec m}^{1/5}]^\vir,
	\end{equation*}
	where $\st\colon \M_{g, \vec m}^{1/5} \to \M_{g, n}$ denotes the
	forgetful morphism.
	(The right hand side is defined to vanish unless the congruence
	condition \eqref{eq:modr} is satisfied.)

	\subsection{The gauged linear sigma model}
	\label{sec:geo:glsm}

	The gauged linear sigma model (GLSM) leads to definitions of GW and
	FJRW invariants of $X_5$ that are much more similar to each other than
	the ones given above.

	The GLSM target associated to each theory is a GIT quotient $X^{\CY/\LG}$
	associated to the stack quotient $[\CC^{5 + 1}/\CC^*]$ with respect to
	the $\CC^*$-action
	\begin{equation*}
		\lambda . (x_0, \dotsc, x_4, p) = (\lambda x_0, \dotsc, \lambda x_4, \lambda^{-5} p).
	\end{equation*}
	The GIT quotient $X^\CY$ corresponding to the GW chamber is defined by
	the condition $(x_0, \dotsc, x_4) \neq 0$.
	More explicitly, the quotient $X^\CY$ is the total space of the line
	bundle $\cO(-5)$ on $\bP^4$.
	The semistable locus in the other chamber is defined by the condition
	$p \neq 0$, and so $X^\LG \cong [\CC^5/\ZZ_5]$.
	In addition, for each chamber, there is a regular function
	$W\colon X^{\CY/\LG} \to \CC$, called the \emph{superpotential}, which
	is defined by the $\CC^*$-invariant polynomial
	\begin{equation*}
		W(x_0, \dotsc, x_4, p) = p F_5(x_0, \dotsc, x_4).
	\end{equation*}
	We recover $X_5$ (embedded into the zero section of $X^\CY$) as the
	critical locus $\{dW = 0\}$ of $W$ on $X^\CY$.
	On the other hand, the critical locus of $W$ on $X^\LG$ is just the
	origin $B\ZZ_5 \subset [\CC^5/\ZZ_5]$.

	The GLSM moduli space corresponding to each chamber is closely related
	to the moduli of stable maps to $X^{\CY/\LG}$.
	The notion of map is twisted using the logarithmic dualizing sheaf in
	a way prescribed by the additional data of an $\CC^*$-action on the
	target $X^{\CY/\LG}$.
	In both cases, the action is the weight-one scaling action on $p$.
	The action is captured by the stack quotient
	$\fP^{\CY/\LG, \circ} = [X^{\CY/\LG} / \CC^*]$ with its natural map to
	$B\CC^*_\omega = B\CC^*$.

	For the GW chamber, the GLSM moduli space
	$\sR_{g, n}(\fP^{\CY, \circ}, d)$ is known as the moduli space of
	stable maps with $p$-fields \cite{ChLi12}.
	An object in this moduli space is a marked curve $C$ together with a
	map $f\colon C \to \bP^4$ of degree $d$ and a section
	$p \in H^0(\omega_C \otimes f^* \cO(-5))$.
	On the other hand, for the FJRW chamber, the moduli space
	$\sR_{g, \vec m}(\fP^{\LG, \circ})$ is known as the moduli space of
	spin curves with fields \cite{CLL15}.
	An object in this moduli space is a marked twisted curve $\mathcal C$
	together with a spin structure
	$\mathcal L^{\otimes 5} \xrightarrow{\cong} \omega_{\mathcal
		C}^{\log}$ with monodromy vector $\vec m$ and sections
	$(x_0, \dotsc, x_4) \in H^0(\mathcal L^{\oplus 5})$ that
	vanishes at all broad markings.

	Both GLSM moduli spaces admit canonical perfect obstruction theories
	and virtual classes $[\sR_{g, n}(\fP^{\CY, \circ}, d)]^\vir$,
	$[\sR_{g, \vec m}(\fP^{\LG, \circ})]^\vir$.
	Both GLSM targets are non-compact, and therefore in most cases, the
	GLSM moduli spaces are non-compact.
	The theory of cosection localized virtual classes \cite{KiLi13} makes
	it possible to define GLSM invariants despite the non-compactness.
	The derivatives of the superpotential may be used to define a
	cosection $\sigma$ of the obstruction sheaf, and a resulting cosection
	localized virtual class
	$[\sR_{g, n}(\fP^{\CY, \circ}, d)]^\vir_\sigma$,
	$[\sR_{g, \vec m}(\fP^{\LG, \circ})]^\vir_\sigma$ that is supported
	on the compact critical locus
	$\sR_{g, n}(\fP^{\CY, \circ}, d)(\sigma)$, or
	$\sR_{g, \vec m}(\fP^{\LG, \circ})(\sigma)$, respectively.
	Explicitly, $\sR_{g, n}(\fP^{\CY, \circ}, d)(\sigma)$ is the moduli
	of stable maps into $X_5$, and
	$\sR_{g, \vec m}(\fP^{\LG, \circ})(\sigma)$ is the moduli of
	$5$-spin curves.

	By the main results of \cite{ChLi12, KiOh22, ChLi20, CJW21, Pi20P} and
	\cite{KiLi13}, GLSM recovers the GW and FJRW theory in the sense that
	\begin{align*}
		[\sR_{g, n}(\fP^{\CY, \circ}, d)]^\vir_\sigma
		&= (-1)^{1 - g + 5d} [\M_{g, n}(X_5, d)]^\vir, \\
		[\sR_{g, \vec m}(\fP^{\LG, \circ})]^\vir_\sigma
		&= (-1)^{3(1 - g) + n - \sum_i m_i} [\M_{g, \vec m}^{1/5}]^\vir,
	\end{align*}
	where we assume that no $m_i = 0$ for FJRW theory.

	\subsection{Twisted theories}
	\label{sec:geo:twisted}

	While GLSM provides a unified approach to GW and FJRW theory of
	quintics and other hypersurfaces in projective space, it does not
	directly help with computations.
	On the other hand, each side has a corresponding closely related
	twisted theory, which approximates the theory and is computable.

	The twisted GW theory is defined on the moduli space
	$\M_{g, n}(\bP^4, d)$ of stable maps to $\bP^4$ using the
	twisted virtual class
	\begin{equation}  \label{eq:deftwistcy}
		[\M_{g, n}(\bP^4, d)]^{\vir, \t}
		= e(R\pi_* f^* \cO(5) \boxtimes \CC_{-5\t}) \cap [\M_{g, n}(\bP^4, d)]^\vir,
	\end{equation}
	where $e(\bullet)$ denotes a $\CC^*$-equivariant Euler class, $\pi$ is
	the universal curve, $f$ is the universal map, and $\CC_{-5\t}$ is the
	$\CC^*$-representation with Chern class $-5\t$.
	The natural state space for the twisted GW theory is
	$\sH^\CY = H^*(\bP^4)$.
	The natural twisted theory for GLSM is defined via the virtual cycle
	\begin{multline}
		\label{eq:serre-sign}
		[\M_{g, n}(\bP^4, d)]^{\vir, \t, -}
		= e(-R\pi_* (\omega \otimes f^* \cO(-5)) \boxtimes \CC_{5\t}) \cap [\M_{g, n}(\bP^4, d)]^\vir \\
		= (-1)^{1 - g + 5d} [\M_{g, n}(\bP^4, d)]^{\vir, \t},
	\end{multline}
	where the last equality follows from Serre duality.

	The twisted FJRW theory is defined on the same moduli space
	$\M_{g, \vec m}^{1/5}$ but with a different virtual class (sometimes
	known as Chiodo's class \cite{Ch08}),
	\begin{equation}  \label{eq:deftwistlg}
		[\M_{g, \vec m}^{1/5}]^{\vir, \t}
		= (-1)^{5(1 - g) + 2g - 2 + n - \sum_i m_i - 5n_0} e(-R\pi_* (\mathcal L(-\Sigma_0))^{\oplus 5} \boxtimes \CC_\t),
	\end{equation}
	where $\pi$ is the universal map, $\mathcal L$ is the universal
	$5$-spin structure, the $\Sigma_0$ are the broad markings, $n_0$ is
	the number of broad markings, and where $\CC_\t$ is the weight-one
	$\CC^*$-representation.
	Note that this definition makes sense even in the presence of broad
	markings.
	We set
	\begin{equation*}
		[\M_{g, \vec m}^{1/5}]^{\vir, \t, -}
		= e(-R\pi_* (\mathcal L(-\Sigma_0))^{\oplus 5} \boxtimes \CC_\t).
	\end{equation*}
	It is also useful to note that
	\begin{equation*}
		[\M_{g, \vec m}^{1/5}]^{\vir, \t, -}
		= e(-R\pi_* (\mathcal L)^{\oplus 5} \boxtimes \CC_\t) \cdot \t^{5 \cdot n_0}.
	\end{equation*}

	We rewrite the twisted FJRW theory in a more convenient form.
	For this, let $\M_{g, n}^{1/5}$ be the moduli of $5$-spin curves
	without choice of monodromies.
	It is the disjoint union of all the $\M_{g, \vec m}^{1/5}$.
	We can assemble the classes $[\M_{g, \vec m}^{1/5}]^{\vir, \t}$
	into a mixed-degree class
	\begin{equation*}
		[\M_{g, n}^{1/5}]^{\vir, \t}
		= \sum_{\vec m \in \{0, \dotsc, 4\}^n} [\M_{g, \vec m}^{1/5}]^{\vir, \t}.
	\end{equation*}
	There are evaluation maps
	\begin{equation*}
		\ev_i\colon \M_{g, n}^{1/5} \to \ocI B\mu_5,
	\end{equation*}
	where $\ocI$ denotes taking the rigidified inertia stack of
	\cite[Sect.~2.4]{AGV08}.
	Explicitly,
	\begin{equation}
		\label{eq:sectors}
		\ocI B\mu_5 = B\mu_5 \sqcup \bigsqcup_{m = 1}^4 \mathrm{pt}.
	\end{equation}
	There is an isomorphism
	\begin{equation*}
		H^*(\ocI B\mu_5) \cong \bQ\langle \phi_{\frac 05}, \phi_{\frac 15}, \phi_{\frac 25}, \phi_{\frac 35}, \phi_{\frac 45}\rangle,
	\end{equation*}
	such that $\phi_{\frac i5}$ is the fundamental class of the $i$th
	connected component of $\ocI B\mu_5$.
	The evaluation maps allows us to write
	\begin{equation*}
		[\M_{g, \vec m}^{1/5}]^{\vir, \t}
		= \prod_{i = 1}^n \ev_i^*(\phi_{\frac{m_i}5}) \cap [\M_{g, n}^{1/5}]^{\vir, \t}
	\end{equation*}
	We may define $[\M_{g, n}^{1/5}]^{\vir, \t, -}$ analogously to
	$[\M_{g, n}^{1/5}]^{\vir, \t}$.

	We may also define CohFTs for the twisted theories.
	On the FJRW side, we will also include a power of $5$, which for
	convenience, we will choose \emph{differently} for the two variants of
	twisted theories that we are considering.
	The state spaces are $\sH^{\CY, \t} = \sH^\CY$ and
	\begin{equation*}
		\sH^{\LG, \t} = H^*(\ocI B\mu_5) = \bQ\langle \phi_{\frac 05}, \phi_{\frac 15}, \phi_{\frac 25}, \phi_{\frac 35}, \phi_{\frac 45}\rangle,
	\end{equation*}
	with pairings defined by the twisted pairings
	\begin{equation}
		\label{eq:twisted-pairing}
		\begin{aligned}
			\left(H^a, H^b\right)^{\CY,\t} &= \int_{\bP^4} H^{a + b}
			(5H - 5\t)
			= 5\delta_{a+b,3} - 5\t\delta_{a+b,4}, \\
			\left(\phi_{\frac a5}, \phi_{\frac b5}\right)^{\LG, \t} &=
			5\delta_{a+b,5} - 5\t^5\delta_{a,0}\delta_{b,0}, \\
			\left(H^a, H^b\right)^{\CY,\t, -} &= \int_{\bP^4} H^{a + b}
			(5\t - 5H)
			= 5\t\delta_{a+b,4} - 5\delta_{a+b,3}, \\
			\left(\phi_{\frac a5}, \phi_{\frac b5}\right)^{\LG, \t, -} &=
			\frac 15 \delta_{a+b,5} + \frac 15 \t^5 \delta_{a,0}\delta_{b,0}.
		\end{aligned}
	\end{equation}
	Then, for $\alpha_1, \dotsc, \alpha_n \in \sH^{\bullet}$, we can set
	\begin{align*}
		\Omega_{g, n}^{\CY, \t}(\alpha_1, \dotsc, \alpha_n)
		=& \sum_{d = 0}^\infty q^d \st_* \left(\prod_{i = 1}^n \ev_i^*(\alpha_i) \cap [\M_{g, n}(\bP^4, d)]^{\vir, \t}\right), \\
		\Omega_{g, n}^{\LG, \t}(\alpha_1, \dotsc, \alpha_n)
		=& 5^{2 - 2g} \st_* \left(\prod_{i = 1}^n \ev_i^*(\alpha_i) \cap [\M_{g, n}^{1/5}]^{\vir, \t}\right).
	\end{align*}
	We also define correlator notation
	\begin{align*}
		\langle \alpha_1(\psi), \dotsc, \alpha_n(\psi) \rangle_g^{\CY, \t}
		=& \sum_{d = 0}^\infty q^d \int_{[\M_{g, n}(\bP^4, d)]^{\vir, \t}} \prod_{i = 1}^n \ev_i^*(\alpha_i(\psi_i)), \\
		\langle\alpha_1(\psi), \dotsc, \alpha_n(\psi)\rangle_g^{\LG, \t}
		=& 5^{2 - 2g} \int_{[\M_{g, n}^{1/5}]^{\vir, \t}} \prod_{i = 1}^n \ev_i^*(\alpha_i(\psi_i)).
	\end{align*}
	We define terms that involve integrals over non-existing moduli spaces
	to be zero.
	We define $\Omega_{g, n}^{\CY, \t, -}$ and
	$\langle \bullet \rangle_g^{\CY, \t, -}$ completely analogously to
	$\Omega_{g, n}^{\CY, \t}$ and
	$\langle \bullet \rangle_g^{\CY, \t}$, using $[\M_{g, n}(\bP^4, d)]^{\vir, \t, -}$.
	In FJRW theory, we set
	\begin{align*}
		\Omega_{g, n}^{\LG, \t, -}(\alpha_1, \dotsc, \alpha_n)
		=& \st_* \left(\prod_{i = 1}^n \ev_i^*(\alpha_i) \cap [\M_{g, n}^{1/5}]^{\vir, \t, -}\right) \\
		\langle\alpha_1(\psi), \dotsc, \alpha_n(\psi)\rangle_g^{\LG, \t, -}
		=& \int_{[\M_{g, n}^{1/5}]^{\vir, \t, -}} \prod_{i = 1}^n \ev_i^*(\alpha_i(\psi_i)).
	\end{align*}

	\subsection{Log GLSM}
	\label{sec:geo:log-glsm}

	The theory of log GLSM \cite{CJRS22, CJR21} addresses the problem of
	non-compactness of GLSM moduli spaces not via cosection localized
	virtual cycles, but via a careful compactification of the GLSM moduli
	space.

	\subsubsection{Target geometry}

	The non-compactness of the moduli space is rooted in the
	non-compactness of the GLSM target $\fP^{\CY/\LG, \circ}$.
	One idea in logarithmic geometry is to replace a non-compact target
	$\fP^{\CY/\LG, \circ}$ with a compactification $\fP^{\CY/\LG}$ with
	divisorial logarithmic structure corresponding to the normal crossings
	boundary divisor
	$\infty_{\fP^{\CY/\LG}} = \fP^{\CY/\LG} \setminus \fP^{\CY/\LG,
		\circ}$.
	Log GLSM selects a suitable logarithmic compactification
	$\fP^{\CY/\LG}$ such that $\infty_{\fP^{\CY/\LG}}$ is a smooth
	divisor.

	In the case of $\fP^{\CY, \circ}$, the stack underlying the
	compactification $\fP^{\CY}$ is the stack quotient
	$\underline \fP^\CY = [\bP_{\bP^4}(\cO(-5) \oplus \cO) / \CC^*]$ with
	respect to the fiberwise $\CC^*$-action with weights $[1, 0]$.
	In other words,
	\begin{equation*}
		\underline \fP^\CY = \bP_{\bP^4 \times B\CC^*_\omega}(L_\omega \boxtimes \cO(-5) \oplus \cO),
	\end{equation*}
	where $L_\omega$ is the universal line bundle of $B\CC^*_\omega$.
	The complement is
	$\infty_{\fP^{\CY}} = \bP(L_\omega \boxtimes \cO(-5) \oplus 0) \cong \bP^4 \times B\CC^*_\omega$.
	The projective bundle also admits a zero section
	$\zero_{\fP^\CY} = \bP(0 \oplus \cO) \cong \bP^4 \times B\CC^*_\omega$.

	To describe $\fP^{\LG}$, let $\CC^*_R$ be the reparameterization of
	$\CC^*_\omega$ via the $5$th power map $\CC^*_R \to \CC^*_\omega$.
	Then, the stack underlying $\fP^\LG$ is the stack quotient
	$\underline\fP^\LG = [\bP^5/\CC^*_R]$ with respect to the fiberwise
	$\CC^*_R$-action with weights $[1, \dotsc, 1, 0]$.
	The map $\fP^\LG \to B\CC^*_\omega$ is the composition of canonical
	morphisms $\fP^\LG \to B\CC^*_R \to B\CC^*_\omega$.
	We may also write
	\begin{equation*}
		\underline \fP^\LG = \bP_{B\CC^*_R}(L_R^{\oplus 5} \oplus \cO),
	\end{equation*}
	where $L_R$ is the universal line bundle on $B\CC^*_R$.
	We may identify the boundary divisor with
	$\infty_{\fP^{\LG}} = \bP_{B\CC^*_R}(L_R^{\oplus 5} \oplus 0) \cong \bP^4
	\times B\CC^*_R$.
	There is again also a zero section
	$\zero_{\fP^\LG} = \bP_{B\CC^*_R}(0 \oplus \cO) \cong B\CC^*_R$.

        \subsubsection{Moduli spaces}

	The objects parameterized by the log GLSM moduli spaces are called
	\emph{log R-maps}.
	These are commutative triangles of log stacks
	\begin{equation*}
		\xymatrix{
			& \fP^{\CY/\LG} \ar[d] \\
			\mathcal C \ar[ur]^f \ar[r]^{\omega_{\mathcal C}^{\log}} & B\CC^*_\omega,
		}
	\end{equation*}
	where $\mathcal C$ is a log twisted curve, and where the lower arrow
	is defined via the line bundle $\omega_{\mathcal C}^{\log}$.
	We further impose the technical condition that $f$ is basic with
	uniform maximal degeneracy \cite[Sect.~3]{CJRS22}.

	Any R-map may be evaluated along a marking, by restricting $f$ to the
	marking and using the residue isomorphism.
	The result is an element in $\bP_{\bP^4}(\cO(-5) \oplus \cO)$ or
	$\ocI [\bP^5 / \mu_5]$, respectively.
	We impose the further ``compact type'' condition that the evaluations
	factor through the zero section
	$\bP_{\bP^4}(0 \oplus \cO) \cong \bP^4$ or $\ocI B\mu_5$, respectively.
	In the GW case, this assumption is related to the fact that the moduli
	of stable maps with $p$-fields uses $\omega$ instead of
	$\omega^{\log}$, while in the FJRW case, the compact type condition is
	automatic for narrow markings.
	Then, the discrete invariants of a log R-map are the genus $g$, a
	curve class which is trivial in the FJRW case, and a non-negative
	integer $d$ in the GW case, and collection $\varsigma$ of discrete
	invariants for the markings, consisting for the $i$th marking of a
	sector $\gamma_i$, i.e.\ a connected component of $\bP^4$ or
	$\ocI B\mu_5$ respectively, and a contact order $c_i$.
	In the GW case, we choose the collection $\varsigma_n$ which assigns
	to each marking the trivial sector $\gamma_i = \bP^4$ and the trivial
	contact order $c_i = 0$ for each marking, while in the FJRW case, we
	use the collection $\varsigma_{\vec m}$ which assigns to the $i$th
	marking the $m_i$th sector $\gamma_i$ in \eqref{eq:sectors} and the
	trivial contact order $c_i = 0$.

	We will consider the log GLSM moduli spaces
	$\sU_{g, n}(\fP^\CY, d) = \sU_{g, \varsigma_n}(\fP^\CY, d)$,
	$\sU_{g, \vec m}(\fP^\LG) = \sU_{g, \varsigma_{\vec m}}(\fP^\LG)$,
	which parameterize stable log maps with the given discrete data.
	By construction the GLSM moduli spaces
	$\sR_{g, n}(\fP^{\CY, \circ}, d)$ $\sR_{g, \vec m}(\fP^{\LG, \circ})$
	are the moduli of log R-maps that factor through $\fP^{\CY, \circ}$
	and $\fP^{\LG, \circ}$, respectively.

	One of the main results of \cite{CJR21} is the following:
	\begin{theorem}[{\cite[Theorem~2.14]{CJR21}}]
		The stacks $\sU_{g, n}(\fP^\CY, d)$ and $\sU_{g, \vec m}(\fP^\LG)$
		are proper Deligne--Mumford stacks.
	\end{theorem}
	Therefore, for log GLSM, it is not necessary to use cosection
	localized virtual cycles.
	Importantly, log GLSM recovers GLSM (and hence GW and FJRW theory):
	\begin{theorem}[see {\cite[Theorem~3.20]{CJR21}}]
		\label{thm:log-glsm-to-glsm}
		The moduli spaces $\sU_{g, n}(\fP^\CY, d)$ and
		$\sU_{g, \vec m}(\fP^\LG)$ admit perfect obstruction theories whose
		virtual cycles $[\sU_{g, n}(\fP^\CY, d)]^\red$ and
		$[\sU_{g, \vec m}(\fP^\LG)]^\red$ satisfy
		\begin{align*}
			p_* [\sU_{g, n}(\fP^\CY, d)]^\red
			= p_* [\sR_{g, n}(\fP^{\CY, \circ}, d)]^\vir_\sigma, \\
			p_* [\sU_{g, \vec m}(\fP^\LG)]^\red
			= p_* [\sR_{g, \vec m}(\fP^{\LG, \circ})]^\vir_\sigma,
		\end{align*}
		where $p$ denotes the forgetful map to the moduli of stable maps to
		$\bP^4$ in the case of $\CY$ and to the moduli of $5$-spin curves in
		the case of $\LG$.
	\end{theorem}
	In particular, GW and FJRW invariants are log GLSM invariants, i.e.\
	intersection numbers against the reduced virtual cycle of log R-maps.
	What makes log GLSM really useful for computations is that log GLSM
	invariants may be decomposed via the localization formula discussed in
	the following section.

	The log GLSM moduli spaces also admit evaluation maps
	\begin{align*}
		\ev_i\colon \sU_{g, n}(\fP^\CY, d) \to \bP^4, \\
		\ev_i\colon \sU_{g, \vec m}(\fP^\LG) \to \ocI B\mu_5,
	\end{align*}
	and classes $\psi_i$ defined as the cotangent line classes at the
	$i$th marking of the coarse universal curve.
	They agree with the usual evaluation maps and (descendant)
	$\psi$-classes on the degeneracy loci $\M_{g, n}(\bP^4, d)$ and
	$\M_{g, \vec m}^{1/5}$, and hence Theorem~\ref{thm:log-glsm-to-glsm}
	can be extended to include insertions and descendants.

	Similar to the discussion in Sect.~\ref{sec:geo:twisted}, in the
	FJRW case, we may combine the virtual classes
	\begin{equation*}
		[\sU_{g, n}(\fP^\LG)]^\red
		= \sum_{\vec m \in \{0, \dotsc, 4\}^n} [\sU_{g, \vec m}(\fP^\LG)]^\red
	\end{equation*}
	into a virtual class on the disjoint union
	\begin{equation*}
		\sU_{g, n}(\fP^\LG) = \bigsqcup_{\vec m \in \{0, \dotsc, 4\}^n} \sU_{g, \vec m}(\fP^\LG)
	\end{equation*}
	parameterizing log R-maps without specified sectors at the markings.

	\subsection{Localization}
	\label{sec:geo:localization}

	The virtual localization formula of Graber--Pandharipande
	\cite{GrPa99} is one of the most important techniques for computing GW
	invariants.
	While there is no non-trivial torus action on $X_5$, and hence
	localization cannot directly be applied to the moduli space
	$\M_{g, n}(X_5, d)$, log R-maps admit an interesting $\CC^*$-action
	that arises from the quotient description of the log GLSM targets
	$\fP^{\CY/\LG}$, which leads to a non-trivial localization formula.
	We review here the localization formula for log GLSM of
	\cite{CJR-localization} specialized to our situations.

	The application of the localization formula to log GLSM writes the log
	GLSM classes as a graph sum involving twisted Gromov--Witten classes
	(corresponding to R-maps into $\zero_{\fP^{\CY/\LG}}$), and
	\emph{effective invariants} (corresponding to R-maps into
	$\infty_{\fP^{\CY/\LG}}$).

	The fixed loci appearing in the localization formula are enumerated by
	\emph{localization graphs} $\Theta$, see
	\cite[Sect.~3.4]{CJR-localization}.
	In our two examples, these may be reformulated in the following.
	They are connected dual graphs $\Theta$ with the set of vertices $V$
	and the set of edges $E$ together with the following data:
	\begin{enumerate}
		\item a partition of the set of vertices $V = V_0 \cup V_{\infty}$
		such that every edge $e \in E$ joins a vertex in $V_0$ with a vertex
		in $V_{\infty}$.
		\item $g\colon V \to \ZZ_{\geq 0}$ assigns a genus to each vertex.
		\item $d\colon V \to \ZZ_{\geq 0}$ assigns a degree (or curve class) to each vertex.
		\item $\{1,\ldots,n\}\to V_0, i \mapsto v_i$ assigns each marking to its vertex.
		\item $\delta\colon E \to \ZZ_{\ge 1}$ assigns a degree to each edge.
        \end{enumerate}

        For any $v \in V$, we let $H(v)$ denotes the set of half-edges of $v$, these are the elements of $\{i: v_i = v\}$ and edges at $v$.
        We call $n(v) = |H(v)|$ the valence of $\Theta$ at $v$.
	We say that $v \in V$ is \emph{unstable} if $g(v) = d(v) = 0$ and either $n(v) = 1$ or $n(v) = 2$.
        We distinguish three cases:
        \begin{itemize}
        \item $v$ is a \emph{non-special unstable vertex} if $g(v) = d(v) = 0$ and $n(v) = 1$.
        \item $v$ is a \emph{marked unstable vertex} if $g(v) = d(v) = 0$, $n(v) = 2$ and $v$ has a marking.
        \item $v$ is a \emph{nodal unstable vertex} if $g(v) = d(v) = 0$, $n(v) = 2$ and $v$ has no markings.
        \end{itemize}
	For any $v \in V_\infty$, we let $\mu(v)$ be the partition of length $n(v)$ determined
	by the $\delta(e)$ for all edges adjacent to $v$.
        In the case of FJRW, we have $d(v) = 0$ for any $v \in V_0$.

	The localization graphs in \cite[Sect.~3.4]{CJR-localization} involve an
	additional sector/monodromy decoration, as well as a contact order
	decoration $c$ instead of the edge degree decoration $\delta$.
	Monodromy decorations are trivial in the GW case, and completely
	determined from $\delta$ in the FJRW case.
	More explicitly, in the FJRW case, for any edge $e$, we define
	$m_{0, e} = -\delta(e) \pmod{5}$ and
	$m_{\infty, e} = \delta(e) \pmod{5}$.
	We furthermore set $r_e = 5/\gcd(5,m_{0,e})$.
	For a vertex $v \in V_0$ (respectively, $v \in V_\infty$), we define a
	vector $\vec m_v$ of monodromies using the data of $\vec m$ and
	$m_{0,e}$ (respectively, $m_{\infty,e}$) for all incoming edges $e$.
	For any edge $e$, we define the contact order
	$c(e) = \delta(e) r_e/5$.
	In the GW case, we instead just set $c(e) = \delta(e)$ for every edge
	$e$.

        There are further constraints on the discrete data, see \cite[Sect.~3.4.2]{CJR-localization}.
        These include the balancing condition
	\begin{equation}
		\label{eq:punctured-balancing-condition}
		2g(v) - 2 + n(v) - 5d(v) = |\mu(v)|
        \end{equation}
        for every $v \in V_\infty$ and the stability constraint that $\delta(e) > 1$ if $e$ is adjacent to a non-special unstable vertex.
        In the FJRW case, there is a further balancing condition
	\begin{equation*}
		2g(v) - 2 + n(v) \equiv |\vec m_v| \pmod{5}
	\end{equation*}
	for every $v \in V_0$.
        When $v \in V_0$ is unstable, this is part of \cite[Sect.~3.4.2]{CJR-localization}, while for stable $v \in V_0$ this will ensure that the moduli space $\M_v$ defined below is non-empty.
        Some consequences of the conditions include that there are no unstable $\infty$-vertices, and that in the FJRW case $\delta(e) \equiv 1 \pmod{5}$ if the $0$-vertex of $e$ is non-special unstable.

	We finally have the global conditions
	\begin{equation*}
		g = h^1(\Theta) + \sum_{v \in V} g(v), \qquad d = \sum_{v \in V} d(v) \quad\text{(GW only)}.
	\end{equation*}

	We next review the additional moduli spaces appearing in the localization formula.
        For this, we first consider additional geometry of the target.
        Recall that we have
        \begin{equation*}
          \infty_{\fP^{\CY}} \cong \zero_{\fP^\CY} \cong \bP^4 \times B\CC^*_\omega,
        \end{equation*}
        while
        \begin{equation*}
          \infty_{\fP^{\LG}} \cong \bP^4 \times B\CC^*_R, \qquad
          \zero_{\fP^\LG} \cong B\CC^*_R.
        \end{equation*}
        The evaluation maps will involve the base-change of these targets via the cover	$\pt \to B\CC^*_\omega$, designated by the subscript ``$\pt$''.
	More explicitly, we have
        \begin{align*}
          &\infty_{\fP^\CY_\pt} = 0_{\fP^\CY_\pt} = \bP^4, \\
          &\infty_{\fP^\LG_\pt} = \bP^4 \times 0_{\fP^\LG_\pt}, \qquad 0_{\fP^\LG_\pt} = B\mu_5,
        \end{align*}
        and we further compute the rigidified inertia stacks
	\begin{align*}
		&\ocI \infty_{\fP^\CY_\pt} = \ocI 0_{\fP^\CY_\pt} = \bP^4, \\
		&\ocI 0_{\fP^\LG_\pt} = B\mu_5 \sqcup \bigsqcup_{m = 1}^{4} \pt, \qquad
		\ocI \infty_{\fP^\LG_\pt} = \bP^4 \times \ocI 0_{\fP^\LG_\pt}.
	\end{align*}

	For every stable vertex $v \in V_0$, let
	$\M_v = \sR_{g(v), \vec m_v}({\bf 0}_{\fP^{\CY/\LG}}, d(v))$ be the
	moduli space of stable maps to $\bP^4$ or the moduli of $5$-spin
	curves defined by the discrete data.
	For unstable vertices $v \in V_0$, we define $\M_v = \ocI 0_{\fP^{\CY/\LG}_\pt}$.

	For $v \in V_\infty$, we consider the moduli of punctured R-maps (which is related to the rubber moduli spaces in relative Gromov--Witten theory)
        \begin{equation*}
          \M_v^\sim = \sU_{g(v), \mu(v)}^{\curlyvee}(\infty_{\fP^{\CY/\LG}},	d(v))
          := \sU_{g(v), \vec\varsigma(v)}^{\curlyvee}(\infty_{\fP^{\CY/\LG}}, d(v))
        \end{equation*}
	(with both uniform minimal and uniform maximal degeneracies) of~\cite[Sect.~1.4.1]{CJR22P}, where
	$\vec\varsigma(v) = \{(m_{\infty, e}, -c(e))\}_{e\text{ at }v}$ is the discrete
	data at the markings.

	For any $v \in V_0$, and $i \in \{1, \dotsc, n(v)\}$, there are
	evaluation maps
	\begin{equation*}
		\ev_i\colon \M_v \to \ocI 0_{\fP^{\CY/\LG}_\pt},
	\end{equation*}
	and similarly for $v \in V_\infty$:
	\begin{equation*}
		\ev_i\colon \M_v^\sim \to \ocI \infty_{\fP^{\CY/\LG}_\pt}.
	\end{equation*}

	For any localization graph $\Theta$, we consider the products
	$\M_{\Theta}^{\CY/\LG}$ fitting into cartesian squares
	\begin{equation*}
		\xymatrix{
			\M_{\Theta}^{\CY/\LG} \ar[r] \ar[d] & \prod_{v \in V_\infty} \M_v^\sim \ar[d] \\
			\prod_{v \in V_0} \M_v \ar[r] & (\ocI 0_{\fP^{\CY/\LG}_\pt})^{|E|},
		}
	\end{equation*}
	where the lower horizontal map is the collection of evaluation maps,
	and the right vertical map is the collection of evaluation maps
	followed by
	\begin{equation*}
		\ocI \infty_{\fP^{\CY/\LG}_\pt} \to \ocI 0_{\fP^{\CY/\LG}_\pt} \to \ocI 0_{\fP^{\CY/\LG}_\pt},
	\end{equation*}
	where the first arrow is the natural projection to the rigidified inertia stack of the zero section
	and the second is the nodal involution of~\cite[Proposition~2.3]{CJR-tropical}.

	There are gluing maps\footnote{In the LG case, these may also involve a stabilization.}
	\begin{align*}
		\iota_{\Theta}\colon& \M_{\Theta}^\CY \to \M_{g, n}(\bP^4, d), \\
		\iota_{\Theta}\colon& \M_{\Theta}^\LG \to \M_{g, \vec m}^{1/5},
	\end{align*}
	and a ``diagonal map''
	\begin{equation*}
		\Delta\colon (\ocI 0_{\fP^{\CY/\LG}_\pt})^{|E|} \to (\ocI 0_{\fP^{\CY/\LG}_\pt})^{|E|} \times (\ocI 0_{\fP^{\CY/\LG}_\pt})^{|E|}.
	\end{equation*}
	Here $\Delta$ is the ordinary diagonal, as the right vertical map already includes the nodal involution.

	Using this notation, the localization formulas of
	\cite[Theorem~8.4, (8.28)]{CJR-localization} (see also \cite[Sect.~9.3]{CJR-localization} in the GW case) are sums over isomorphism classes of decorated graphs
	\begin{equation*}
		\sum_{\Theta} \frac{C_{\Theta}^\bullet}{|\Aut(\Theta)|}
		= \begin{cases}
			p_* [\sU_{g, n}(\fP^{\CY}, d)]^{\red, \t} & \text{if }\bullet=\CY,\\
			p_* [\sU_{g, \vec m}(\fP^\LG)]^{\red, \t} & \text{if }\bullet=\LG,
		\end{cases}
        \end{equation*}
        where $[\,\cdot\,]^{\red,\t}$ is an equivariant reduced virtual cycle admitting the non-equivariant limit $[\,\cdot\,]^\red$ of Theorem~\ref{thm:log-glsm-to-glsm}. We set
        \begin{equation*}
          C_{\Theta}^\bullet = \iota_{\Theta*} \Delta^! \left( \prod_{v \in V} C_v^{\bullet}  \prod_{e \in E} C_e^{\bullet} \cap
		\left(\prod_{v \in V_0} [\M_v]^{\vir,\t, -} \times \prod_{v \in V_\infty} [\M_v^\sim]^\red \right)\right)
        \end{equation*}
	and define the classes $C_v^{\CY/\LG}$ and $C_e^{\CY/\LG}$ in the following.
	The parameter $t$ in~\cite[Sect.~8.4]{CJR-localization} is $5\t$, with $(\widetilde r,H_\infty)=(1,5H)$ for GW and $(5,H)$ for FJRW.

	If $v \in V_0$ is a stable vertex, then we have (see \eqref{eq:serre-sign})
        \begin{equation}
          \label{eq:loc-stable}
          C_v^\bullet =
          \begin{cases}
            \prod_{e\text{ at }v} \frac 1{-\psi_e + \frac{5\t - 5\ev_e^* H}{\delta(e)}} & \text{if $\bullet = \CY$}, \\
            \prod_{e\text{ at }v} \frac 1{-\frac{\psi_e}{r_e} + \frac{\t - \ev_e^* H}{c(e)}} & \text{if $\bullet = \LG$},
          \end{cases}
        \end{equation}
        where $H$ denotes the class on $\infty_{\fP^{\CY/\LG}_\pt}$ pulled back from the hyperplane class of $\bP^4$.
        If $v \in V_\infty$, then  we have
        \begin{equation*}
          C_v^\bullet =
          \begin{cases}
             \frac{5\t}{-5\t - \psi_{\min}} & \text{if $\bullet = \CY$}, \\
             \frac{5\t}{-\t - \psi_{\min}} & \text{if $\bullet = \LG$},
          \end{cases}
        \end{equation*}
        where $\psi_{\min}$ is a divisor class associated to the minimal degeneracy.

	If $v$ is a nodal unstable vertex with two incoming edges $e_1$, $e_2$,  we
	have
	\begin{equation}
          \label{eq:loc-node}
          C_v^\bullet =
          \begin{cases}
            \frac{5\t - 5\ev_{e_1}^* H}{\frac{5\t - 5\ev_{e_1}^* H}{\delta(e_1)} + \frac{5\t - 5\ev_{e_2}^* H}{\delta(e_2)}} & \text{if $\bullet = \CY$}, \\
            \frac{\t^{5\delta_{m_{0, e_{1}},0}}}{\frac{\t - \ev_{e_1}^* H}{c_{e_1}} + \frac{\t - \ev_{e_2}^* H}{c_{e_2}}} & \text{if $\bullet = \LG$}.
          \end{cases}
	\end{equation}

	If $v$ is an unstable vertex marked by $i$ and with an edge $e$,  we have
	\begin{equation*}
          C_v^\bullet =
          \begin{cases}
            5\t - 5\ev_e^* H & \text{if $\bullet = \CY$}, \\
            \t^{5\delta_{m_i,0}} & \text{if $\bullet = \LG$},
          \end{cases}
	\end{equation*}
	and if $v$ is a non-special unstable vertex with unique edge $e$, we have
	\begin{equation*}
          C_v^\bullet =
          \begin{cases}
            \frac{(5\t - 5\ev_e^* H)^2}{\delta(e)} & \text{if $\bullet = \CY$}, \\
            \frac{5(\t - \ev_e^* H)}{\delta(e)} & \text{if $\bullet = \LG$}.
          \end{cases}
	\end{equation*}

	If $e$ is an edge, we have
	\begin{equation}
		\label{eq:cy-edge}
		C_e^\CY = \frac 1{\prod_{j = 1}^{\delta(e)} \frac{j(5\t - 5\ev_e^* H)}{\delta(e)}}
	\end{equation}
	and
	\begin{equation}
		\label{eq:lg-edge}
		C_e^\LG
		= \frac 1{\prod_{j = 1}^{\lfloor \delta(e)/5 \rfloor} \left(H + \frac{5j}{\delta(e)}(\t - \ev_e^* H)\right)^5}.
	\end{equation}
	This completes the formulation of the localization formula.

	We may also use localization to compute more general push-forwards
	\begin{align*}
		&p_*\left(\prod_{i = 1}^n \ev_i^*(\alpha_i) \psi_i^{a_i} \cap  [\sU_{g, n}(\fP^{\CY}, d)]^{\red, \t}\right), \\
		&p_*\left(\prod_{i = 1}^n \psi_i^{a_i} \cap  [\sU_{g, \vec m}(\fP^{\LG})]^{\red, \t}\right),
	\end{align*}
	where $\alpha_1, \dotsc, \alpha_n \in \sH^\CY$ are state space
	elements, $\vec m$ is a multiplicity vector, $a_1, \dotsc, a_n$ are
	non-negative integers, and where the $\psi_i$ are the cotangent lines
	on the coarse universal curve of the log R-map moduli space.

	We describe here the modifications to the localization formula to
	handle this more general case:
	\begin{itemize}
		\item If $v \in V_0$ is a stable vertex, add a factor
		$\ev_i^*(\alpha_i) \psi_i^{a_i}$ to $C_v^\CY$ and a factor
		$\psi_i^{a_i}$ to $C_v^\LG$ for every $i$ such that $v_i = v$, where here $\psi_i$ is
		the descendant/coarse $\psi$-class on the moduli of stable maps/spin curves.
		\item If $v \in V_0$ is an unstable vertex containing a single marking $i$,
		then add a factor
		\begin{equation*}
			\ev_i^*(\alpha_i) \left(\frac{5H - 5\t}\delta\right)^{a_i}
		\end{equation*}
		to $C_v^\CY$, and a factor
		\begin{equation*}
			\left(\frac{5H - 5\t}\delta\right)^{a_i}
		\end{equation*}
		to $C_v^\LG$.
	\end{itemize}

	\section{Packaging the localization formula}
        \label{sec:localization}

        The localization formula from Sect.~\ref{sec:geo:localization} is a sum over localization graphs.
	In this section, we repackage the localization formula
	into the following sum over decorated stable graphs, which is the form used in Sects.~\ref{sec:twisted-LGCY}--\ref{sec:independence}.

	\begin{theorem}[Stable graph localization formula]\label{thm:stable-graph-localization}
	For $\bullet=\CY$ or $\LG$ and $2g-2+n>0$, let $F_{g,n}^{\bullet,\t}(\alpha)$ be the generating series of log GLSM classes in \eqref{eq:GW-graph-sum-plus} or \eqref{eq:FJRW-graph-sum-plus}, respectively. Then
	\begin{equation}\label{eq:bipartite-sum}
		(I_0^{\bullet,+})^{2g-2+n}\,F^{\bullet,\t}_{g,n}(\alpha)
		=\sum_{[\Gamma]}\frac{1}{|\Aut(\Gamma)|}\,\iota_{\Gamma,*}\Cont_\Gamma,
	\end{equation}
	where the sum runs over isomorphism classes of decorated stable graphs, $\iota_\Gamma$ is the gluing map, and $\Cont_\Gamma$ (Definition~\ref{def:Cont}) contracts the twisted CohFT $\Omega^{\bullet,\t,\tau^\bullet}$ at the mirror point at the vertices over $0$, the effective classes $\widehat\Omega^{\bullet,\eff}$ at the vertices over $\infty$, and the specialized $S$-matrices $\mathscr S^\bullet_\delta$ at the flags over $\infty$.

	Moreover, the graph sum has a non-equivariant limit, and computes
	\[
	\lim_{\t\to0}(I_0^{\bullet,+})^{2g-2+n}\,F^{\bullet,\t}_{g,n}(\alpha)
	=\Omega_{g,n}^{\bullet,\tau^\bullet|_{\t=0}}(\alpha_1,\dotsc,\alpha_n).
	\]
	\end{theorem}

        We first explain the notation in Theorem~\ref{thm:stable-graph-localization} in Sect.~\ref{ss:package-statement}.
	The remaining subsections are concerned with its proof.
	In Sect.~\ref{ss:package-original}, we start by directly translating
	the localization into an initial stable graph sum formula.
	In Sects.~\ref{ss:package-mirror} and~\ref{ss:package-signs}
	we carefully address
	the mirror shift, cosection signs and powers of $5$.
	In Sect.~\ref{ss:package-final} we pass to ancestors at the mirror point.

	\subsection{Notation for the stable graph localization formula}
	\label{ss:package-statement}

	\subsubsection{Generating series}
	\label{sss:package-series}

	For localization we use the twisted $I$-functions $I^{\bullet,\t,+}$ obtained by removing the factor $q^{(H-\t)/z}$ from~\eqref{eq:twistedIfunction1} and $-t/5$ from~\eqref{eq:twistedIfunction2}. We write
\[
 I^{\bullet,\t,+}(z)=zI_0^{\bullet,+}\mathbf1+I_1^{\bullet,\t,+}+O(z^{-1}),\qquad
 \bar\tau^{\bullet,+}(z):=I_1^{\bullet,\t,+}+(1-I_0^{\bullet,+})z\mathbf1.
\]
Equivalently, $\bar\tau^{\bullet,+}(z)=[z+I^{\bullet,\t,+}(-z)]_+$, where $[\cdot]_+$ keeps the non-negative powers of~$z$.
Here $\mathbf 1$ is the unit, that is, $\mathbf 1=\phi_{\frac15}$ on the LG side.

	The left-hand side of~\eqref{eq:bipartite-sum} is the following generating series of log GLSM classes.
	Let $p$ be the map of Theorem~\ref{thm:log-glsm-to-glsm} to the moduli space of stable maps to $\bP^4$ or of $5$-spin curves, and let $\st$ be the map to $\M_{g,n}$ that forgets the map or spin structure and the last $k$ markings and then stabilizes.
	For $\bullet=\CY$ and $\alpha=(\alpha_1,\dotsc,\alpha_n)$ with $\alpha_i\in\sH^\CY$, set
	\begin{multline}
		\label{eq:GW-graph-sum-plus}
		F^{\CY,\t}_{g,n}(\alpha):=\sum_{k, d = 0}^\infty (-1)^{1 - g + 5d} \frac{q^d}{k!} \\
		\st_* p_* \left(\prod_{i = 1}^n \ev_i^*(\alpha_i) \cup \prod_{i = n + 1}^{n + k} \ev_i^*(\bar\tau^{\CY, +}(\psi_i)) \cap [\sU_{g, n + k}(\fP^\CY, d)]^{\red, \t}\right).
	\end{multline}
	For $\bullet=\LG$, let $\sigma$ be the linear involution of $\sH^{\LG,\t}$ given by
	\begin{equation}\label{eq:sigma}
		\sigma(\phi_{\frac a5})=(-1)^{a-1+\delta_{a,0}}\phi_{\frac a5},\qquad 0\le a<5.
	\end{equation}
	For narrow insertions $\alpha_i=\phi_{\frac{m_i}5}$ with $m_i\neq0$, set
	\begin{multline}
		\label{eq:FJRW-graph-sum-plus}
		F^{\LG,\t}_{g,n}(\alpha):=\sum_{k = 0}^\infty (-1)^{3 - 3g + n - \sum_i m_i} \frac{5^{2 - 2g}}{k!} \\
		\st_* p_* \left(\prod_{i = 1}^n \ev_i^*(\alpha_i) \cup \prod_{i = n + 1}^{n + k} \ev_i^*\bigl(\sigma(\bar\tau^{\LG, +}(\psi_i))\bigr) \cap [\sU_{g, n + k}(\fP^\LG)]^{\red, \t}\right).
	\end{multline}
	Here $[\,\cdot\,]^{\red,\t}$ is the $\CC^*$-equivariant reduced virtual class constructed in~\cite[Proposition~4.3]{CJR-localization}, whose non-equivariant limit is the class $[\,\cdot\,]^\red$ of Theorem~\ref{thm:log-glsm-to-glsm}. The push-forwards are $\CC^*$-equivariant, so the negative powers of $\t$ cancel in the sum over all localization graphs~\cite[Theorem~8.4 and Remark~8.5]{CJR-localization}. Thus $F^{\CY,\t}_{g,n}(\alpha)$ is a formal power series in $q$, and $F^{\LG,\t}_{g,n}(\alpha)$ one in $t$, with coefficients in $H^*(\M_{g,n})[\t]$.
	The first $n$ markings carry the insertions~$\alpha_i$. The last $k$ markings carry the shift and are forgotten by $\st$.
	The signs and the factor $5^{2-2g}$ match these series with the conventions of ordinary GW and FJRW theory, see Sect.~\ref{ss:package-signs}.

	\subsubsection{The mirror point}
	\label{sss:package-mirror-point}

	Write $I^{\bullet,\t}(z)=zI_0^\bullet\mathbf 1+I_1^{\bullet,\t}+O(z^{-1})$ for the $I$-functions \eqref{eq:twistedIfunction1} and~\eqref{eq:twistedIfunction2}, and let
\[
 \tau^\bullet:=\frac{I_1^{\bullet,\t}}{I_0^\bullet}
\]
be the mirror point. On the CY side, $\tau^\CY$ contains the term $(H-\t)\log q$.
\emph{At the mirror point we therefore omit the Novikov weight $q^d$} in the twisted forms and correlators of Sect.~\ref{sec:geo:twisted} on the CY side: by the divisor equation, the degree is recorded by $(H-\t)\log q$. This is the convention of Sect.~\ref{sec:twisted-LGCY}.
Let
\[
 \Omega^{\bullet,\t,\tau^\bullet}_{g,n}(\alpha_1,\dotsc,\alpha_n)
 :=\sum_{k=0}^\infty\frac1{k!}(\pi_k)_*\Omega^{\bullet,\t}_{g,n+k}(\alpha_1,\dotsc,\alpha_n,\tau^\bullet,\dotsc,\tau^\bullet)
\]
be the twisted CohFT at the mirror point, where $\pi_k$ forgets the last $k$ markings, and let $\Delta^{\bullet,\t}$ be the inverse of the twisted pairing~\eqref{eq:twisted-pairing}.
For $\gamma\in\sH^\bullet[\![z]\!]$ we write
\[
 \lla\alpha_1(\psi),\dotsc,\alpha_n(\psi)\rra^{\bullet,\t,\gamma}_{g,n}
 :=\sum_{k=0}^\infty\frac1{k!}\bigl\langle\alpha_1(\psi),\dotsc,\alpha_n(\psi),\gamma(\psi),\dotsc,\gamma(\psi)\bigr\rangle^{\bullet,\t}_g
\]
for the shifted descendant correlators, with $k$ insertions of $\gamma(\psi)$, and define $\lla\cdot\rra^{\bullet,\t,\gamma,-}_{g,n}$ in the same way. Correlators over non-existing moduli spaces vanish.
Let
\[
 S^{\bullet,\t}(z)^*\alpha:=\alpha+\Blla\frac{\Delta^{\bullet,\t}}{z-\psi},\alpha\Brra^{\bullet,\t,\tau^\bullet}_{0,2}
\]
be its $S$-matrix, where the first factor of $\Delta^{\bullet,\t}$ is the output.
We equip $\sH^\infty:=H^*(\bP^4,\mathbb Q(\t))$ with the ordinary Poincar\'e pairing.
For $\delta\ge1$ set $z_\delta:=5(\t-H)/\delta$, where $H$ is the hyperplane class over~$\infty$, and define the \emph{specialized $S$-matrix}
\[
 \mathscr S^\bullet_\delta:=\Psi^{\bullet,+}_\delta\circ S^{\bullet,\t}(z)^*\big|_{z=z_\delta}\colon\sH^\bullet\to\sH^\infty,
\]
with the edge maps $\Psi^{\bullet,+}_\delta$ below, applied coefficientwise before setting $z=z_\delta$.

The edge maps $\Psi^{\bullet,+}_\delta\colon\sH^\bullet\to\sH^\infty$ are defined for all $\delta\ge1$ in Sect.~\ref{ss:package-signs}. By Remark~\ref{rmk_specialinsertions} below, only flags of degree $\delta\le2$ contribute to the graph sum in Theorem~\ref{thm:stable-graph-localization}, and then
\begin{equation}\label{eq:edge-maps-small}
 \Psi^{\CY,+}_1(\alpha)=\alpha,\qquad
 \Psi^{\CY,+}_2(\alpha)=\frac{2\alpha}{5\t-5H},\qquad
 \Psi^{\LG,+}_\delta(\phi_{\frac i5})=\delta_{i,\delta}.
\end{equation}

	\subsubsection{Stable graphs and their contributions}
	\label{sss:package-graphs}

	Recall from Sect.~\ref{sec:geo:localization} that the fixed loci are indexed by localization graphs $\Theta$. After forgetting the map and the shift markings, we contract each genus-zero vertex over $0$ of valence at most two. The resulting stable graph $\Gamma=\Theta^{\mathrm{stab}}$ inherits the vertex labels and, at each flag (vertex-edge pair) $f$ over $\infty$, the degree $\delta_f$ of the corresponding edge of $\Theta$.

	\begin{definition}\label{def:Cont}
For a decorated stable graph $\Gamma$, the contribution $\Cont_\Gamma$ is the class on $\M_\Gamma=\prod_v\M_{g(v),n(v)}$ obtained by contracting the following tensors, summed over the vertex degrees and forgotten tails.
	\begin{itemize}
		\item \textbf{Vertices over $0$.} A vertex $v$ contributes
		$\Omega_{g(v),n(v)}^{\bullet,\t,\tau^\bullet}$,
		where $n(v)$ counts all flags at $v$.
		\item \textbf{Vertices over $\infty$.} A vertex $v$ contributes
		$\widehat\Omega_{g(v),\mu(v)}^{\bullet,\eff}$, where $\mu(v)$ records the degrees of all flags at $v$,
		\[
		 \widehat\Omega^{\CY,\eff}_{g,\mu}:=q^{|\mu|/5}\,\Omega^{\CY,\eff,J}_{g,\mu},\qquad
		 \widehat\Omega^{\LG,\eff}_{g,\mu}:=\Omega^{\LG,\eff,J}_{g,\mu},
		\]
		and
		\begin{multline}\label{eq:Omega-eff-J-mirror}
			\Omega_{g,\mu}^{\bullet,\eff,J}(\alpha_1,\dotsc,\alpha_n)
			:=(I_0^{\bullet,+})^{2g-2+\ell(\mu)}
			\sideset{}{'}\sum_\nu\frac{\epsilon^\bullet_{g,d}}{|\Aut(\nu)|}\\
			\pi_*\Omega_{g,\mu\sqcup\nu}^{\bullet,\eff,-}\Bigl(\alpha_1\otimes\dotsb\otimes\alpha_n\otimes\bigotimes_{i=1}^{\ell(\nu)}\Psi^{\bullet,+}_{\nu_i}(I^{\bullet,\t,+})\bigl(5(\t-H)/\nu_i\bigr)\Bigr).
		\end{multline}
		Here $\pi$ forgets the last $\ell(\nu)$ markings, and the sum runs over the finitely many partitions $\nu$ with all parts at least $2$.
		The integer $d$ is determined by $5d=2g-2+\ell(\mu)+\ell(\nu)-|\mu|-|\nu|$, see~\eqref{eq:punctured-balancing-condition}, and
		$\epsilon^\CY_{g,d}=(-1)^{1-g+5d}$, $\epsilon^\LG_{g,d}=(-1)^{5(1-g+d)}5^{2-2g}$.
		The factor $q^{|\mu|/5}$ collects a weight $q^{\delta/5}$ from each flag of degree $\delta$, see Sect.~\ref{ss:package-final}.
		\item \textbf{Edges.} A mixed edge of degree $\delta$ contributes the bivector
		\begin{equation*}
			\left(\frac{\mathscr S^\bullet_{\delta}}{z_\delta-\bar\psi_e}\otimes\mathrm{Id}\right)\Delta^{\bullet,\t},
		\end{equation*}
		where $\bar\psi_e$ is the cotangent line class of $\M_{g(v),n(v)}$ at the flag of $e$ over~$0$.
		An edge with both flags over $\infty$, possibly a loop, contributes
		\begin{equation*}
			\frac{(\mathscr S^\bullet_{\delta_1}\otimes\mathscr S^\bullet_{\delta_2})\Delta^{\bullet,\t}}{z_{\delta_1}+z_{\delta_2}},
		\end{equation*}
		where $z_{\delta_i}$ uses the hyperplane class $H_i$ at the $i$th flag.
		\item \textbf{Legs.} At the $i$th marking insert $\alpha_i$ over $0$ or $\mathscr S^\bullet_{\delta}(\alpha_i)$ over $\infty$.
	\end{itemize}
\end{definition}

Let $\Delta^\infty=\sum_{j=0}^4H^j\otimes H^{4-j}$. The adjoint maps $\Psi^{*,\bullet,+}_\delta\colon\sH^\infty\to\sH^\bullet$, characterized by
\[
 (\Psi^{\bullet,+}_\delta\otimes\mathrm{Id})\Delta^{\bullet,\t}=(\mathrm{Id}\otimes\Psi^{*,\bullet,+}_\delta)\Delta^\infty,
\]
are, for $\delta\le2$,
\begin{equation}\label{eq:edge-adjoints-small}
 \Psi^{*,\CY,+}_1(\alpha)=-\frac{\alpha}{5\t-5H},\qquad
 \Psi^{*,\CY,+}_2(\alpha)=-\frac{2\alpha}{(5\t-5H)^2},\qquad
 \Psi^{*,\LG,+}_\delta(\alpha)=\frac15\Bigl(\int_{\bP^4}\alpha\Bigr)\phi_{\frac{5-\delta}5}.
\end{equation}
By the adjoint property, a mixed edge of degree $\delta$ whose flag over $\infty$ carries $H^b$ amounts, in descendant form, to the special insertion $\Psi^{*,\bullet,+}_\delta\bigl(H^{4-b}/(z_\delta-\psi)\bigr)$ at its flag over~$0$, see Remark~\ref{rmk:insertion} and Step~1 in Sect.~\ref{ss:package-final}.

	\begin{remark}  \label{rmk_specialinsertions}
		The effective classes $\widehat\Omega^{\bullet,\eff}_{g,\mu}(H^{b_1},\dotsc,H^{b_n})$ vanish unless $\mu_i+b_i\le2$ for all~$i$, see Sect.~\ref{ss:package-original}.
		For the quintic, there are therefore only three cases
		of special insertions.
		We have $\delta \le 2$, and in $\Psi^{*,\bullet,+}_\delta\bigl(\alpha/(z_\delta-\psi)\bigr)$ with $\alpha=H^{4-b}$, for $\delta = 2$, we must have
		$\alpha = H^4$, while for $\delta = 1$, we can have $\alpha = H^3$ or
		$\alpha = H^4$.
		By~\eqref{eq:edge-adjoints-small}, these special insertions, including the smoothing denominator, are
		\begin{align*}
			\Psi^{*, \CY, +}_2{\!\left(\frac{H^4}{\tfrac{5(\t-H)}{2}-\psi}\right)}
			=& \frac{-2H^4}{(5\t - 5H)^2(-\psi + \frac{5\t - 5H}2)} \\
			\Psi^{*, \CY, +}_1{\!\left(\frac{H^4}{5(\t-H)-\psi}\right)}
			=& \frac{-H^4}{(5\t - 5H)(-\psi + 5\t - 5H)} \\
			\Psi^{*, \CY, +}_1{\!\left(\frac{H^3}{5(\t-H)-\psi}\right)}
			=& \frac{-H^3}{(5\t - 5H)(-\psi + 5\t - 5H)}
		\end{align*}
		on the Gromov--Witten side, and
		\begin{align*}
			\Psi^{*, \LG, +}_2{\!\left(\frac{H^4}{\tfrac{5(\t-H)}{2}-\psi}\right)}
			=& {\frac15}\int_{\bP^4} \frac{H^4}{-\psi + \frac{5\t - 5H}2} \phi_{\frac 35}
			= \frac{\phi_{\frac 35}}{{5(-\psi + \frac{5\t}2)}} \\
			\Psi^{*, \LG, +}_1{\!\left(\frac{H^4}{5(\t-H)-\psi}\right)}
			=& {\frac15}\int_{\bP^4} \frac{H^4}{-\psi + 5\t - 5H} \phi_{\frac 45}
			= \frac{\phi_{\frac 45}}{{5(-\psi + 5\t)}} \\
			\Psi^{*, \LG, +}_1{\!\left(\frac{H^3}{5(\t-H)-\psi}\right)}
			=& {\frac15}\int_{\bP^4} \frac{H^3}{-\psi + 5\t - 5H} \phi_{\frac 45}
			= \frac{\phi_{\frac 45}}{(-\psi + 5\t)^2}
		\end{align*}
		on the FJRW side.
	\end{remark}

	\subsection{An initial repackaging}
	\label{ss:package-original}

	We consider the proper push-forward of the localization formulas from
	Sect.~\ref{sec:geo:localization} under the forgetful map $\st$ to
	the moduli space of curves $\M_{g, n}$.
	In addition, we will introduce a shift by a state-space valued power
	series $\gamma(z) \in \sH^\bullet[\![z]\!]$.
	Given $\alpha_1, \dotsc, \alpha_n \in \sH^\bullet$, we consider the
	Gromov--Witten generating series
	\begin{equation}
		\label{eq:no-shift-cy}
		\sum_{k, d = 0}^\infty \frac{q^d}{k!} \st_* p_* \left(\prod_{i = 1}^n \ev_i^*(\alpha_i) \cup \prod_{i = n + 1}^{n + k} \ev_i^*(\gamma(\psi_i)) \cap [\sU_{g, n + k}(\fP^\CY, d)]^{\red, \t}\right),
	\end{equation}
	and the FJRW generating series
	\begin{equation}
		\label{eq:no-shift-lg}
		\sum_{k = 0}^\infty \frac 1{k!}
		\st_* p_* \left(\prod_{i = 1}^n \ev_i^*(\alpha_i) \cup \prod_{i = n + 1}^{n + k} \ev_i^*(\gamma(\psi_i)) \cap [\sU_{g, n + k}(\fP^\LG)]^{\red, \t}\right).
	\end{equation}
	Here, we recall that the $\psi$-classes are descendant $\psi$-classes.

	To organize the result, we define a \emph{stable graph} to be a
	connected graph with the set of vertices $V$ and the set of edges $E$
	together with the following data:
	\begin{enumerate}
		\item a partition of the set of vertices $V = V_0 \sqcup V_{\infty}$.
		All edges have at least one vertex in $V_\infty$.
		\item $g\colon V \to \ZZ_{\geq 0}$ assigns genus to each vertex.
		\item $\{1,2, \cdots, n\} \to V, i \mapsto v_i$ assigns the set of
		markings to each vertex.
		\item $\delta\colon \bigsqcup_{v \in V_\infty} H(v) \to \ZZ_{\ge 1}$ assigns a degree to each half-edge.
	\end{enumerate}
	The set $H(v)$ and the valence $n(v)$ for $v \in V$ are defined
	analogously as in Sect.~\ref{sec:geo:localization}.
	Now, $\mu(v)$ for $v \in V_\infty$ is the partition defined via $\delta|_{H(v)}$.
	The graph is required to satisfy stability $2g(v) - 2 + n(v) > 0$ for
	every vertex $v$.
	We also have the global condition
	\begin{equation*}
		g = h^1(\Gamma) + \sum_{v \in V} g(v).
	\end{equation*}

	The map $\st$ induces an assignment $\Theta \mapsto \Gamma$ of a stable graph from any
	localization graph of Sect.~\ref{sec:geo:localization}, obtained by
	contracting the vertices $v \in V_0$ with $g(v) = 0$ and with at most two flags other than the shift markings.
	In the following, we will use superscripts ``stab'' to denote the data
	of the stable graph corresponding to a localization graph.
	For instance, we have $V_\infty^{\text{stab}} = V_\infty$,
	$V_0^{\text{stab}} \subset V_0$.
	Edges in $E^{\text{stab}}$ either correspond to edges in $E$ or they
	correspond to pairs of edges in $E$ connected to a contracted vertex.

	Each stable graph $\Gamma$ defines a stratum of the moduli space of
	curves defined as the image of the gluing map
	\begin{equation*}
		\iota_\Gamma\colon \M_\Gamma \to \M_{g, n},
	\end{equation*}
	where
	\begin{equation*}
		\M_\Gamma = \prod_{v \in V} \M_{g(v), n(v)}.
	\end{equation*}

	The contributions to the localization formula of those vertices of
	$\Theta$ that are contracted in $\Gamma$ are closely related to well-known generating series in genus
	zero Gromov--Witten theory.
	We collect their definitions here.

	They involve the inverse
	\begin{align*}
		\Delta^{\CY, \t, -}
		=& \frac{1 \otimes H^4 + \dotsb + H^4 \otimes 1}{5\t - 5H}, \\
		\Delta^{\LG, \t, -}
		=& 5 \sum_{i = 1}^4 \phi_{\frac i5} \otimes \phi_{\frac{5 - i}5} + 5 \t^{-5} \phi_0 \otimes \phi_0
	\end{align*}
	of the twisted pairing \eqref{eq:twisted-pairing}.

	Contributions of a contracted vertex $v$ with $g(v) = 0$ are related to
	\begin{itemize}
		\item (in the case $n(v) = 1$) the $J$-function
		\begin{equation*}
			J_{\bullet, \t, \gamma, -}(z)
			= z\mathbf 1 + \gamma(-z)
			+ \Blla \frac{\Delta^{\bullet, \t, -}}{z - \psi}\Brra^{\bullet,\t,\gamma,-}_{0,1},
		\end{equation*}
		\item (in the case $n(v) = 2$, with one edge and one marking at $v$) the operator $S^*(z)$
		\begin{equation*}
			S_{\bullet, \t, \gamma, -}^*(z)(\alpha)
			= \alpha
			+ \Blla \frac{\Delta^{\bullet, \t, -}}{z - \psi}, \alpha\Brra^{\bullet,\t,\gamma,-}_{0,2},
		\end{equation*}
		\item (in the case $n(v) = 2$, and there are two edges at $v$) the
		$V$-bivector
		\begin{equation*}
			V_{\bullet, \t, \gamma, -}(z, w)
			= \frac{\Delta^{\bullet, \t, -}}{z + w}
			+ \Blla \frac{\Delta^{\bullet, \t, -}}{z - \psi}, \frac{\Delta^{\bullet, \t, -}}{w - \psi}\Brra^{\bullet,\t,\gamma,-}_{0,2}.
		\end{equation*}
	\end{itemize}

	We define homomorphisms
	$\Psi^{\bullet, -}_\delta\colon \sH^\bullet \to \sH^\infty$
	capturing the edge contributions \eqref{eq:cy-edge} and
	\eqref{eq:lg-edge}, diagonal classes, and additional factors of
	$(5\t - 5H)$ and {$\t^5$} via
	\begin{align*}
		\Psi^{\CY, -}_\delta(\alpha)
		&= \frac{\alpha(5\t - 5H)}{\prod_{j = 1}^{\delta} \frac{5j(\t - H)}{\delta}} \\
		\Psi^{\LG, -}_\delta(\phi_{\frac i5})
		&= \frac{1}{\prod_{j = 1}^{\lfloor\delta/5\rfloor} \left(H + \frac{5j(\t - H)}{\delta}\right)^5} \cdot
		\begin{cases}
			\t^5 \cdot 1, & \text{if }i = 0\text{ and }i \equiv \delta \pmod{5}, \\
			1, & \text{if }i \neq 0\text{ and }i \equiv \delta \pmod{5} \\
			0, & \text{else,}
		\end{cases}
	\end{align*}
	and linearity.
        {For the two cases} $\delta = 1$ and $\delta = 2$, the only ones needed by Remark~\ref{rmk_specialinsertions}, these simplify as follows:
        \begin{align*}
          \Psi^{\CY, -}_1(\alpha) &= \alpha, \qquad \Psi^{\CY, -}_2(\alpha) = \frac{2\alpha}{5\t - 5H} \\
          \Psi^{\LG, -}_\delta(\phi_{\frac i5}) &= \delta_{i, \delta}
        \end{align*}

	With these definitions in place, we can write down the localization formulas for
	\eqref{eq:no-shift-cy} and \eqref{eq:no-shift-lg}.

	They take the form of a graph sum
	\begin{equation}
		\label{eq:no-shift-graph-sum}
		\sum_\Gamma \frac 1{|\Aut(\Gamma)|} \iota_{\Gamma, *} \left(\bigotimes_{v \in V_0(\Gamma)} \Omega_{g(v), n(v)}^{\bullet, \t, \gamma, -} \otimes \bigotimes_{v \in V_\infty(\Gamma)} \Omega_{g(v), \mu(v)}^{\bullet, \eff, J, -}\right)(\dots)
	\end{equation}
	similar to those appearing in \cite[Sect.~2.1]{PPZ15}.
	The contribution of each graph is a contraction of (cohomology-valued)
	multilinear forms with multivectors.
	The multilinear forms are the $n$-forms
	\begin{equation*}
		\Omega_{g, n}^{\bullet, \t, \gamma, -}(\alpha_1, \dotsc, \alpha_n)
		= \sum_{k = 0}^\infty \frac 1{k!} {(\pi_k)_*\Omega_{g,n+k}^{\bullet,\t,-}}(\alpha_1, \dotsc, \alpha_n, \gamma(\psi_{n + 1}), \dotsc, \gamma(\psi_{n + k})),
	\end{equation*}
	{where $\pi_k$ forgets the last $k$ markings, and these forms extend} $\Omega_{g, n}^{\bullet, \t, -}$ from
	Sect.~\ref{sec:geo:twisted} that take arguments from $\sH^\bullet$
	(and are extended to also allow for \emph{descendant} $\psi$-classes),
	and a variant $\Omega_{g, \mu}^{{\bullet,\eff,J,-}}$ of the $n$-forms
	\begin{align*}
		\Omega_{g, \mu}^{\CY, \eff, -}(\alpha_1, \dotsc, \alpha_n)
		=& \sum_{d = 0}^\infty q^d \st_*\left(\prod_{i = 1}^n \ev_i^*(\alpha_i) \cap \frac{5\t}{-5\t - \psi_{\min}} [\sU_{g, \mu}^\curlyvee(\infty_{\fP^\CY}, d)]^\red\right) \\
		\Omega_{g, \mu}^{\LG, \eff, -}(\alpha_1, \dotsc, \alpha_n)
		=& \sum_{d = 0}^\infty \st_*\left(\prod_{i = 1}^n \ev_i^*(\alpha_i) \cap {\frac{5\t}{-\t-\psi_{\min}}} [\sU_{g, \mu}^\curlyvee(\infty_{\fP^\LG}{,d})]^\red\right)
	\end{align*}
	defined\footnote{Note that \eqref{eq:punctured-balancing-condition} implies
		that the sum over $d$ has only a single summand.
		In both forms, $\ev_i$ evaluates the punctured R-map at the $i$th marking and projects to $\bP^4$. The map $\st$ stabilizes the underlying curve.}
	for $\alpha_1, \dotsc, \alpha_n \in \sH^\infty$ via
	\begin{multline}
		\label{eq:Omega-eff-J}
		\Omega_{g, \mu}^{\bullet, \eff, J, -}(\alpha_1, \dotsc, \alpha_n) \\
		= \sum_\nu \frac 1{|\Aut(\nu)|} \pi_* {\Omega_{g,\mu\sqcup\nu}^{\bullet,\eff,-}}\left(\alpha_1 \otimes \dotsb \otimes \alpha_n \otimes \bigotimes_{i = 1}^{\ell(\nu)} (\Psi^{\bullet, -}_{\nu_i}(J_{\bullet, \t, \gamma, -}) - z\delta_{\nu_i, 1})\left(\frac{5\t - 5H}{\nu_i}\right)\right).
	\end{multline}
	Here, $\mu$ and $\nu$ are partitions with $\ell(\mu) = n$, and $\pi$
	forgets the last $\ell(\nu)$ markings.

\emph{Proof of the vanishing in Remark~\ref{rmk_specialinsertions}.}
For insertions $H^{b_i}$ at infinity flags of contact $\delta_i$ on the GW side, the remaining virtual dimension before inserting powers of $\psi_{\min}$ is $\sum_i(2-\delta_i-b_i)$ \cite[(9.8) and the proof of Proposition~9.21]{CJR22P}.
If $\delta_j+b_j>2$, forget the $(1,0)$ flags one at a time, applying the unit equation~\cite[Theorem~8.4, (8.8)]{CJR22P} to each power of $\psi_{\min}$. Balancing~\eqref{eq:punctured-balancing-condition} gives $g\ge1$, so keeping the $j$th flag ensures stability.
Both the pullback and the boundary terms come from classes with one fewer marking. In each boundary term, one of the remaining insertions is multiplied by a power of $\psi_{\mathrm{DF}}$, a multiple of $H$~\cite[(8.1)]{CJR22P}.
The remaining insertion degrees can only increase, so once all $(1,0)$ flags have been forgotten, every summand in the dimension count is nonpositive and the $j$th stays negative. Hence the class vanishes. The LG case follows by the projection formula and~\cite[Corollary~9.33 and Lemma~9.34]{CJR22P}.

In~\eqref{eq:Omega-eff-J-mirror}, expand each forgotten $J$-tail in powers of $H$ and apply this vanishing to all markings in $\mu\sqcup\nu$ before taking $\pi_*$. At a forgotten marking, $\nu_i\ge2$ and $\nu_i+b_i\le2$ force $\nu_i=2$ and $b_i=0$.
Thus $\delta_i+b_i\le2$ for every contributing flag, and dualizing $H^{b_i}$ to $H^{4-b_i}$ gives the three cases of Remark~\ref{rmk_specialinsertions}.

	The arguments ``$\dots$'' of the multilinear forms in
	\eqref{eq:no-shift-graph-sum} are to be filled with:
	\begin{itemize}
		\item At the $i$th marking, put the vector $\alpha_i$ if
		$v_i \in V_0$, and put the vector
		\begin{equation*}
			{\left.\Psi^{\bullet,-}_{\delta(h_i)}\!\left(S^*_{\bullet,\t,\gamma,-}(z)\alpha_i\right)\right|_{z=5(\t-H)/\delta(h_i)}},
		\end{equation*}
		if $v_i \in V_\infty$, where $h_i$ is the associated half-edge.
		\item At an edge $e$ connecting a vertex $v_\infty \in V_\infty$ to a vertex
		$v_0 \in V_0$, put the bivector
		\begin{equation*}
			\left(\frac{\Psi^{\bullet, -}_{\delta(h_e)}}{-\psi_e + \frac{5\t - 5H}{\delta(h_e)}} \otimes \mathrm{Id}\right)\Delta^{\bullet, \t, -},
		\end{equation*}
		where $h_e$ is the half-edge at $v_\infty$ corresponding to $e$.
		\item At an edge $e$ connecting two vertices
		$v, v' \in V_\infty$, put the bivector
		\begin{equation*}
			((\Psi^{\bullet, -}_{\delta(h_v)} \otimes \Psi^{\bullet, -}_{\delta(h_{v'})}) (V_{\bullet, \t, \gamma, -}))\left(\frac{5\t - 5H}{\delta(h_v)}, \frac{5\t - 5H}{\delta(h_{v'})}\right),
		\end{equation*}
		where $h_v$ and $h_{v'}$ denote the two half-edges of $e$, at $v$
		and $v'$, respectively.
	\end{itemize}

Grouping the localization graphs by their stabilization $\Gamma$ gives \eqref{eq:no-shift-graph-sum}, with unmarked tails, marked tails and bridges contributing $J$, $S^*$ and $V$, respectively.
Permuting the unmarked tails of equal degree gives the factor $1/|\Aut(\nu)|$ in \eqref{eq:Omega-eff-J}, leaving $1/|\Aut(\Gamma)|$.

In the FJRW case, the diagonal of the rigidified sector contributes $5/r_e$.
Since $c(e)=\delta(e)r_e/5$, the smoothing factors in \eqref{eq:loc-stable} and \eqref{eq:loc-node} supply the compensating factor $r_e$, giving the coefficient $5$ of the inverse pairing.
Here integration over the sector cancels one diagonal factor at each nodal or marked unstable vertex.

	\begin{remark}
		\label{rmk:insertion}
		We packaged the localization formula in a way that views the edge
		terms in the localization formula as insertions into the forms
		$\Omega_{g, \mu}^{{\bullet,\eff,J,-}}$.
		We may reformulate the formula in terms of insertions into the
		twisted theory.
		For this, we introduce the homomorphisms
		$\Psi^{*, \bullet, -}_\delta\colon \sH^\infty \to
		\sH^\bullet$ defined via
		\begin{align*}
			\Psi^{*, \CY, -}_\delta(\alpha)
			&= \frac{\alpha}{\prod_{j = 1}^{\delta} \frac{5j(\t - H)}{\delta}} \\
			\Psi^{*, \LG, -}_\delta(\alpha)
			&= 5 \left(\int_{\bP^4} \frac{\alpha}{\prod_{j = 1}^{\lfloor\delta/5\rfloor} \left(H + \frac{5j(\t - H)}{\delta}\right)^5}\right)
			\cdot
			\begin{cases}
				\phi_{\frac{5 - \delta}5} & \text{if }\delta \not\equiv 0 \pmod{5} \\
				\phi_0 & \text{if }\delta \equiv 0 \pmod{5} \\
			\end{cases}
		\end{align*}
		Then, we have the adjoint property
		\begin{equation*}
			(\Psi^{\bullet, -}_\delta \otimes \mathrm{Id}_{\sH^\bullet}) \Delta^{\bullet, \t, -}
			= (\mathrm{Id}_{\sH^\infty} \otimes \Psi^{*, \bullet, -}_\delta) \Delta^\infty,
		\end{equation*}
		where
		\begin{equation*}
			\Delta^\infty = 1 \otimes H^4 + H \otimes H^3 + \dotsb + H^4 \otimes 1.
		\end{equation*}
		In particular, we have
		\begin{equation*}
			\left(\frac{\Psi^{\bullet, -}_{\delta}}{-\psi + \frac{5\t - 5H}{\delta}} \otimes \mathrm{Id}_{\sH^\bullet}\right)\Delta^{\bullet, \t, -}
			= \left(\frac{\mathrm{Id}_{\sH^\infty}}{-\psi + \frac{5\t - 5H}{\delta}} \otimes \Psi^{*, \bullet, -}_\delta\right) \Delta^\infty.
		\end{equation*}
		Pairing with an element $\alpha \in \sH^\infty$, we see that edges
		in the localization graph lead to special insertions of the form
		\begin{equation*}
			\Psi^{*, \bullet, -}_\delta\left(\frac{\alpha}{-\psi + \frac{5\t - 5H}{\delta}}\right)
		\end{equation*}
		into the twisted theory.
		For a mixed edge, the term $H^j\otimes H^{4-j}$ in $\Delta^\infty$ gives $H^j$ at $\infty$ and the above insertion with $\alpha=H^{4-j}$ at $0$.
	\end{remark}

	\subsection{Mirror shift}
	\label{ss:package-mirror}

	A special shift $\gamma(z)$ simplifies the formula for
	$\Omega_{g, \mu}^{{\bullet,\eff,J,-}}$.
	In particular, it will make all but finitely many terms in the sum
	over $\nu$ in \eqref{eq:Omega-eff-J} vanish.

	For this, introduce the $I$-functions
	\begin{align*}
		I^{\CY,\t, -}(z)
		&= z\sum_{d\geq 0} q^d \frac{\prod_{k=1}^{5d}(5\t - 5H - kz)}{\prod_{k=1}^d (H+kz)^5}, \\
		I^{\LG,\t, -}(z)
		&= z \sum_{a\geq 0}\frac{t^a}{a!z^a} \prod_{\substack{0< l < \frac{a+1}5 \\ \langle l \rangle = \langle \frac{a+1}{5}\rangle}} \!\! (\t - lz)^5 \phi_{\frac{a+1}5},
	\end{align*}
	and set
	\begin{equation*}
		{\bar\tau}^{\bullet, -} = [z + I^{\bullet, \t, -}(-z)]_+,
	\end{equation*}
	in which $[\cdot]_+$ stands for taking the part with non-negative
	powers of $z$.
	In the notation of Chiodo--Iritani--Ruan, we take $\lambda=-5\t$, $v=-q$ in GW theory and $u=-t$ in FJRW theory.
	The twisted mirror theorem~\cite[Theorem~5.12, $\nu=0$]{CIR14}, together with the divisor equation in GW theory and the dilaton equation in both theories, gives
	\begin{equation*}
		J_{\bullet, \t,  {\bar\tau}^{\bullet, -}, -}(z) = I^{\bullet, \t, -}(z),
	\end{equation*}
	and in particular
	\begin{equation*}
		(\Psi^{\bullet, -}_1 J_{\bullet, \t, {\bar\tau}^{\bullet, -}, -})(5\t - 5H)
		= 5\t - 5H.
	\end{equation*}

	Thus, for $\gamma(z) = {\bar\tau}^{\bullet, -}(z)$, we can write
	\begin{multline*}
		\Omega_{g, \mu}^{{\bullet,\eff,J,-}}(\alpha_1, \dotsc, \alpha_n) \\
		= \sideset{}{'}\sum_\nu \frac 1{|\Aut(\nu)|} \pi_* {\Omega_{g,\mu\sqcup\nu}^{\bullet,\eff,-}}\left(\alpha_1 \otimes \dotsb \otimes \alpha_n \otimes \bigotimes_{i = 1}^{\ell(\nu)} (\Psi^{\bullet, -}_{\nu_i}(I^{\bullet, \t, -}))\left(\frac{5\t - 5H}{\nu_i}\right)\right),
	\end{multline*}
	where the sum only involves partitions $\nu$ with parts at least $2$,
	{and is finite since \eqref{eq:punctured-balancing-condition} gives $5d+\sum_j(\nu_j-1)=2g-2+\ell(\mu)-|\mu|$.}

	\subsection{Signs}
	\label{ss:package-signs}

	We now introduce signs and factors to relate the log GLSM generating
	series to those of ordinary Gromov--Witten and FJRW theory.
	We thus consider the localization formula for the Gromov--Witten
	generating series $F^{\CY,\t}_{g,n}(\alpha)$ of~\eqref{eq:GW-graph-sum-plus}
	and the FJRW generating series $F^{\LG,\t}_{g,n}(\alpha)$ of~\eqref{eq:FJRW-graph-sum-plus},
	where in the FJRW case the $\alpha_i$ are of the form
	$\alpha_i = \phi_{\frac{m_i}5}$ with $m_i \neq 0$.

	These generating series admit the non-equivariant limit
	\begin{equation*}
		\Omega_{g, n}^{\bullet, \bar\tau^{\bullet, +}|_{\t=0}}(\alpha_1, \dotsc, \alpha_n),
	\end{equation*}
	where
	\begin{equation*}
		\bar\tau^{\CY, +} = \bar\tau^{\CY, -}|_{q \mapsto -q},
	\end{equation*}
	and
	\begin{equation*}
		\bar\tau^{\LG, +} = \sigma(\bar\tau^{\LG, -})|_{t \mapsto -t},
	\end{equation*}
	with $\sigma$ as in~\eqref{eq:sigma}.
	Since $\sigma$ is an involution commuting with $t\mapsto -t$, the shifts $\bar\tau^{\CY,+}$ and $\sigma(\bar\tau^{\LG,+})$ in \eqref{eq:GW-graph-sum-plus} and \eqref{eq:FJRW-graph-sum-plus} are $\bar\tau^{\CY,-}|_{q\mapsto-q}$ and $\bar\tau^{\LG,-}|_{t\mapsto-t}$, respectively.

	We follow the discussion in the previous subsections.
	First, let $\Theta$ be a localization graph of
	Sect.~\ref{sec:geo:localization} (not yet stabilized).
	We do not include the half-edges corresponding to the last $k$
	markings.
	Then, on the Gromov--Witten side, note the identity
	\begin{align*}
		(-1)^{1 - g + 5d}
		= (-1)^{|E|} \prod_{v \in V} (-1)^{1 - g(v) + 5d(v)}
	\end{align*}
	for the cosection sign.
	We will thus move a factor of $(-1)^{1 - g(v) + 5d(v)}$ into the
	contribution of each vertex.
	In the case of vertices in $V_0$, this sign changes
	$\langle\rangle_0^{\CY, \t, -}$ to $\langle\rangle_0^{\CY, \t, +}$,
	and $\Omega^{\CY, \t, \gamma, -}_{g, n}$ to
	$\Omega^{\CY, \t, \gamma, +}_{g, n}$.
	In the case of vertices in $V_\infty$, we just set
	\begin{equation*}
		\Omega^{\CY, \eff, +}_{g, \mu} := (-1)^{1 - g + 5d} \Omega^{\CY, \eff, -}_{g, \mu}.
	\end{equation*}
	To address the factor $(-1)^{|E|}$, we also replace the
	$\Delta^{\CY, \t, -}$ by
	\begin{equation*}
		\Delta^{\CY, \t, +}
		= \frac{1 \otimes H^4 + \dotsb + H^4 \otimes 1}{5H - 5\t},
	\end{equation*}
	and correspondingly define $J_{\CY, \t, \gamma, +}$,
	$S^*_{\CY, \t, \gamma, +}$ and $V_{\CY, \t, \gamma, +}$.
	We set $\Psi^{\CY, +}_\delta = \Psi^{\CY, -}_\delta$, while due to the
	definition of $\Delta^{\CY, \t, +}$, we set
	$\Psi^{*, \CY, +}_\delta = -\Psi^{*, \CY, -}_\delta$ for
	the homomorphism from Remark~\ref{rmk:insertion}.
	We now use the $I$-function
	\begin{equation*}
		I^{\CY, \t, +}(z)
		= z\sum_{d\geq 0} q^d \frac{\prod_{k=1}^{5d}(5H - 5\t + kz)}{\prod_{k=1}^d (H+kz)^5}
		= I^{\CY, \t, -}(z)|_{q \mapsto -q}.
	\end{equation*}

	We now move to the FJRW side.
	Note the identities
	\begin{equation*}
		(-1)^{3 - 3g + n - \sum_i m_i}
		= (-1)^{5|E_0|} \prod_{v \in V} (-1)^{3 - 3g(v) + n(v) - |\vec m_v|},
	\end{equation*}
        where $E_0$ is the set of broad edges $e$, i.e. such that $5 | \delta(e)$, and
	\begin{equation}
		\label{eq:FJRW-r-factor}
		5^{2 - 2g}
		= 5^{-2|E|} \prod_{v \in V} 5^{2 - 2g(v)}.
	\end{equation}
	We thus move a factor of
	\begin{equation*}
		(-1)^{5(1 - g(v) + \frac{2g(v) - 2 + n(v) - |\vec m_v|}5)} \cdot (-1)^{5 |E_v \cap E_0|} \cdot 5^{2 - 2g(v)},
	\end{equation*}
	into the contribution of each vertex in $V_0$, where $E_v$ denotes the set of edges at $v$, and a factor of
	\begin{equation*}
		(-1)^{5(1 - g(v) + \frac{2g(v) - 2 + n(v) - |\vec m_v|}5)} \cdot 5^{2 - 2g(v)}
	\end{equation*}
	into the contribution of each vertex in $V_\infty$.
	Again, in the case of vertices in $V_0$,
	this factor changes
	$\langle\rangle_0^{\LG, \t, -}$ to $\langle\rangle_0^{\LG, \t, +}$,
	and $\Omega^{\LG, \t, \gamma, -}_{g, n}$ to
	$\Omega^{\LG, \t, \gamma, +}_{g, n}$.
	In the case of vertices in $V_\infty$, we split the factor into a product
	\begin{equation*}
		(-1)^{5(1 - g(v) + \frac{2g(v) - 2 + n(v) - |\vec m_v|}5)} \cdot 5^{2 - 2g(v)}
		= (-1)^{5(1 - g(v) + \frac{2g(v) - 2 + n(v) - |\mu(v)|}5)} \cdot 5^{2 - 2g(v)} \cdot (-1)^{\sum 5 \lfloor \frac{\mu_i}5 \rfloor},
	\end{equation*}
	and set
	\begin{equation*}
		\Omega^{\LG, \eff, +}_{g, \mu} := (-1)^{5(1 - g + \frac{2g - 2 + \ell(\mu) - |\mu|}5)} 5^{2 - 2g} \Omega^{\LG, \eff, -}_{g, \mu},
	\end{equation*}
	and
	\begin{equation*}
		\Psi^{\LG, +}_\delta(\phi_{\frac i5})
		= \frac{1}{\prod_{j = 1}^{\lfloor\delta/5\rfloor} \left(-H + \frac{5j(H - \t)}{\delta}\right)^5} \cdot
		\begin{cases}
			(-\t)^5 \cdot 1, & \text{if }i = 0\text{ and }i \equiv \delta \pmod{5}, \\
			1, & \text{if }i \neq 0\text{ and }i \equiv \delta \pmod{5} \\
			0, & \text{else.}
		\end{cases}
	\end{equation*}
	The factor $(-\t)^5$ compensates for the broad-sector term in the inverse pairing
	\begin{equation*}
		\Delta^{\LG, \t, +}
		= \frac 15 \sum_{i = 1}^4 \phi_{\frac i5} \otimes \phi_{\frac{5 - i}5} + \frac 15 (-\t)^{-5} \phi_0 \otimes \phi_0,
	\end{equation*}
	which also addresses the remaining power of $5$ from
	\eqref{eq:FJRW-r-factor}.
	For the homomorphism from Remark~\ref{rmk:insertion}, we set
	\begin{equation*}
		\Psi^{*, \LG, +}_\delta(\alpha)
		= \left(\int_{\bP^4} \frac{\alpha}{\prod_{j = 1}^{\lfloor\delta/5\rfloor} \left(-H + \frac{5j(H - \t)}{\delta}\right)^5}\right)
		\cdot{\frac15}
		\begin{cases}
			\phi_{\frac{5 - \delta}5} & \text{if }\delta \not\equiv 0 \pmod{5} \\
			\phi_0 & \text{if }\delta \equiv 0 \pmod{5} \\
		\end{cases}
	\end{equation*}
Indeed, contraction with the inverse metric contributes $1/5$ in a narrow sector. In the broad sector the factor $(-\t)^5$ cancels $(-\t)^{-5}$ in the inverse metric. Sector indices are read modulo~$5$.

For $\delta<5$ the products over $j$ are empty, so $\Psi^{\LG,+}_\delta=\Psi^{\LG,-}_\delta$. Together with $\Psi^{\CY,+}_\delta=\Psi^{\CY,-}_\delta$ and the simplifications in Sect.~\ref{ss:package-original}, this proves~\eqref{eq:edge-maps-small}. For $\delta\le2$, the definitions of $\Psi^{*,\bullet,+}_\delta$ give~\eqref{eq:edge-adjoints-small}, and the adjoint property follows from that of Remark~\ref{rmk:insertion} and $\Delta^{\bullet,\t,+}=\Delta^{\bullet,\t}$.

	We furthermore set
	\begin{equation*}
		I^{\LG, \t, +}(z)
		= z \sum_{a\geq 0}\frac{t^a}{a!z^a} \prod_{\substack{0< l < \frac{a+1}5 \\ \langle l \rangle = \langle \frac{a+1}{5}\rangle}} \!\! (lz - \t)^5 \phi_{\frac{a+1}5},
	\end{equation*}
	so that
	\begin{equation*}
		I^{\LG, \t, +}(z) = \sigma\bigl(I^{\LG, \t, -}(z)\bigr)\big|_{t \mapsto -t}.
	\end{equation*}

Thus, for $\bullet=\CY$ or $\LG$, the generating series~\eqref{eq:GW-graph-sum-plus} and~\eqref{eq:FJRW-graph-sum-plus} admit the graph sum
\begin{equation*}
 \sum_\Gamma \frac{1}{|\Aut(\Gamma)|}\,\iota_{\Gamma,*}
 \left(
 \bigotimes_{v\in V_0(\Gamma)}
 \Omega_{g(v),n(v)}^{\bullet,\t,\bar\tau^{\bullet,+},+}
 \otimes
 \bigotimes_{v\in V_\infty(\Gamma)}
 \Omega_{g(v),\mu(v)}^{\bullet,\eff,J,+}
 \right)(\dots),
\end{equation*}
with the multilinear forms and arguments defined as in~\eqref{eq:no-shift-graph-sum} using the plus conventions above.
In particular, $\Omega_{g,\mu}^{\bullet,\eff,J,+}$ is defined analogously to~\eqref{eq:Omega-eff-J}.

	\subsection{Final repackaging}
	\label{ss:package-final}

The twisted $I$-functions in~\eqref{eq:twistedIfunction1} and~\eqref{eq:twistedIfunction2} are related to those of Sect.~\ref{ss:package-signs} by
	\begin{align*}
		I^{\CY,\t}(z)&=q^{(H-\t)/z}I^{\CY,\t,+}(z),&
		I_0^{\CY,+}&{}=I_0^\CY,\\
		I^{\LG,\t}(z)&=-\frac t5 I^{\LG,\t,+}(z),&
		I_0^{\LG,+}&{}=-\frac 5t I_0^\LG.
	\end{align*}
In particular $I_1^{\bullet,\t,+}/I_0^{\bullet,+}$ equals $\tau^\LG$ on the LG side and $\tau^\CY-(H-\t)\log q$ on the CY side.

We now deduce Theorem~\ref{thm:stable-graph-localization} from the graph sums of Sect.~\ref{ss:package-signs}.
There, the vertices over $0$ carry $\Omega^{\bullet,\t,\bar\tau^{\bullet,+},+}_{g(v),n(v)}$ with descendant classes $\psi_e$ at the mixed edges, the vertices over $\infty$ carry $\Omega^{\bullet,\eff,J,+}_{g,\mu}$, and the edges and legs carry $\Delta^{\bullet,\t,+}$, $\Psi^{\bullet,+}_\delta$, $S^*_{\bullet,\t,\bar\tau^{\bullet,+},+}$ and $V_{\bullet,\t,\bar\tau^{\bullet,+},+}$, with the Novikov weight $q^d$ on the CY side.
By~\eqref{eq:twisted-pairing}, $\Delta^{\bullet,\t,+}=\Delta^{\bullet,\t}$, and by~\eqref{eq:serre-sign} and~\eqref{eq:deftwistlg}, the plus twisted theory is the twisted theory of Sect.~\ref{sec:geo:twisted}: $\Omega^{\bullet,\t,+}_{g,n}=\Omega^{\bullet,\t}_{g,n}$.
We write $S_+(z)$ for the adjoint of $S^*_+(z):=S^*_{\bullet,\t,\bar\tau^{\bullet,+},+}(z)$ and $V_+:=V_{\bullet,\t,\bar\tau^{\bullet,+},+}$.
All series below are evaluated at $z=z_\delta$ degree by degree in $q$ or $t$, where $z_\delta$ is invertible since $H$ is nilpotent.

\emph{Step 1: descendants to ancestors.}
At a vertex over $0$, the ancestor--descendant relation replaces a descendant insertion $\gamma(\psi)$ by the ancestor insertion $[S_+(\bar\psi)\gamma(\bar\psi)]_+$.
By Remark~\ref{rmk:insertion}, a mixed edge of degree $\delta$ inserts $\Psi^{*,\bullet,+}_\delta\bigl(\alpha/(z_\delta-\psi)\bigr)$ at its flag over $0$, paired with the dual of $\alpha\in\sH^\infty$ over $\infty$.
Expanding in $w$ gives $[S_+(w)/(z_\delta-w)]_+=S_+(z_\delta)/(z_\delta-w)$. By the adjoint property of Remark~\ref{rmk:insertion} and adjointness of $S_+$ and $S^*_+$, the mixed edge therefore contributes
\[
 \left(\frac{\Psi^{\bullet,+}_\delta S^*_+(z_\delta)}{z_\delta-\bar\psi_e}\otimes\mathrm{Id}\right)\Delta^{\bullet,\t}.
\]

\emph{Step 2: bridges.}
By the genus-zero identity $(z+w)V_+(z,w)=(S^*_+(z)\otimes S^*_+(w))\Delta^{\bullet,\t}$, an edge with both flags over $\infty$ contributes $(\Psi^{\bullet,+}_{\delta_1}S^*_+(z_{\delta_1})\otimes\Psi^{\bullet,+}_{\delta_2}S^*_+(z_{\delta_2}))\Delta^{\bullet,\t}/(z_{\delta_1}+z_{\delta_2})$.
After Steps~1 and~2, every flag over $\infty$ carries $\Psi^{\bullet,+}_\delta S^*_+(z_\delta)$, and the vertices over $0$ carry only ancestor classes.

\emph{Step 3: dilaton.}
We have $\bar\tau^{\bullet,+}=I_1^{\bullet,\t,+}+(1-I_0^{\bullet,+})z\mathbf 1$. For ancestor insertions, the dilaton equation gives
\[
 \Omega^{\bullet,\t,\bar\tau^{\bullet,+},+}_{g,n}=(I_0^{\bullet,+})^{-(2g-2+n)}\,\Omega^{\bullet,\t,I_1^{\bullet,\t,+}/I_0^{\bullet,+},+}_{g,n}.
\]
Differentiating $J_{\gamma+(1-\lambda)z\mathbf1}=\lambda J_{\gamma/\lambda}$ in a primary direction with $\lambda$ fixed shows that $S^*_+$ is unchanged when $\bar\tau^{\bullet,+}$ is replaced by $I_1^{\bullet,\t,+}/I_0^{\bullet,+}$.
Since $\sum_v(2g(v)-2+n(v))=2g-2+n$, multiplying the graph sum by $(I_0^{\bullet,+})^{2g-2+n}$ removes these powers at the vertices over $0$ and leaves $(I_0^{\bullet,+})^{2g-2+\ell(\mu)}$ at each vertex over $\infty$.
By the mirror shift of Sect.~\ref{ss:package-mirror} in the plus normalization, $J_{\bullet,\t,\bar\tau^{\bullet,+},+}=I^{\bullet,\t,+}$. Hence $(I_0^{\bullet,+})^{2g-2+\ell(\mu)}\Omega^{\bullet,\eff,J,+}_{g,\mu}$ is~\eqref{eq:Omega-eff-J-mirror}, written out with $\Omega^{\bullet,\eff,+}_{g,\mu\sqcup\nu}=\epsilon^\bullet_{g,d}\,\Omega^{\bullet,\eff,-}_{g,\mu\sqcup\nu}$. On the LG side, the sign $(-1)^{\sum5\lfloor\mu_i/5\rfloor}$ split off at the vertices over $\infty$ in Sect.~\ref{ss:package-signs} is absorbed into $\Psi^{\LG,+}_\delta$, since each of the $\lfloor\delta/5\rfloor$ factors in its denominator changes sign.

\emph{Step 4: the logarithmic term.}
On the LG side, $I_1^{\LG,\t,+}/I_0^{\LG,+}=\tau^\LG$ and $S^*_+=S^{\LG,\t}(z)^*$. On the CY side, the divisor and string equations for ancestor insertions show that the shift by $(H-\t)\log q$ only replaces the Novikov weight $q^d$. Thus
\[
 \Omega^{\CY,\t,\tau^\CY-(H-\t)\log q,+}_{g,n}\text{ (with $q^d$)}=\Omega^{\CY,\t,\tau^\CY}_{g,n}\text{ (without $q^d$)}.
\]
For the genus-zero descendants in $S^*$, the same equations give the factor $q^{(\t-H)/z}$, as for $I^{\CY,\t}=q^{(H-\t)/z}I^{\CY,\t,+}$:
\[
 S^*_+(z)=q^{(\t-H)/z}\,S^{\CY,\t}(z)^*.
\]
At $z=z_\delta$ this factor is the scalar $q^{\delta/5}$. Each flag over $\infty$ carries exactly one such factor, and collecting them at the adjacent vertex gives $q^{|\mu|/5}\Omega^{\CY,\eff,J}_{g,\mu}=\widehat\Omega^{\CY,\eff}_{g,\mu}$. On both sides, every flag over $\infty$ now carries $\mathscr S^\bullet_\delta$, which proves~\eqref{eq:bipartite-sum}.

Finally, $F^{\bullet,\t}_{g,n}$ is an equivariant push-forward of classes polynomial in $\t$, hence polynomial in $\t$. By Sect.~\ref{ss:package-signs}, its non-equivariant limit is $\Omega^{\bullet,\bar\tau^{\bullet,+}|_{\t=0}}_{g,n}$, and Steps~3 and~4 at $\t=0$ give the last claim of Theorem~\ref{thm:stable-graph-localization}.

	\section{LG/CY correspondence for the   twisted theory}
	\label{sec:twisted-LGCY}

		In the previous sections, we established that the higher genus invariants of the quintic 3-fold and the FJRW theory of the Fermat quintic polynomial can be expressed, via the log GLSM localization formula, in terms of two components: \emph{effective invariants} (associated to the boundary divisor $\infty$) and \emph{twisted invariants} (associated to the zero section $\mathbf{0}$).
		While the effective invariants match geometrically (as shown in Sect.~\ref{sec:geo:lgcy}), the twisted invariants require a detailed computation to establish their correspondence.

		The localization theorem of log GLSM enables us to express GW/FJRW generating series as certain generating series of $\t$-twisted theories.
		In this section, we show that a polynomial formula for a normalized twisted CY ancestor gives the corresponding LG ancestor after identifying the generators.

At a stable zero vertex we express the twisted descendants as a sum of ancestors by the $S$-matrix. We compare these correlators by Givental--Teleman reconstruction. Sect.~\ref{sec:min-graphs} then compares the effective vertices and the insertions on the incident edges.

			The twisted theories are defined on the following state spaces over the base field $\mathbb{Q}(\t)$:
		\begin{align*}
			\sH^{\CY} &= H^*(\mathbb{P}^4, \mathbb{Q}) \otimes \mathbb{Q}(\t) \cong \sspan_{\mathbb{Q}(\t)} \{1, H, H^2, H^3, H^4\}, \\
			\sH^{\LG} &= H^*(\ocI B\mu_5, \mathbb{Q})  \otimes \mathbb{Q}(\t) \cong \sspan_{\mathbb{Q}(\t)} \{\phi_{\frac{1}{5}}, \phi_{\frac{2}{5}}, \phi_{\frac{3}{5}}, \phi_{\frac{4}{5}}, \phi_{1}\}.
		\end{align*}
		Note that for the FJRW side, we index the basis by the fractional monodromy phases $k/5$ for $k=1,\dots,5$, where $\phi_1$ corresponds to the broad sector of trivial monodromy, while $\phi_{1/5}$ is the unit of the theory.

		For $\bullet = \LG$ or $\CY$, we introduce the following basis $\{\e^\bullet_k\}_{k=0}^4$ for $\sH^\bullet$, which we refer to as the \emph{standard flat basis}.
		\begin{itemize}
			\item 		For the Landau--Ginzburg theory ($\bullet = \LG$), the state space is graded by the group $\mu_5$. We define the basis elements by the standard sector generators:
			\begin{equation}\label{eqn:LGbasis}
				\e^{\LG}_k := \phi_{\frac{k+1}{5}} , \quad  k=0,1,\cdots,4.
			\end{equation}
			\item 	For the Calabi--Yau theory ($\bullet = \CY$), we construct a modified polynomial basis in the hyperplane class $H$. Unlike the monomial basis $\{H^k\}$, this basis includes corrections involving the equivariant parameter $\t$ to match the orthogonality properties of the LG side (see Sect.~\ref{sec:pairing}):
			\begin{align}
				& \e_0^\CY := 1,\qquad  \e_1^\CY:=H,\qquad \e_2^\CY:= H^2 + \tfrac{\t}{2} H ,  \nonumber \\
				& \e_3^\CY:= H^3 + \t H^2 + \t^2 H+ \tfrac{\t^3}{2} , \label{eqn:CYbasis}\\
				& \e_4^\CY:= H^4 + \t H^3+ \t^2 H^2 + \t^3 H+ \t^4 .\nonumber
			\end{align}
		\end{itemize}
The map $\e_i^{\CY}\mapsto \e_i^{\LG}$   identifies the canonical bases of the two semisimple theories.
Define
\begin{equation}
 L^{\CY}:={\bigl(1-5^5{q}\bigr)^{-1/5}},
 \qquad
 L^{\LG}:={-\frac{t}{5}\Bigl(1-\frac{t^5}{5^5}\Bigr)^{-1/5}}.
\end{equation}
{For ancestor insertions at the mirror point, set}
\begin{equation*}
{\be_i^\bullet:=
 \frac{I_0^\bullet\prod_{j=1}^i I_{j,j}^\bullet}{(L^\bullet)^{i+1}}\,\e_i^\bullet,
 \qquad 0\le i\le4.}
\end{equation*}
Here $I_0^\bullet$ is the B-model period integral appearing in the leading term $z I_0^\bullet \e_0^\bullet$ of the twisted $I$-function. The functions $I_{k,k}^\bullet$ are entries of the quantum multiplication matrix and can be computed by Birkhoff factorization of the $I$-function. The explicit formulas are given in~\eqref{eq:I_CY_def}, \eqref{eq:I_LG_def}, and~\eqref{QDEmatrix}.

		Recall the $\t$-twisted virtual cycles for the CY and LG
	theory are defined in \eqref{eq:deftwistcy}and \eqref{eq:deftwistlg}.
For $2g-2+n>0$ and a primary shift $\gamma\in\sH^\bullet$, define the shifted twisted CohFT by
\[
 \Omega_{g,n}^{\bullet,\gamma}(\alpha_1,\ldots,\alpha_n)
 :=\sum_{k\ge0}\frac{1}{k!}(\pi_k)_*
 \Omega_{g,n+k}^{\bullet,\t}(\alpha_1,\ldots,\alpha_n,
 \underbrace{\gamma,\ldots,\gamma}_{k}).
\]
Here $\pi_k$ forgets the last $k$ markings. On the CY side we work degree by degree and omit $q^d$ at the mirror point as in Sect.~\ref{sss:package-mirror-point}. On the LG side $\Omega_{g,n+k}^{\LG,\t}$ includes the factor $5^{2-2g}$ of Sect.~\ref{sec:geo:twisted}.
By the projection formula, the ancestor correlators are given by
\[
 \lla \alpha_1\bar\psi_1^{b_1},\ldots,\alpha_n\bar\psi_n^{b_n}\rra_g^{\gamma,\bullet,\t}
 =\int_{\M_{g,n}}\Omega_{g,n}^{\bullet,\gamma}(\alpha_1,\ldots,\alpha_n)
 \prod_{i=1}^n\psi_i^{b_i}.
\]
We extend this definition to $\alpha_i(z)\in\sH^\bullet[[z]]$ by multilinearity.
Here $\bar\psi_i=\st_k^*\psi_i$ under stabilization to $\M_{g,n}$, and $\ev_i^*$ acts coefficientwise. For descendants, replace $\bar\psi_i$ by $\psi_i$.

 {The main result of this section is a twisted analogue of Theorem~\ref{mainthm}.}
\begin{theorem}\label{thm:twisted-polynomial}
Fix $2g-2+n>0$ and the insertions below.
	\begin{enumerate}
		\item[(I)] For $\bullet \in \{ \CY, \LG \}$, there exists a set of generators
		$$\mathcal S^{\bullet}:= \{\X^\bullet_1,\X^\bullet_2,\X^\bullet_3,\Y^\bullet,\PP^\bullet,\QQ^\bullet,\tP^\bullet,\tQ^\bullet, {L^\bullet}\} $$
		and a collection of polynomials $\{ P^{ \bullet,\t}_{g,\vec{a},\vec{b}} \}$ in these generators  {over $\mathbb Q(\t)$} such that
		\begin{align} {\left(\frac{L^\bullet}{I_0^\bullet}\right)^{2g-2+n}}\,\lla {\be^\bullet_{a_1}} \bar\psi^{b_1},\cdots,  {\be^\bullet_{a_n}} \bar \psi^{b_n} \rra^{\bullet,\t}_{g,n}= P^{ \bullet,\t}_{g,\vec{a},\vec{b}}(\mathcal S^\bullet),
		\end{align}
		Here the correlators are defined by $\lla - \rra_g^{\bullet ,\t} := \lla  - \rra_g^{\tau^{\bullet,\t},\bullet,\t}$ at the special coordinate $\tau^{\bullet,\t}$ given in \eqref{eqn:defnoftau}.

		\item[(II)] Under the identification of generators
		$$\mathcal S^{\CY} \leftrightarrow \mathcal S^{\LG}, $$
		 {the polynomials determined by the graph formula satisfy}
		$$  P^{ \LG,\t}_{g,\vec{a},\vec{b}} = P^{ \CY,\t}_{g,\vec{a},\vec{b}}.$$
	\end{enumerate}
\end{theorem}

		The twisted theory corresponds to a semisimple Frobenius manifold. Its all-genus potential can be reconstructed from the Frobenius structure and its geometrically calibrated $R$-matrix using the Givental--Teleman reconstruction formalism. In this section, we systematically compute the twisted theories for both $\bullet = \CY$ (Gromov--Witten) and $\bullet = \LG$ (FJRW) sides. Our calculation proceeds in the following steps:

		\begin{enumerate}
			\item \textbf{The Genus Zero Data ($I$-functions):} We start with the explicit   $I$-functions $I^{\bullet, \t}(z)$ derived from the toric data. These $I$-functions encode  the genus-zero one-point correlators and the mirror map.

			\item \textbf{The Quantum Differential Equation (QDE):} The $I$-functions satisfy specific Picard--Fuchs equations. By applying Birkhoff factorization to the $I$-functions, we obtain the $S$-matrices, which are fundamental solutions to the QDE associated with the quantum product at $\gamma={\tau^{\bullet,\t}}$.

			\item \textbf{Semisimplicity and Canonical Coordinates:} We show that this twisted quantum product is semisimple, which allows us to  work in the \emph{canonical basis} of idempotents. We determine the transition matrix $\Psi$ and the canonical coordinates $u^\alpha$.

			\item \textbf{The $R$-matrix Algorithm:} The key ingredient for higher genus reconstruction is the $R$-matrix. We compute the $R$-matrix recursively by solving the asymptotic expansion of the QDE.

			\item \textbf{Finite Generation:} Finally, we analyze the structure of the resulting $R$-matrix entries.  On the semisimple locus, we express the coefficients of the \(R\)-matrix in terms of the basic and extra generators after extending the coefficient ring. To compare the two theories, we identify these generators and their relations and match the boundary constants of the two \(R\)-matrices.
		\end{enumerate}

		\subsection{ Genus Zero Data and Mirror Theorems}

		\subsubsection{Twisted $I$-functions and Picard-Fuchs Equations}

		The key ingredients are the twisted $I$-functions $I^{\bullet, \t}(z)$, which take values in $\sH^{\bullet}[[z, z^{-1}]]$.

		On the CY side (twisted GW theory of $\mathbb{P}^4$):
		\begin{equation} \label{eq:I_CY_def}
			I^{\CY, \t}(q, z) := z\, q^{(H-\t)/z} \sum_{d \geq 0} q^d \frac{\prod_{k=1}^{5d} (5H + kz - 5\t)}{\prod_{k=1}^d (H+kz)^5}.
		\end{equation}

		On the  LG side  (twisted FJRW theory):
		\begin{equation} \label{eq:I_LG_def}
			I^{\LG, \t}(t, z) := -\frac{z}{5} \sum_{a \geq 0} \frac{t^{a+1}}{a! z^a} \prod_{\substack{0 < k < \frac{a+1}{5} \\ \langle k \rangle = \langle \frac{a+1}{5} \rangle}} (kz - \t)^5 \phi_{\frac{a+1}{5}}.
		\end{equation}
		Note that the product in the LG formula runs over positive rationals $k$ with the same fractional part as $(a+1)/5$.

	\begin{remark}
		The definition of the $I$-functions involves a specific choice of normalization prefactor.
		The factor $q^{\frac{H-\t}{z}}$ is essential for $I^{\CY,\t}(z)$ to
		satisfy the Picard--Fuchs equation stated in
		Proposition~\ref{prop:picard-fuchs}.
		The factor $-\frac15$ in the LG $I$-function ensures the normalization
		$I_0^2 I_{1,1}^2 I_{2,2}=L^5$ in Lemma~\ref{lem:faber-zagier}.
	\end{remark}

		 The two $I$-functions satisfy the same fifth-order \emph{twisted Picard--Fuchs equation}, which also governs the quantum product.

\begin{proposition}
	\label{prop:picard-fuchs}
	Under the change of variables $q=t^{-5}$, write
	\[
		D:=q\frac{d}{dq}=-\frac{t}{5}\frac{d}{dt}.
	\]
	The twisted $I$-functions~\eqref{eq:I_CY_def} and~\eqref{eq:I_LG_def} satisfy the Picard--Fuchs equation
	\begin{equation}\label{eq:picard-fuchs}
		\mathrm{PF}\,I^{\bullet,\t}=0,\qquad
		\mathrm{PF}:=(zD+\t)^5-q\prod_{k=1}^5(5zD+kz).
	\end{equation}
\end{proposition}
\begin{proof}
This follows term by term from~\eqref{eq:I_CY_def} and~\eqref{eq:I_LG_def}.
\end{proof}
	\subsubsection{Twisted pairing and   twisted $J$-functions}\label{sec:pairing}

Both theories have non-degenerate \emph{twisted pairings} induced by the equivariant Euler classes of the obstruction bundles. Explicitly:
\begin{align}
	\big(H^a, H^b\big)^{\CY,\t} &= 	\big(H^a, (5H-5\t)\cdot H^b\big)^{\CY}= \int_{\mathbb{P}^4} H^{a+b} \cup (5H - 5\t), \label{twistedpairing} \\
	\big(\phi_{\frac{a}{5}}, \phi_{\frac{b}{5}}\big)^{\LG,\t} &= {5\delta_{a+b, 5} - 5\t^5 \delta_{a,5}\delta_{b,5}}.
\end{align}
These pairings play a crucial role in the definition of the adjoint operators and the symplectic structure of the loop spaces.

\begin{remark}
	We   see that for both the basis $\{\e_i^\bullet\}$ for LG or CY, the inner product matrix takes the form
	\begin{equation*}
		5
		\begin{pmatrix}
			0&0&0&1&0 \\
			0&0&1&0&0 \\
			0&1&0&0&0 \\
			1&0&0&0&0 \\
			0&0&0&0&-\t^5
		\end{pmatrix}
	\end{equation*}
\end{remark}

Let $\{\phi_i\}$ be a basis of the state space, and let $\{\phi^i\}$ denote the dual basis with respect to the twisted pairing. For $\bullet=\CY$ or $\LG$ and $\gamma\in\sH^\bullet[\![z]\!]$, define the twisted $J$-function by
\begin{equation*}
    J^{\bullet,\t}(\gamma,z)
    := z\e_0^\bullet + \gamma(-z)
    + \sum_{k\geq 0}\sum_i \frac{1}{k!}
    \left\langle \frac{\phi_i}{z-\psi},(\gamma(\psi))^{\otimes k}\right\rangle_{0,k+1}^{\bullet,\t}\phi^i.
\end{equation*}

	\subsubsection{Twisted Mirror Theorem}

For $\bullet=\CY$ or $\LG$, expanding the $I$-function at $z=\infty$ gives
\begin{equation*}
    I^{\bullet,\t}(z) = \sum_{k\geq 0} I^{\bullet,\t}_k z^{1-k}
    = z I_0^\bullet \e_0^\bullet + I_1^{\bullet,\t} + O(z^{-1}).
\end{equation*}
The first two coefficients determine the \emph{mirror map} from the B-model coordinate ($q$ or $t$) to the flat coordinates of the twisted theory,
\begin{equation} \label{eqn:defnoftau}
	\tau^{\bullet, \t} := \frac{I_1^{\bullet, \t}}{I_0^{\bullet}}.
\end{equation}

	For the Calabi--Yau side, with basis elements $1, H, \dots \in \sH^{\CY}$, the expansion yields:
	\begin{equation}
		\tau^{\CY, \t}(q) = \log q \cdot (H - \t) + \frac{I_1^{\CY}(q)}{I_0^{\CY}(q)} H - \frac{I_{1a}^{\CY}(q)}{I_0^{\CY}(q)} \t.
	\end{equation}
	Here, $I_1^{\CY}(q)$ and $I_{1a}^{\CY}(q)$ are components of $I_1^{\CY, \t}(q)$ defined via the splitting $I_1^{\CY, \t} = I_1^{\CY} H - I_{1a}^{\CY} \t$ modulo logarithmic terms.

	For the Landau--Ginzburg side, with basis elements $\phi_{\frac{1}{5}}, \phi_{\frac{2}{5}}, \dots \in \sH^{\LG}$, the expansion yields:
	\begin{equation}
		\tau^{\LG, \t}(t) = \frac{I_1^{\LG}(t)}{I_0^{\LG}(t)} \phi_{\frac{2}{5}} - \frac{I_{1a}^{\LG}(t)}{I_0^{\LG}(t)} \t \, \phi_{\frac{1}{5}}.
	\end{equation}
	Similar to the CY case, $I_1^{\LG}(t)$ and $I_{1a}^{\LG}(t)$ are coefficients in the expansion of $I^{\LG, \t}(t, z)$.

	Explicit formulae for the leading coefficients of the $I$-functions are given by:
	{\small
		\begin{align*}
			I_0^\CY(q) &= \sum_{d\geq 0} q^d \frac{(5d)!}{(d!)^5}, \\
			I_1^\CY(q) &= \sum_{d \ge 0} q^d \frac{(5d)!}{(d!)^5} \left(\sum_{k = d + 1}^{5d} \frac 5k \right), \qquad
			I_{1a}^\CY(q) = \sum_{d \ge 0} q^d \frac{(5d)!}{(d!)^5} \left(\sum_{k = 1}^{5d} \frac 5k \right); \\
			I_0^\LG(t) &= - \sum_{d\geq 0} \frac{t^{5d+1} \Gamma(d+\frac{1}{5})^5}{5 (5d)! \Gamma(\frac{1}{5})^5}, \\
			I_1^\LG(t) &= - \sum_{d\geq 0} \frac{t^{5d+2} \Gamma(d+\frac{2}{5})^5}{5 (5d+1)! \Gamma(\frac{2}{5})^5}, \qquad
			I_{1a}^\LG(t) = - \sum_{d> 0} \frac{t^{5d+1} \Gamma(d+\frac{1}{5})^5}{5 (5d)! \Gamma(\frac{1}{5})^5} \left(5 \sum_{k = 0}^{d-1} \frac{5}{5k+1} \right).
		\end{align*}
	}

	\begin{proposition}[Twisted Mirror Theorem]\label{prop:twisted-mirror}
For $\bullet=\CY$ or $\LG$, we have
\[
 J^{\bullet,\t}(\tau^{\bullet,\t},z)=\frac{I^{\bullet,\t}(z)}{I_0^\bullet}.
\]
	\end{proposition}
	\begin{proof}
	Apply the twisted mirror theorem~\cite[Proposition~3.15 and Theorem~5.12 with $\nu=0$]{CIR14} to the quintic with $\lambda=-5\t$. On the CY side the string equation accounts for $q^{-\t/z}$ in~\eqref{eq:I_CY_def}. On the LG side the identification $\phi_h^{\rm CIR}\mapsto(-1)^h\phi_{(h+1)/5}$ scales both the genus-zero correlators and the pairing by $-25$, leaving $J$ unchanged. The factor $-1/5$ in~\eqref{eq:I_LG_def} cancels in $I/I_0$.
	\end{proof}

		\subsection{Quantum Product and Quantum Differential Equations}

 {Let us define} the quantum product in the $\bullet \in \{\LG, \CY\}$ twisted theory at the point $\tau =\tau^{\bullet,\t}$  {as follows}:
	$$a * b := \sum_{i} \phi^i \lla a,b, \phi_i \rra^{\bullet,\t,\tau^{\bullet,\t}}_{0,3} .$$

		We investigate the quantum product by the tangent vector $\dot\tau^{\bullet,\t}$ at the mirror point $\tau^{\bullet,\t}$, where the tangent vector is defined by:
		\begin{equation*}
			\dot\tau^{\bullet,\t} := D \tau^{\bullet,\t} =
			\begin{cases}
				\big(1+ D \frac{I_1^{\CY}(q)}{I_0^{\CY}(q)} \big) H{- \big(1+D\frac{I_{1a}^{\CY}(q)}{I_0^{\CY}(q)}\big)} \t & \text{for } \bullet = \CY, \\
				D \frac{I_1^{\LG}(t)}{I_0^{\LG}(t)} \phi_{\frac{2}{5}}{- D }\frac{I_{1a}^{\LG}(t)}{I_0^{\LG}(t)} \t \,  \phi_{\frac{1}{5}} & \text{for } \bullet = \LG.
			\end{cases}
		\end{equation*}

		\subsubsection{Quantum Product Matrix in the Standard Flat Basis}

		To  identify the geometric structures of the Landau--Ginzburg and Calabi--Yau theories explicitly, we must fix a specific basis for the state spaces $\sH^\bullet$. This choice is crucial for aligning the  pairings and the quantum product structures on both sides.

		We consider the standard flat basis $\{\e^\bullet_k\}$ as defined in \eqref{eqn:LGbasis} and \eqref{eqn:CYbasis}. Let $A^\bullet$ denote the matrix representation of the quantum multiplication  $\dot\tau^{\bullet,\t} *$ with respect to this basis. Explicitly,
		$$
		\dot\tau^{\bullet,\t} * \e_j^\bullet = \sum_{i=0}^4 (A^\bullet)_{ij} \e_i^\bullet.
		$$

		\begin{proposition} \label{prop:QDEmatrix}
		The quantum product matrix $A^\bullet$ takes the following sparse form for both $\bullet = \LG$ and $\CY$:
			\begin{equation} \label{QDEmatrix}
				A^\bullet = \begin{pmatrix}
					I^\bullet_{1,1;a}  \t  &   I^\bullet_{2,2;b}  \t^2 &   I^\bullet_{3,3;c}\t^3 &   I^\bullet_{4,4;d}  \t^4 & -  I^\bullet_{0}  \t^5 \\
					I^\bullet_{1,1} & I^\bullet_{2,2;a}  \t  &   I^\bullet_{3,3;b} \t^2  & I^\bullet_{4,4;c}  \t^3 & 0 \\
					0 &  I^\bullet_{2,2}  & I^\bullet_{3,3;a}  \t &   I^\bullet_{4,4;b} \t^2 & 0 \\
					0 &  0 &  I^\bullet_{3,3}   & I^\bullet_{4,4;a}  \t  &  0 \\
					0 &  0 &    0 &   I^\bullet_{4,4}   & 0
				\end{pmatrix} ,
			\end{equation}
			where the non-zero entries $I_{i, i}^\bullet$ and $I_{i, i; *}^\bullet$ are specific power series in $q$ (for $\bullet=\CY$) or $t$ (for $\bullet = \LG$) derived from the derivatives of the $I$-function.
		\end{proposition}

		\begin{proof}
			For the CY side, the result follows from direct computation in the twisted quantum cohomology ring using the basis \eqref{eqn:CYbasis}. The explicit computation is given in \cite{GJR17P}.

On the LG side, Birkhoff factorization of \eqref{eq:I_LG_def}, the period identities of Guo--Ross~\cite[Lemma~7.6]{GuRo19a}, and self-adjointness give all entries except $A_{44}$.
Expanding $\det(A_{44}\mathrm{Id}-A)$ along the last column and using Proposition~\ref{prop:picard-fuchs} gives $t^5((A_{44}+\t)^5-\t^5)=5^5A_{44}^5$, forcing $A_{44}=0$ by comparison of $t$-adic orders.
		\end{proof}

		\begin{remark}
			We note a scaling difference in conventions: the equivariant parameter $\t$ used here corresponds to $t/5$ in \cite{GJR17P}. {The logarithmic term $-\t\log q$ in the mirror map contributes $-\t\,\mathrm{Id}$ to the multiplication operator, so $I_{1,1;a}^{\CY}=5I_{1,1;a}-1$ in their notation.}
			The basis change \eqref{eqn:CYbasis} further modifies these coefficients compared to the standard monomial basis.  {For example, $\e_2=H^2+\t H/2$ gives $I_{2,2;a}^{\CY}=5I_{2,2;a}-1-I_{2,2}/2$.}
		\end{remark}

	\subsubsection{Calculation of the Matrix $A^\bullet$ and the QDE}   \label{sec:QDE}
	The matrix $A^\bullet$ determine a system of equations known as the Quantum Differential Equations (QDE). Let $S^{\bullet,\t}(z)^*$ denote the fundamental solution matrix satisfying the QDE and the  initial condition:
	\begin{equation} \label{eqn:QDE_def}
		z D S^{\bullet,\t}(z)^* = S^{\bullet,\t}(z)^* \cdot  A^\bullet, \quad \text{and} \quad S^{\bullet,\t}(z)^* = \text{Id} + O(z^{-1}).
	\end{equation}
	The matrix $S^{\bullet,\t}(z)^*$ and the connection matrix $A^\bullet$ can be computed explicitly from the $I$-function using the Birkhoff factorization procedure, which proceeds as follows:\begin{itemize}
		\item
		The first column of $S^{\bullet,\t}(z)^*$ is given by the  $J$-function:
		$$S^{\bullet,\t}(z)^* \e_0^\bullet = z^{-1}	J^{\bullet, \t}(\tau^{\bullet, \t}, z)= \frac{I^{\bullet,\t}(z)}{z\,I_0^\bullet}.$$
		\item The QDE and the form of $A^\bullet$ determine the remaining columns recursively. For example,
		\[
			S^{\bullet,\t}(z)^* \e_1^\bullet = \frac{1}{I_{1,1}^\bullet} \left( z D - I_{1,1;a}^\bullet \t \right) S^{\bullet,\t}(z)^* \e_0^\bullet.
		\]
		 The coefficients $I_{k,k;\star}^\bullet$ are also uniquely determined  through this procedure.
	\end{itemize}
	For $1\le j\le4$, the $j$th column of $S^{\bullet,\t}(z)^*$ is given by
		\begin{equation}\label{eq:flat-birkhoff}
			z S^{\bullet,\t}(z)^* \e_j^\bullet = \mathfrak{B}_j^\bullet(z D) \left( \frac{I^{\bullet, \t}(z)}{I_0^\bullet} \right),
		\end{equation}
where $\mathfrak B_j^\bullet(zD)$ is a differential operator of order $j$. With $\mathfrak B_0^\bullet=\mathrm{Id}$, the QDE~\eqref{eqn:QDE_def} gives
\[
 \mathfrak B_{i+1}^\bullet(zD)=\frac{1}{I_{i+1,i+1}^\bullet}
 \left(zD\circ\mathfrak B_i^\bullet(zD)
       -\sum_{j=0}^i A_{ji}^\bullet\,\mathfrak B_j^\bullet(zD)\right),
 \qquad 0\le i<4.
\]
The coefficients of these operators lie in the differential algebra over $\mathbb Q[\t,z]$ generated by the entries of $A^\bullet$ and the inverses of the diagonal periods $I_{k,k}^\bullet$.

		Therefore,  matching the normalized unit columns and the scalar coefficients $I_{k,k;\star}^{\CY}$ and $I_{k,k;\star}^{\LG}$ in the matrices $A^\CY$ and $A^\LG$ is sufficient to establish the equivalence of the full $S$-matrices and, consequently, the isomorphism of the tangent Frobenius algebras at corresponding mirror points.

We now express~\eqref{eq:flat-birkhoff} in the normalized basis $\{\be_i\}$.

\begin{definition}\label{def:normalized-birkhoff}
Set
\[
 du:=L\frac{dq}{q}=-5L\frac{dt}{t},
 \qquad D_u:=z\frac{d}{du}=\frac{z}{L}D.
\]
Define the upper triangular matrix $\Kcal(z)=(\Kcal_{ki}(z))_{0\le k,i\le4}$ by
\[
 S^{\bullet,\t}(z)^*\be_i=\sum_{k=0}^i \Kcal_{ki}(z)
   D_u^k(S^{\bullet,\t}(z)^*\be_0),
 \qquad S^{\bullet,\t}(z)^*\be_0=\frac{I^{\bullet,\t}(z)}{zL}.
\]
Equivalently,
\[
 \sum_{k=0}^i\Kcal_{ki}(z)D_u^k
 =\frac{I_0\prod_{j=1}^i I_{j,j}}{L^{i+1}}\,
   \mathfrak B_i(zD)\circ\frac{L}{I_0},
 \qquad 0\le i\le4.
\]
Write $\Kcal_i$ for the $i$th column of $\Kcal(z)$.
\end{definition}

	\subsection{Differential Ring Structure and Isomorphism}In this subsection, we investigate the algebraic and differential structure of   the  matrix $A^{\bullet}$. We introduce a unified set of basic and extra generators---essentially derivatives of the  matrix entries of $A^{\bullet}$---for both the LG and CY theories. Furthermore, we establish that the  {formal polynomial rings on these generators} in the LG and CY settings are isomorphic as differential rings.

	 \medskip

	 \noindent\textbf{Convention.} Throughout this subsection, we omit the superscript $\bullet$ when a formula holds for both $\bullet = \LG$ and $\bullet = \CY$.

	\subsubsection{Generators and Algebraic Relations}

	We begin by presenting the  algebraic relations among the entries. These relations significantly reduce the number of independent generators required to characterize the theory.

 The following lemma generalizes the Faber--Zagier relations (cf. \cite{GuRo19b, GJR17P}).
	\begin{lemma}  \label{lem:faber-zagier}
		For $\bullet=\CY$ or $\LG$, we have
		\begin{equation}
			I_{3,3} = I_{1,1}, \quad I_{4,4} = I_{0}, \quad I_0^2 I_{1,1}^2 I_{2,2} = L^5.
		\end{equation}
		We also have
		\begin{equation}
			I_{3,3;a} = I_{2,2;a}, \quad I_{4,4;a} = I_{1,1;a}, \quad I_{4,4;b} = I_{2,2;b}, \quad I_{4,4;c} = I_{3,3;c}.
		\end{equation}
		Given $I_0$, $I_{1,1}$, $I_{1,1;a}$ and $I_{2,2;b}$, the remaining coefficients
		$I_{2,2;a}$, $I_{3,3;b}$, $I_{3,3;c}$ and $I_{4,4;d}$ are uniquely determined by the characteristic polynomial
		\begin{equation*}
			\det(x-A)=x^5+L^5\bigl((x+\t)^5-x^5\bigr).
		\end{equation*}
	\end{lemma}
	\begin{proof}
		The first set of identities follows on the CY side from \cite[Sect.~4.4.1]{GJR17P} and on the LG side from \cite[Lemma~7.6]{GuRo19a} (taking into account the rescaling factor $-\frac{t}{5}$).
		The four symmetry relations follow from self-adjointness of $A$ for the twisted pairing.
		By~\eqref{QDEmatrix}, the vectors $\e_0,A\e_0,\ldots,A^4\e_0$ form a basis. Hence the principal symbol of the Picard--Fuchs operator in~\eqref{eq:picard-fuchs} gives the stated characteristic polynomial after division by $1-5^5q$.
		Comparing the coefficients of $x^4,x^3,x^2,x$ determines the four remaining coefficients in the stated order.
	\end{proof}

	\subsubsection{The Differential Graded Ring}

	We now define a unified set of generators for both the $\LG$ and $\CY$ twisted theories to construct the  associated differential ring.

	\begin{samepage}
	\begin{definition}\leavevmode\label{def:generators}
		For $\bullet=\CY$ or $\LG$, define the \emph{basic generators} by
		\begin{equation*}
			\X_k := \frac{d^k}{du^k} \log \left(\frac{I_0 }{L}\right), \quad
			\Y_k := \frac{d^k}{du^k} \log \left(\frac{I_0  I_{1,1} }{L^2}\right), \quad
			\Z_k := \frac{d^k}{du^k} \log \left(\frac{L}{t}\right).
		\end{equation*}
		Define the four \emph{extra generators} by
		\begin{gather*}
		  \QQ:=\frac{I_{1,1;a}}{5L},\qquad
		  \PP:=\frac{I_{1,1}I_{2,2;b}}{25L^2}+\QQ^2+\frac{L^4}{2}\QQ,\\
		  \tilde \QQ := \frac{d\QQ}{du}+(\X_1-\Y_1)\QQ,\qquad
		  \tilde \PP := \frac{d\PP}{du}+(\X_1+\Y_1)\PP.
		\end{gather*}
	\end{definition}
	\end{samepage}

\begin{lemma}\label{lem:normalized-birkhoff-matrix}
For $\bullet=\CY$ or $\LG$, let $A_u$ denote quantum multiplication by $\frac{d\tau}{du}$, with matrix entries taken in the normalized basis $\{\be_i\}$.
\begin{enumerate}
\item[\textup{(I)}] The matrix $\Kcal(z)$ is unitriangular with entries polynomial in $z$, the entries of $A_u$, $\X_1$, $\Y_1$ and their $u$-derivatives.
\item[\textup{(II)}]
The constant term of $\Kcal(z)$ gives the change of basis
\[
 (\be_0,\ldots,\be_4)
 =\left(\be_0,A_u\be_0,\ldots,A_u^4\be_0\right)\Kcal(0),
\]
where
\[
 \Kcal(0)=\begin{pmatrix}
 1 & -5\QQ\t & -25\PP\t^2 & 5(L^2-25\PP\QQ)\t^3 & 5L\t^4 \\
 0 & 1 & \tfrac{5}{2}L^4\t & (25\PP+\tfrac{25}{2}L^4\QQ+10L^3)\t^2 & 10L^2\t^3 \\
 0 & 0 & 1 & 5(\QQ+L^4)\t & 10L^3\t^2 \\
 0 & 0 & 0 & 1 & 5L^4\t \\
 0 & 0 & 0 & 0 & 1
 \end{pmatrix}.
\]
\end{enumerate}
\end{lemma}
\begin{proof}
\textup{(I)} By Lemma~\ref{lem:faber-zagier}, $d\be_i/du=b_i\be_i$ in the flat basis for $0\le i\le4$, where
\[
 B_u:=\operatorname{diag}(b_0,\ldots,b_4)
 =\operatorname{diag}(\X_1,\Y_1,-\Y_1,-\X_1,0).
\]
Here $b_4=0$ since $\be_4=\e_4$. For $0\le i<4$, we have $(A_u)_{i+1,i}=1$, so the QDE~\eqref{eqn:QDE_def} gives
\[
 \Kcal_0=(1,0,0,0,0)^{\mathsf T},\qquad
 \Kcal_{i+1}=(\Lambda+D_u-zb_i)\Kcal_i-\sum_{j=0}^i(A_u)_{ji}\Kcal_j,
\]
where $\Lambda$ sends $(v_0,\ldots,v_4)^{\mathsf T}$ to $(0,v_0,\ldots,v_3)^{\mathsf T}$.
Polynomiality follows by induction, and the shift $\Lambda$ gives $\Kcal_{i+1,i+1}=1$.

\smallskip\noindent\textup{(II)} Setting $z=0$ in the column recursion gives the change of basis by induction on $i$. Substituting the relations of Lemma~\ref{lem:faber-zagier} and the definitions of $\PP$ and $\QQ$ into this recursion gives the displayed matrix $\Kcal(0)$.
\end{proof}

The ring generated by the functions in Definition~\ref{def:generators} is closed under differentiation.

	\begin{lemma}\leavevmode\label{lem:diff_closure}
		For $\bullet=\CY$ or $\LG$, we have
		\begin{align*}
			\Y_2,\ \X_4
			&\in \mathbb Q[\X_1,\X_2,\X_3,\Y_1,L],\\
			\frac{d^2\QQ}{du^2},\ \frac{d^2\PP}{du^2}
			&\in \mathbb Q[\X_1,\X_2,\X_3,\Y_1,\QQ,\PP,\tQ,\tP,L].
		\end{align*}
		For each of these four derivatives, the CY and LG expressions are evaluations of the same polynomial in the indicated generators.
	\end{lemma}
	For explicit formulas for $\Y_2$ and $\X_4$, see~\cite[Lemma~4.11, (29)--(30)]{GJR17P}.

	\begin{proof}
By~\eqref{eq:picard-fuchs}, $L^{-1}\mathrm{PF}\,L$ annihilates $S^*\be_0=I^{\bullet,\t}(z)/(zL)$ and is monic in $D_u$ since $L^5(1-5^5q)=1$.
Since $\be_4=\e_4$, the last column of~\eqref{QDEmatrix} gives $D_u(S^*\be_4)=-\t^5 S^*\be_0$.
By Definition~\ref{def:normalized-birkhoff} and Lemma~\ref{lem:normalized-birkhoff-matrix}\textup{(I)}, the vectors $D_u^k(S^*\be_0)$ for $0\le k\le4$ form a basis. Uniqueness of the monic fifth-order operator annihilating $S^*\be_0$ therefore gives
\begin{equation}\label{eq:pf-birkhoff}
 L^{-1}\,\mathrm{PF}\,L
 =D_u^5+\sum_{j=0}^4 c_jD_u^j
 =D_u\circ\left(\sum_{j=0}^4 \Kcal_{j4}(z)D_u^j\right)+\t^5 .
\end{equation}
Expanding by the column recursion with $dL/du=(L^5-1)/5$ and all powers of $D_u$ on the right, we recover the formulas for $\Y_2$ and $\X_4$ by comparing the coefficients of $z^2D_u^3$ and $z^4D_u$.
The coefficients of $\t z^2D_u^2$ and $\t^2z^2D_u$ then determine $d^2\QQ/du^2$ and $d^2\PP/du^2$ successively.
Since each new derivative occurs linearly with a nonzero constant coefficient, the common operator and column recursion yield the same four polynomials for $\CY$ and $\LG$.
	\end{proof}

	\subsubsection{Isomorphism of Differential Rings} \label{sec:ringiso}
Let $\mathscr R$ be the polynomial ring in nine formal variables and put
\[
 \mathscr R=\mathbb Q[\X_1,\X_2,\X_3,\Y_1,\QQ,\PP,\tQ,\tP,L],
 \qquad
 \widetilde{\mathscr R}=\mathscr R[L^{-1},I_0^{\pm1},I_{1,1}^{\pm1}].
\]
Definition~\ref{def:generators} and the common polynomials of Lemma~\ref{lem:diff_closure} determine $\frac{d}{du}$ on both rings.

For $\bullet\in\{\CY,\LG\}$, let $\operatorname{ev}_\bullet$ denote evaluation at the corresponding period germs at an ordinary point. Set $\mathscr R^\bullet=\operatorname{ev}_\bullet(\mathscr R)$ and $\widetilde{\mathscr R}^\bullet=\operatorname{ev}_\bullet(\widetilde{\mathscr R})$.

For $0\le i<4$, the recursion at $z=0$ gives column $i$ of $A_u$ as $\Kcal(0)^{-1}\Lambda \Kcal_i(0)$, whose entries are polynomial in $L,\PP,\QQ,\t$ by Lemma~\ref{lem:normalized-birkhoff-matrix}\textup{(II)}. Since $\X_1,\Y_1\in\mathscr R$, differential closure and Lemma~\ref{lem:normalized-birkhoff-matrix}\textup{(I)} give a common matrix
\[
 \Kcal(z)\in\operatorname{Mat}_5(\mathscr R[\t,z]),\qquad
 \Kcal^\bullet(z)=\operatorname{ev}_\bullet(\Kcal(z)),\quad \bullet=\CY\ \text{or}\ \LG.
\]
Substituting the differential relations of Lemma~\ref{lem:diff_closure} into the column recursion verifies~\eqref{eq:pf-birkhoff} coefficientwise over $\mathscr R[L^{-1},\t,z]$.

Next, we define the correspondence between the LG and CY theories. Let $\mathfrak{S}$ be the map that  {identifies the formal CY and LG copies of $\mathscr R$ and $\widetilde{\mathscr R}$ by the rule}
	$$
	\mathfrak{S}(x^{\CY}) := x^{\LG} \quad  {\text{for each period generator }x}.
	$$

 We summarize the structural properties established in this section as follows.
 \begin{theorem} \label{thm:ring_iso}
    The quantum multiplication matrices $A^\bullet$ defined in \eqref{QDEmatrix}   {are the two evaluations of a single matrix $A\in\operatorname{Mat}_5(\widetilde{\mathscr R}[\t])$,}
    \begin{equation*}
    {A^\bullet=\operatorname{ev}_\bullet(A),\qquad \bullet\in\{\CY,\LG\}.}
    \end{equation*}
    Furthermore, the ring $\mathscr R$ and the extended ring $\widetilde{\mathscr R}$ satisfy the following properties:
    \begin{enumerate}
        \item \textbf{Differential Closure:} Both rings are closed under the derivation $\frac{d}{du}$.  {Each period evaluation $\operatorname{ev}_\bullet$ is a differential ring homomorphism, so its images $\mathscr R^\bullet$ and $\widetilde{\mathscr R}^\bullet$ are also closed under $\frac{d}{du}$.}
        \item \textbf{Isomorphism:} The map $\mathfrak S$ identifies the two copies of $\mathscr R$ and $\widetilde{\mathscr R}$ as formal differential rings.
    \end{enumerate}
 \end{theorem}
\begin{proof}
Lemma~\ref{lem:faber-zagier} gives the same formula for  corresponding entries of $A^\CY$ and $A^\LG$.  Definition~\ref{def:generators} and Lemma~\ref{lem:diff_closure} give polynomial derivatives for the nine generators and logarithmic derivatives in $\mathscr R[L^{-1}]$ for $I_0$ and $I_{1,1}$. {The CY and LG functions satisfy the same differential identities as the formal generators. Applying the product rule to polynomials and the quotient rule to $L^{-1},I_0^{-1},I_{1,1}^{-1}$ gives $\operatorname{ev}_\bullet(\frac{df}{du})=\frac{d}{du}\operatorname{ev}_\bullet(f)$ for every $f\in\widetilde{\mathscr R}$.}
\end{proof}

			{

			\subsection{The $R$-matrix and Higher Genus Correspondence}
Having established the isomorphism {between the CY and LG copies} of the {formal }differential rings $\mathscr R$ and $\widetilde{\mathscr R}$, we proceed to the computation of higher genus invariants via the Givental--Teleman reconstruction formalism.

For any constant $c$, the unit axiom for the shifted classes defined before Theorem~\ref{thm:twisted-polynomial} gives
			\begin{equation}
				\Omega_{g,n}^{\bullet,\gamma+c \cdot {\e^\bullet_0}} = \Omega_{g,n}^{\bullet,\gamma}.
			\end{equation}

			According to the reconstruction theorem, these semisimple CohFTs are uniquely determined by the pairing, the quantum product, and the $R$-matrix.

We outline the procedure  for reconstructing the $S$- and $R$-matrices from the period data (the $I$-functions)  for $\bullet=\CY$ or $\LG$. We omit $\bullet$ when the theory is clear from context.
			\begin{enumerate}
				\item \textbf{The Mirror Map:} The expansion of the $I$-functions near $z=\infty$ yields:
				\begin{equation*}
					I^{\bullet, \t}(z) = z I_0^{\bullet} \mathbf{1} + I_1^{\bullet,\t} + O(z^{-1}).
				\end{equation*}
				The mirror map  $\tau^{\bullet} = I_1^{\bullet,\t} / I_0^{\bullet}$, which defines the specialized point on the Frobenius manifold.
				For generic parameters $q$ or $t$,  the quantum multiplication by the tangent vector field $\dot \tau^{\bullet}$ is semisimple.

				\item \textbf{The $S$-matrix:} At the mirror point, the Birkhoff operators in~\eqref{eq:flat-birkhoff} recover all columns of $S^{\bullet,\t}(z)^*$ from the unit column $I^{\bullet,\t}(z)/(zI_0^\bullet)$.

				\item \textbf{Semisimplicity and the $R$-matrix:}
				The fundamental solution to the QDE admits an asymptotic expansion near $z=0$:
				\begin{equation} \label{eq:S_asymp}
					S^{\bullet}(z)\Gamma^\bullet(z) \sim \tilde S^{\bullet} (z) =  R^{\bullet}(z) e^{U^\bullet/z},
				\end{equation}
				where $\Gamma^\bullet(z)$ is a constant matrix, $U^\bullet = \text{diag}(u^{\alpha,\bullet})$ and $R^{\bullet}(z) = \Psi ^{\bullet}\cdot ( \mathbf{1} + R_1 z + R_2 z^2 + \dots)$ is the $R$-matrix, such that
				  $u^\alpha$ is the canonical coordinates and $\Psi$ is the transition matrix {from} the basis of normalized idempotents to the flat frame.

              Let $\Gamma_\alpha(z)$ be column $\alpha$ of $\Gamma(z)$. Write $R_{i\bar\alpha}(z)=[R(z)^*\e_i]_\alpha$.  Pairing the unit column of $S^*$ with $\Gamma_\alpha(z)$ gives the expansion on the corresponding asymptotic sector
                \begin{equation*}
                      {\big(I^{\bullet,\t}(z),\Gamma^{\bullet,\t}_\alpha(z)\big)}
                   \sim {zI_0^\bullet} \cdot e^{u^\alpha/z}R_{0\bar\alpha}(z),\qquad z\to0.
                \end{equation*}
Since $\Gamma_\alpha(z)$ is independent of the mirror coordinate, pairing~\eqref{eq:flat-birkhoff} with $\Gamma_\alpha(z)$ and removing $e^{u^\alpha/z}$ gives
\[
 R_{i\bar\alpha}=\mathfrak B_i(zD+Du^\alpha)R_{0\bar\alpha},\qquad 1\le i\le4.
\]
			\end{enumerate}

The Grothendieck--Riemann--Roch calculations of Givental and Chiodo fix the normalizations on the CY and LG sides, respectively. In Proposition~\ref{prop:common-unit-row} we obtain both unit components from the same oscillatory integral.

\subsubsection[Explicit Form of the Unit Component of the R-matrix]{Explicit Form of the {unit component} of the $R$-matrix}\label{sec:period-comparison}

To facilitate the explicit computation of the $R$-matrix entries, we introduce auxiliary variables involving the fifth roots of unity.  We consider the normalized coordinates $\q^{\bullet}$ for each theory as:
			\begin{equation} \label{variableq}
				\q^{\CY} := -\frac{1}{5} q^{-\frac{1}{5}}, \qquad
				\q^{\LG} := -\frac{1}{5} t.
			\end{equation}
			Let $\zeta = e^{2\pi i / 5}$. For $\bullet = \CY$ or $\LG$ and $\alpha \in \{1, \dots, 5\}$,  we define :
			\begin{equation}\label{eq:branch-coordinate}{\q_\alpha^\bullet:=\zeta^{-\alpha}\q^\bullet} , \qquad
 \widetilde{\mathscr R}^{\bullet,\t}:=\widetilde{\mathscr R}^\bullet
 \big[\zeta,\q^\bullet {,(\sqrt{-\t})^{\pm1}}\big].
\end{equation}
 Since $(1-L^5)\prod_{\alpha=1}^5(1+\q_\alpha)=(1-L^5)(1+\q^5)=1$, each $1+\q_\alpha$ is a unit.

\begin{proposition}\label{prop:common-unit-row}
Let $\mathcal J_\alpha\subset X:=\{x_1\cdots x_5=qy^5\}\subset(\mathbb C^\times)^6$ be the Lefschetz thimble of
$$W= \textstyle \sum_{i=1}^5(x_i-\t\log x_i)-y$$ through the critical point $x_i=\t/(1+\q_\alpha)$, with critical value $u^\alpha$.
For  {$\bullet=\CY$ or $\LG$}, with $q=t^{-5}$ on the LG side, we have
\begin{equation}\label{eq:oscillatory-unit-period}
 \big(z^{-1}I^{\bullet,\t}(z),\Gamma_\alpha^{\bullet,\t}(z)\big)^{\bullet,\t}
 \;\sim\; \frac{1}{(2\pi z)^{5/2}}\int_{\mathcal J_\alpha}e^{W/z}\,\frac y5\,\bigwedge_{i=1}^5\frac{dx_i}{x_i}
 \;\sim\; I_0^\bullet e^{u^\alpha/z} R_{0\bar\alpha}^\bullet(z)
 \quad(z\to0).
\end{equation}
The canonical coordinate $u^\alpha$ satisfies
				$$
				D u^{\alpha,\bullet} =  {-\frac{\t\q_\alpha^\bullet}{1+\q_\alpha^\bullet}}
				$$
				and the component $R^{\bullet}_{0 \bar \alpha}$ has the expansion
				\begin{equation}\label{eq:common-unit-row}
					R^\bullet_{0 \bar \alpha} = {\frac{\q_\alpha^\bullet(1+\q_\alpha^\bullet)}{I_0^\bullet\,(-\t)^{3/2}}} \cdot \left( 1 + \sum_{k>0} r_k({\q_\alpha^\bullet}) \frac{z^k}{\t^k} \right),
				\end{equation}
				where the coefficients $r_k$ are rational polynomials {in one variable,} independent of $\bullet$.  {The leading term fixes the signs of the normalized idempotents.}
			\end{proposition}

\begin{proof}
On the CY side, we fix the normalization at $q=0$ before specializing the torus weights. For fixed $x_i$, we have $DW=y/5$, so applying $zD$ to the oscillatory period inserts the factor $y/5$ (cf.~\cite[Corollary~7.6]{GJR18P}).
For $h_j=\zeta^j\lambda$, replace $W$ by $W+\sum_j h_j\log x_j$ and set $x_i=qy^5/\prod_{j\ne i}x_j$ on branch $i$. After removing $q^{(h_i-\t)/z}$, the Euler integrals at $q=0$ have Gamma factor
\[
 \Gamma\!\left(1+\frac{5(h_i-\t)}{z}\right)
 \prod_{j\ne i}\Gamma\!\left(\frac{h_j-h_i}{z}\right),
\]
giving the Gaussian prefactor of~\cite[(18)]{GJR17P} and, by Stirling's formula, the $i$th diagonal entry of $\Gamma^{-1}C^{-1}$ in~\cite[(19)--(20)]{GJR17P} with $t=5\t$. Expanding $e^{x_i/z}$ gives the recursion in~\cite[(21)]{GJR17P}, so the solutions agree to all orders in the auxiliary equivariant theory.

For general $q$ the critical points remain nondegenerate at $\lambda=0$ by the Hessian calculation below. Hence the stationary phase coefficients specialize regularly, as do the other rows of $R$ by the Birkhoff recursion~\eqref{eq:flat-birkhoff}, since the diagonal periods remain nonzero.
For fixed $(g,n)$ the Givental--Teleman reconstruction formula is a finite sum in each cohomological degree. Forgetting the auxiliary torus action therefore gives a reconstruction of the $\t$-twisted CY CohFT. Uniqueness of its $R$-matrix gives~\eqref{eq:oscillatory-unit-period} for $\bullet=\CY$.

At the critical point, $Du^\alpha=y/5=-\t\q_\alpha/(1+\q_\alpha)$. The logarithmic Hessian has eigenvalues $\t/(1+\q_\alpha)$ with multiplicity four and $\t$ with multiplicity one. The product of the Gaussian factor and $y/5$ is $\q_\alpha(1+\q_\alpha)/(-\t)^{3/2}$.

Put $p=Du^\alpha$ and $P(x)=(x+\t)^5-q(5x)^5$. For $\bullet=\CY$ or $\LG$, Cramer's rule applied to~\eqref{QDEmatrix}, together with~\eqref{twistedpairing} and Lemma~\ref{lem:faber-zagier}, gives
$I_0^2\bigl(\mathbf1,(x-A)^{-1}\mathbf1\bigr)=5x/P(x)$.
Taking the residue at the eigenvalue $p$ yields
\[
 \bigl(I_0 R_{0\bar\alpha}(0)\bigr)^2
 =\Res_{x=p}\frac{5x\,dx}{P(x)}
 =\frac{5p}{P'(p)}
 =\frac{\q_\alpha^2(1+\q_\alpha)^2}{(-\t)^3}.
\]
This gives the leading term in~\eqref{eq:common-unit-row} with the chosen signs.

On the LG side, both periods in~\eqref{eq:oscillatory-unit-period} satisfy~\eqref{eq:picard-fuchs} with $q=t^{-5}$ and phase $u^\alpha$. Since $P'(p)\ne0$, the Picard--Fuchs recursion determines the expansion up to a $t$-independent scalar series.
For the normalized integral at $t=0$, apply~\cite[proof of Lemma~7.7]{GJR18P} with $m=5$, $k=1$ and $\lambda_i=-\t$.
At $t=0$, Chiodo's GRR formula~\cite[Theorem~1.1.1]{Ch08} applied to the five inverse Euler factors in~\eqref{eq:deftwistlg} shows that $R^{\LG}(z)(\Psi^{\LG})^{-1}$ is diagonal in the sector basis.
Since the unit pairs only with $\phi_{4/5}$, the normalized unit component is its diagonal entry corresponding to $\phi_{4/5}$.
By Bernoulli reflection $(-1)^m B_{m+1}(4/5)=-B_{m+1}(1/5)$, we obtain the same limit as for the integral. Thus

\begin{equation}\label{eq:unit-row-boundary}
 R_0^\alpha(z):=\frac{R_{0\bar\alpha}(z)}{R_{0\bar\alpha}(0)},\qquad
 \left.R_0^\alpha(z)\right|_{t=0}
 =\exp\!\left[-5\sum_{m\ge1}\frac{B_{m+1}(1/5)}{m(m+1)}(z/\t)^m\right].
\end{equation}
Hence the scalar series on each branch is $1$, which proves \eqref{eq:oscillatory-unit-period} for $\bullet=\LG$.

For the higher-order terms in~\eqref{eq:common-unit-row}, set $x_i=\t e^{v+w_i}/(1+\q_\alpha)$ with $\sum_iw_i=0$. Then
\[
 W-u^\alpha=5\t(e^v-1-v)
 +\frac{\t e^v}{1+\q_\alpha}\sum_{i=1}^5(e^{w_i}-1).
\]
Expanding by stationary phase first in $w$ and then in $v$ gives powers of $z(1+\q_\alpha)e^{-v}/\t$ and $z/\t$, respectively. The normalized Gaussian moments are rational, so both theories give the same polynomials $r_k\in\mathbb Q[\q_\alpha]$.
\end{proof}

\subsubsection{Computations of the full $R$-matrix and the all-genus correspondence}\label{lem:common-birkhoff}

We compute the remaining entries of $R$ in the normalized basis. The following lemma will allow us to cancel the edge denominator in the reconstruction formula.

\begin{lemma}\label{lem:birkhoff-pairing}
Let $\eta_{ij}=(\be_i,\be_j)^{\bullet,\t}$ for $\bullet=\CY$ or $\LG$. Then
\[
 \Delta_{\Kcal}(z):=\Kcal(z)\eta^{-1}\Kcal(-z)^{\mathsf T}
 \in\operatorname{Mat}_5\bigl(\mathbb Q[L,\t^{\pm1},z]\bigr).
\]
\end{lemma}
\begin{proof}
Let $C(z)$ be the companion matrix for~\eqref{eq:pf-birkhoff} with last column $-(c_0,\ldots,c_4)^{\mathsf T}$.
By~\eqref{eq:pf-birkhoff} and the differential closure of $\mathscr R$, we have $c_j\in\mathbb Q[L^{\pm1},\t,z]\cap\mathscr R[\t,z]=\mathbb Q[L,\t,z]$.
The entries of $\Kcal_4$ lie in the same ring since $\Kcal_{44}=1$, $\Kcal_{j-1,4}=c_j-D_u\Kcal_{j4}$ for $j=4,3,2,1$, and $D_uL=z(L^5-1)/5$.

The column recursion in Lemma~\ref{lem:normalized-birkhoff-matrix} and~\eqref{eq:pf-birkhoff} give
\[
 D_u\Kcal+C(z)\Kcal=\Kcal(A_u+zB_u).
\]
Since $\eta$ is constant, $A_u^*=A_u$ and $B_u^*=-B_u$, we obtain
\[
 D_u\Delta_{\Kcal}(z)=-C(z)\Delta_{\Kcal}(z)+\Delta_{\Kcal}(z)C(-z)^{\mathsf T}.
\]
As $C(z)$ has ones on the subdiagonal, this equation determines the rows of $\Delta_{\Kcal}(z)$ successively from the last row $-\Kcal_4(-z)^{\mathsf T}/(5\t^5)$, proving the claim.
\end{proof}

\begin{lemma}[Differentiation of graph sums]\label{lem:graph-differentiation}
For a generator $S\ne L$ of $\mathscr R$, put $\partial_S=\partial/\partial S$ and
\[
 \A_S(z)=\Kcal(z)^{-1}\partial_S\Kcal(z),\qquad
 \mathcal B_S(z,w)=
 \frac{\A_S(z)\eta^{-1}+\eta^{-1}\A_S(w)^{\mathsf T}}{z+w}.
\]
Both matrices are polynomial in their arguments, and $\A_S$ is strictly upper triangular.

Consider a graph sum whose only factors depending on $S$ are the maps $\widehat R_f(z)$ at the flags. Assume $\partial_S\widehat R_f(z)=\widehat R_f(z)\A_S(z)$ and write the edge contribution as
\[
 \mathcal V_e(z,w)=
 \frac{(\widehat R_{f_1}(z)\otimes\widehat R_{f_2}(w))\eta^{-1}-D_e}{z+w},
 \qquad \partial_S D_e=0 .
\]
The derivative of the graph sum is the sum over cuts of one edge, with $\mathcal B_S(z,w)$ inserted at the two new legs, and over replacements of one original insertion $v$ by $\A_S(z)v$.
\end{lemma}
\begin{proof}
Since $\Kcal$ is unitriangular over $\mathscr R[\t,z]$, $\A_S$ is polynomial and strictly upper triangular. By Lemma~\ref{lem:birkhoff-pairing}, $\partial_S\Delta_{\Kcal}(z)=0$. Cancelling $\Kcal(z)$ on the left and $\Kcal(-z)^{\mathsf T}$ on the right gives
\[
 \A_S(z)\eta^{-1}+\eta^{-1}\A_S(-z)^{\mathsf T}=0 .
\]
Thus $z+w$ divides the numerator of $\mathcal B_S$. The product rule gives
\[
 \partial_S\mathcal V_e(z,w)=
 (\widehat R_{f_1}(z)\otimes\widehat R_{f_2}(w))\mathcal B_S(z,w)
\]
and the stated replacement at a leg.
\end{proof}

\begin{proposition}\phantomsection\label{thm:boundary-calibration}
\begin{enumerate}
\item[{\textup{(I)}}] For each flat basis vector $\e_i$ and normalized idempotent indexed by $\alpha$, the coefficients $[z^k]R^\bullet_{i\bar\alpha}(z)$  ($k\ge0$) lie in the ring
$$\widetilde{\mathscr R}^{\bullet,\t}=\mathscr R\big[L^{-1},I_0^{\pm1},I_{1,1}^{\pm1},\zeta,\q,(\sqrt{-\t})^{\pm1}\big]$$ of~\eqref{eq:branch-coordinate}. The CY and LG coefficients are evaluations of the same polynomial in the corresponding generators.
\item[{\textup{(II)}}]
With the normalization of Theorem~\ref{thm:twisted-polynomial}\textup{(I)}, the contribution of each twisted reconstruction graph, summed over its idempotent labels, has coefficients in
\[
 \mathscr R\bigl[\t^{\pm 1},(1-L^5)^{-1}\bigr].
\]
Its only possible finite poles in $L$ are at the fifth roots of unity.
\end{enumerate}
\end{proposition}
\begin{proof}
\textup{(I)} In the normalized basis $\{\be_i\}$, the $i$th column of $R(z)^*$ has entries
\[
 R_{\bar i\bar\alpha}(z):=[R(z)^*\be_i]_\alpha
 =\frac{I_0\prod_{j=1}^i I_{j,j}}{L^{i+1}}\,R_{i\bar\alpha}(z).
\]
Applying Definition~\ref{def:normalized-birkhoff} to~\eqref{eq:S_asymp} gives
\begin{equation}\label{eq:normalized-R-birkhoff}
 R_{\bar i\bar\alpha}(z)=\sum_{k=0}^i \Kcal_{ki}(z)
 \left(z\frac{d}{du}+\frac{du^\alpha}{du}\right)^kR_{\bar0\bar\alpha}(z).
\end{equation}
By~\eqref{variableq}, $(\q/L)^5=\prod_\alpha(1+\q_\alpha)=(1-L^5)^{-1}$ and $\frac{d}{du}(\q/L)=-\frac{L^4}{5}(\q/L)$.
Thus $\q/L$ and $1+\q_\alpha$ are units in the differential ring $\mathbb Q[L,\t^{\pm1},\q/L,\zeta,\sqrt{-\t}]$.
By~\eqref{eq:common-unit-row}, $R_{\bar0\bar\alpha}(z)$ has coefficients in this ring and an invertible constant term. Since $du^\alpha/du=-\t(\q_\alpha/L)/(1+\q_\alpha)$, the other eight generators enter~\eqref{eq:normalized-R-birkhoff} only through the common matrix $\Kcal(z)$ of Sect.~\ref{sec:ringiso}.
Theorem~\ref{thm:ring_iso} thus gives a common expression for $R_{\bar i\bar\alpha}(z)$, hence also for $R_{i\bar\alpha}(z)$ since the normalization factor is a unit in $\widetilde{\mathscr R}$ by Lemma~\ref{lem:faber-zagier}. The constant terms determine $\Psi$, whose inverse is its metric adjoint, so the matrices also correspond in normalized idempotent coordinates.

\smallskip\noindent\textup{(II)} By Lemma~\ref{lem:birkhoff-pairing}, $R(z)^*\eta^{-1}\bigl(R(-z)^*\bigr)^{\mathsf T}$ has coefficients algebraic over $\mathbb Q(\t,L)$. Its CY evaluation is the identity by symplecticity. As $L^\CY$ is nonconstant, CY evaluation is injective on this algebraic function field. Thus the identity holds formally and cancels the edge denominator~\cite[Remark~2.1]{PPZ15}.

The normalized vertex weight is $R_{\bar0\bar\alpha}(0)^{2-2g_v-n_v}$, with a factor $\psi(1-R_{\bar0\bar\alpha}(-\psi)/R_{\bar0\bar\alpha}(0))$ per forgotten leg.
The sign of $\sqrt{-\t}$ cancels at each vertex. Since $\q/L\mapsto\zeta\,\q/L$ and Galois conjugation of $\zeta$ permute the labels, the sum lies in the stated ring.
\end{proof}

\begin{proof}[Proof of Theorem~\ref{thm:twisted-polynomial}]
\textup{(I)}\phantomsection\label{proof:twisted-polynomial}\label{sec:normalized-zero-vertex}
By Proposition~\ref{thm:boundary-calibration}\textup{(II)}, we need only exclude poles at $L^5=1$. We induct on $(3g-3+n,\sum_j a_j)$ in lexicographic order.
For $S\ne L$, only $\Kcal(z)$ depends on $S$ in~\eqref{eq:normalized-R-birkhoff}, so $\partial_S(R(z)^*)=R(z)^*\A_S(z)$. The vertex weights and forgotten legs are fixed. By Lemma~\ref{lem:graph-differentiation}, differentiating the reconstruction formula~\cite[Definition~2.2]{PPZ15} lowers a marking index or gives a gluing pushforward from moduli spaces of smaller total dimension. Both sums are empty at $(0,0)$ and polynomial by induction.

Hence only the constant term $c(L)$ in the eight generators can have poles. The divisor equation gives a power series in $q$ for the CY class. Since the CY generators are regular at $q=0$ and $L^\CY=1+5^4q+O(q^2)$, $c(L)$ is regular at $L=1$.
For $\xi^5=1$, replacing $L$ by $\xi L$ with $\q$ fixed rescales the eight generators by Definition~\ref{def:generators}.
The column recursion gives $\Kcal_{ki}\mapsto\xi^{k-i}\Kcal_{ki}$, hence $R_{\bar i\bar\alpha}\mapsto\xi^{-i-1}R_{\bar i\bar\alpha}$ by~\eqref{eq:normalized-R-birkhoff}.
The pairing cancels these factors on edges, so the vertices and markings give $c(\xi L)=\xi^{2g-2-\sum_j a_j}c(L)$. This rules out all remaining poles.

Thus the normalized class $(L/I_0)^{2g-2+n}\Omega_{g,n}(\be_{a_1},\ldots,\be_{a_n})$ has polynomial coefficients in the nine generators, and pairing with $\prod_j\bar\psi_j^{b_j}$ proves~\textup{(I)}.

\smallskip\noindent\textup{(II)} The two theories have the same unit $\e_0$ and pairing~\eqref{twistedpairing}. The common matrix $A$ of Theorem~\ref{thm:ring_iso} determines the product in the cyclic basis $\e_0,A\e_0,\ldots,A^4\e_0$, since $(A^i\e_0)\star(A^j\e_0)=A^{i+j}\e_0$. Proposition~\ref{thm:boundary-calibration}\textup{(I)} identifies the $R$-matrices, and $\mathfrak S$ identifies the period factors in the insertions $\be_i^\bullet$. Thus the two graph sums give the same polynomial in the nine generators, proving~\textup{(II)}.
\end{proof}

		}

\section{LG/CY correspondence for log GLSM localization graphs}
\label{sec:min-graphs}

{

The localization formula expresses the invariants in both theories as sums over decorated bipartite graphs $\Theta$.
The vertices of these graphs are labeled by either $0$ or $\infty$, corresponding to
the zero section and the divisor at infinity of the log GLSM target, respectively.
We group these graphs according to their stabilization $\Gamma=\Theta^{\mathrm{stab}}$.

\begin{theorem}\label{thm:lgcy-graph-contraction}
For an unmarked decorated stable graph $\Gamma$ of genus $g\ge2$ in~\eqref{eq:bipartite-sum}, let $F_\Gamma^\bullet:=\frac1{|\Aut(\Gamma)|}\int_{\M_g}\iota_{\Gamma,*}\Cont_\Gamma$ be its contribution in Theorem~\ref{thm:stable-graph-localization}.
Then
\[
 \left(\frac{L^\CY}{I_0^\CY}\right)^{2g-2}F_\Gamma^\CY
 \quad\text{and}\quad
 \left(\frac{L^\LG}{I_0^\LG}\right)^{2g-2}F_\Gamma^\LG
\]
are obtained by evaluating the same polynomial in the nine formal generators over $\mathbb Q(\t)$ at $\mathcal S^\CY$ and $\mathcal S^\LG$, respectively.
\end{theorem}

\begin{samepage}
We consider the contributions of the two types of vertices separately.
\begin{enumerate}
	\item \textbf{Label $0$ vertices:} These components correspond to twisted correlators with specific insertions determined by the edge contributions.
	\item \textbf{Label $\infty$ vertices:} These components correspond to the ``effective invariants'' involving the moduli space $\M_v^\sim$ of punctured R-maps, its reduced virtual class $[\M_v^\sim]^\red$ and the class $\psi_{\min}$.
\end{enumerate}
\end{samepage}

	\subsection{LG/CY correspondence for the effective theory}

	\subsubsection{Effective Invariants and the Geometric LG/CY Correspondence}
	\label{sec:geo:lgcy}

\leavevmode
 The only ingredients of the localization formula
for which we do not have explicit formulas are the effective invariants, involving
$[\M_v^\sim]^\red$ and $\psi_{\min}$.
For the proof of Theorem~\ref{thm:lgcy-graph-contraction},
it suffices to compare these invariants on the two sides without computing them explicitly.
For this purpose, we use the proper comparison map constructed in~\cite{CJR22P}.

	\begin{proposition}[{\cite[Sects.~1.5 and~9.7.1]{CJR22P}}]
		There exists a proper comparison map {for matching discrete data}
		\begin{equation*}
			c\colon \sU_{g, \mu}^\curlyvee(\infty_{\fP^\LG}, d) \to \sU_{g, \mu}^\curlyvee(\infty_{\fP^\CY}, d)
		\end{equation*}
		satisfying the following properties:
		\begin{align*}
			[\sU_{g, \mu}^\curlyvee(\infty_{\fP^\CY}, d)]^\red
			&= 5 \cdot c_* [\sU_{g, \mu}^\curlyvee(\infty_{\fP^\LG}, d)]^\red, \\
		 	c^*\psi_{\min}^{\CY} & = 5 \cdot \psi_{\min}^{\LG}.
		\end{align*}
		Furthermore, the comparison map $c$ is compatible with the canonical projection maps to the moduli space of curves.
	\end{proposition}

	Using this geometric comparison, we can relate the intersection numbers on both spaces.

	\begin{corollary}[{\cite[Theorem~1.14]{CJR22P}}]
		We have the following identity of cycles:
		\begin{equation*}
			c_* \left(\frac{5\t}{-\t - \psi_{\min}} \cap [\sU_{g, \mu}^\curlyvee(\infty_{\fP^\LG}, d)]^\red \right) = \frac{5\t}{-5\t - \psi_{\min}} \cap [\sU_{g, \mu}^\curlyvee(\infty_{\fP^\CY}, d)]^\red.
		\end{equation*}
	\end{corollary}

	Let $\Omega^{\eff, -}_{g, \mu}$ denote the effective invariant contribution prior to including the $I$-function factors. The identity above implies the following scaling relation.

	\begin{corollary}
		\label{cor:match-Omega-eff}
		The effective invariants satisfy the relation:
		\begin{equation*}
			\Omega^{\CY, \eff, -}_{g, \mu}
			= q^{\frac{2g - 2 + \ell(\mu) - |\mu|}{5}} \Omega^{\LG, \eff, -}_{g, \mu}.
		\end{equation*}
	\end{corollary}
	\begin{proof}
		Insert the common evaluation classes from $\bP^4$ in the cycle identity and push forward by stabilization as in Sect.~\ref{ss:package-original}. The GW degree weight is $q^d$, with $5d=2g-2+\ell(\mu)-|\mu|$ by \eqref{eq:punctured-balancing-condition}.
	\end{proof}

	\subsubsection{Matching Specialized $I$-functions}

	We use the $I$-functions $I^{\bullet,\t,+}$ of Sect.~\ref{ss:package-signs}.
	Put $z_\delta=-H_\delta=5(\t-H)/\delta$ and apply $\Psi_\delta^{\bullet,+}$ coefficientwise before setting $z=z_\delta$.

\begin{lemma}\label{lem:match-specialI}
For every $\delta\ge1$, the two classes
\[
 (L^\CY)^{\delta-1}\Psi_\delta^{\CY,+} I^{\CY,\t,+}(z_\delta),
 \qquad
 \left(\frac{L^\LG}{t}\right)^{\delta-1}
       \Psi_\delta^{\LG,+} I^{\LG,\t,+}(z_\delta)
\]
are the CY and LG evaluations of $z_\delta \mathscr S_{\delta,\bar 0}$, where
\[
 \mathscr S_{\delta,\bar 0}=
 \sum_{0\le 5d<\delta}
 \frac{(L/z_\delta)^{\delta-1-5d}}
 {(\delta-1-5d)!\prod_{j=1}^{d}(-H-jz_\delta)^5}
 \left(\frac{L^5-1}{5^5}\right)^d
 \in\mathbb Q[L,\t^{\pm1},H]/(H^5).
\]
\end{lemma}
\begin{proof}
On the CY side, $5(H-\t)=-\delta z_\delta$, so the numerator vanishes for $5d\ge\delta$ and otherwise equals
$(-z_\delta)^{5d}(\delta-1)!/(\delta-1-5d)!$.
Multiplication by $1/((\delta-1)!\,z_\delta^{\delta-1})$ from $\Psi_\delta^{\CY,+}$ and the identity $qL^5=(L^5-1)/5^5$ give the formula.

On the LG side, $\Psi_\delta^{\LG,+}$ selects $a+1\equiv\delta\bmod 5$. Terms with $a+1>\delta$ contain $(-H)^5=0$, so write $a=\delta-1-5d$. Include the broad factor $(-\t)^5$ as the $l=0$ term when $5\mid\delta$. With $j=\delta/5-l$, the factors $(lz_\delta-\t)^5=(-H-jz_\delta)^5$ cancel precisely the denominator factors with $j>d$. Since $t^{a+1-\delta}=t^{-5d}$ and $t^{-5}L^5=(L^5-1)/5^5$, this gives the same formula.
\end{proof}

	\subsubsection{Conclusion: Correspondence for $\infty$-Vertices}

	Write $n=\ell(\mu)$ and $k=2g-2+n$, counting only the external flags.

\begin{proposition}\label{prop:effective-vertices}
Set $t=q^{-1/5}$ on the CY side.
The two normalized effective vertex contributions
\[
 \left(\frac{L^\CY}{I_0^\CY}\right)^k\left(\frac{t}{L^\CY}\right)^{|\mu|}\widehat\Omega_{g,\mu}^{\CY,\eff},
 \qquad
 \left(\frac{L^\LG}{I_0^\LG}\right)^k\left(\frac{t}{L^\LG}\right)^{|\mu|}
 \frac{1}{(-5)^n}\,\widehat\Omega_{g,\mu}^{\LG,\eff}
\]
are evaluations of the same polynomial in $L$ with coefficients in cohomology over $\mathbb Q(\t)$, term by term in the forgotten contacts $\nu$.
\end{proposition}
\begin{proof}
Since $\nu_i\geq 2$ in~\eqref{eq:Omega-eff-J-mirror}, the vanishing in Remark~\ref{rmk_specialinsertions} implies that $\nu=(2^m)$ and $b_i=0$ at every forgotten marking.
Thus $m+5d=k-|\mu|$ and $|\Aut(\nu)|=m!$. Lemma~\ref{lem:match-specialI} at $\delta=2$ gives $1$ for each forgotten tail on the CY side and $t$ on the LG side.
The signs agree. On the LG side, $I_0^{\LG,+}=-5I_0^\LG/t$ gives $(-5)^{k-n}5^{2-2g}=1$ and $t^{|\mu|-k+m}=t^{-5d}$.
By Corollary~\ref{cor:match-Omega-eff} and $qL^5=(L/t)^5=(L^5-1)/5^5$, the common term on inputs $\boldsymbol\alpha$ is
\[
 \frac{(-1)^{1-g+5d}L^m}{m!}
 \left(\frac{L^5-1}{5^5}\right)^d
 \pi_*\Omega_{g,\mu\sqcup(2^m)}^{\LG,\eff,-}
 \bigl(\boldsymbol\alpha,1^{\otimes m}\bigr).\qedhere
\]
\end{proof}

\begin{remark}
Relative to the vertex normalization $(L/I_0)^k$, each external flag of contact $\delta$ contributes $(t/L)^\delta$ on both sides, together with $1/(-5)$ on the LG side. These factors come from the specialized $S$-matrices below.
\end{remark}

}

 \subsection{Identification of the Twisted Theory with Special Insertions}

Having established the correspondence for the label $\infty$ contributions, we now turn our attention to the label $0$ vertices.

For the three types of insertions in Remark~\ref{rmk_specialinsertions}, write $\vec\delta=(\delta_1,\ldots,\delta_n)$ and $\vec a=(a_1,\ldots,a_n)$. At the mirror point~\eqref{eqn:defnoftau}, set
\begin{align}
	F^{\CY,\t}_{g,\vec \delta,\vec a} &:= \label{eq:special-cy-desc}\Llla \prod_{i=1}^n \frac{H^{4-a_i}}{(5\t-5H)(\frac{5\t-5H}{\delta_i} - \psi_i)} \Rrra^{\CY,\t}_{g,n}, \\
	F^{\LG,\t}_{g,\vec\delta,\vec a}
	&:= \label{eq:special-lg-desc}\Llla\prod_{i=1}^n
	\frac{5^{a_i}(5\t)^{\delta_i-1}\phi_{1-\delta_i/5}}
	     {\delta_i(\frac{5\t}{\delta_i}-\psi_i)^{1+a_i}}
	\Rrra^{\LG,\t}_{g,n}.
\end{align}

\subsubsection{Converting Descendants to Ancestors}
For $2g-2+n>0$ and insertions $\gamma_i(\psi_i)$, the ancestor--descendant relation reads
\[
 \lla \gamma_1(\psi_1),\ldots,\gamma_n(\psi_n)\rra^{\bullet,\t}_{g,n}
 =\lla [S^{\bullet,\t}(\bar\psi_1)\gamma_1(\bar\psi_1)]_+,\ldots,
 [S^{\bullet,\t}(\bar\psi_n)\gamma_n(\bar\psi_n)]_+\rra^{\bullet,\t}_{g,n},
\]
where $[\,\cdot\,]_+$ takes the nonnegative powers of the ancestor variable.
For $\delta\ge1$, recall the specialized $S$-matrix $\mathscr S_\delta^\bullet$ of Sect.~\ref{sss:package-mirror-point}.

\begin{lemma}\label{lem:ancestor_conversion}
For $v\in\sH^\bullet$ and $\alpha\in H^*(\bP^4)$, we have
\begin{equation}\label{eq:general_formula}
 \left(v,\left[S^{\bullet,\t}(w)\Psi_\delta^{*,\bullet,+}
 \left(\frac{\alpha}{-H_\delta-w}\right)\right]_+\right)^{\bullet,\t}
 =\int_{\bP^4}\frac{\alpha\,\mathscr S_\delta^\bullet(v)}{-H_\delta-w}.
\end{equation}
\end{lemma}
\begin{proof}
For an independent variable $x$, expanding $(x-w)^{-1}$ in $w$ gives
$[S^{\bullet,\t}(w)/(x-w)]_+=S^{\bullet,\t}(x)/(x-w)$.
For a fixed branch of $\log q$, the $I$-functions~\eqref{eq:I_CY_def} and~\eqref{eq:I_LG_def} are regular at $x=5\t/\delta$ degree by degree. By Definition~\ref{def:normalized-birkhoff} and Lemma~\ref{lem:normalized-birkhoff-matrix}\textup{(I)}, so is each column of $S^{\bullet,\t}(x)^*$.
We use adjointness in the plus normalization of Sect.~\ref{ss:package-signs} and set $x=-H_\delta$ under the integral by Taylor expansion modulo $H^5$.
\end{proof}

\subsubsection{Identifying the Specialized $S$-matrix}
\begin{proposition}\label{cor:S_matrix_corresp}
Let $t=q^{-1/5}$ on the CY side. For every $\delta\ge1$ and $0\le i\le4$, the classes
\begin{equation}\label{eq:special-S-common}
 \left(\frac{L^\CY}{t}\right)^\delta\mathscr S_\delta^\CY(\be_i^\CY),
 \qquad
 -5\left(\frac{L^\LG}{t}\right)^\delta\mathscr S_\delta^\LG(\be_i^\LG)
\end{equation}
are the CY and LG evaluations of the same element $\mathscr S_{\delta,\bar i}\in \mathscr R[\t^{\pm1},H]/(H^5)$.
For the flat columns $\mathscr S_{\delta,i}^\bullet=\mathscr S_\delta^\bullet(\e_i^\bullet)$ the same statement holds with $\mathscr R$ replaced by $\widetilde{\mathscr R}$.
\end{proposition}
\begin{proof}
At $z=z_\delta$, Sect.~\ref{ss:package-final} gives $I^{\CY,\t}=t^\delta I^{\CY,\t,+}$ and $I^{\LG,\t}=-(t/5)I^{\LG,\t,+}$. Thus $S^{\bullet,\t}(z)^*\be_0=I^{\bullet,\t}(z)/(zL)$ and Lemma~\ref{lem:match-specialI} give~\eqref{eq:special-S-common} for $i=0$.
As $d/du$ commutes with specialization and $\frac{d}{du}\log(t/L)=-L^4/5$, Definition~\ref{def:normalized-birkhoff} gives
\begin{equation}\label{eq:special-S-birkhoff}
 \mathscr S_{\delta,\bar i}=\sum_{j=0}^i\Kcal_{ji}(z_\delta)
 \left[z_\delta\left(\frac{d}{du}-\frac{\delta L^4}{5}\right)\right]^j
 \mathscr S_{\delta,\bar 0}.
\end{equation}
Theorem~\ref{thm:ring_iso} gives polynomiality and compatibility with evaluation. The change to the flat basis is diagonal over $\widetilde{\mathscr R}$ by Lemma~\ref{lem:faber-zagier}.
\end{proof}

\subsubsection{Conclusion}\label{sec:special-marked-polynomials}
\begin{corollary}\label{LGCYforcorrelators}
Let $2g-2+n>0$ and $(\delta_i,a_i)\in\{(1,0),(2,0),(1,1)\}$ for each $i$.
There is a single polynomial $P^\t_{g,\vec\delta,\vec a}$ in the nine generators over $\mathbb Q(\t)$ such that for $\bullet=\CY$ or $\LG$,
\begin{equation}\label{eq:common-special-correlator}
 \left(\frac{L^\bullet}{I_0^\bullet}\right)^{2g-2+n}
 \left(\frac{L^\bullet}{t}\right)^{|\vec\delta|}
 F^{\bullet,\t}_{g,\vec\delta,\vec a}
 =P^\t_{g,\vec\delta,\vec a}(\mathcal S^\bullet).
\end{equation}
\end{corollary}
\begin{proof}
Apply~\eqref{eq:general_formula} with $v=\be_i^\bullet$, $\alpha=H^{4-a}$ and $w=\bar\psi$.
For $a=1$ the integral extracts the coefficient of $H$ in the entire quotient, including the smoothing denominator.
By Remark~\ref{rmk_specialinsertions}, $\Psi_\delta^{*,\bullet,+}(H^{4-a}/(-H_\delta-w))$ is the corresponding insertion in~\eqref{eq:special-cy-desc} or~\eqref{eq:special-lg-desc} with $\psi=w$, multiplied by
$-\delta/(5\t)^{\delta-1}$ and $\delta/(5(5\t)^{\delta-1})$, respectively.
Their ratio cancels the factor $-5$ in~\eqref{eq:special-S-common}.
We raise indices with the common inverse pairing over $\mathbb Q(\t)$ and apply Theorem~\ref{thm:twisted-polynomial} to the finite ancestor expansion. This gives~\eqref{eq:common-special-correlator} and proves Theorem~\ref{mainthm1}\textup{(I)} and \textup{(II)} for $n>0$.
The case $n=0$ follows directly from Theorem~\ref{thm:twisted-polynomial}.
\end{proof}

\subsection{Comparison of graph contributions}
\label{sec:graphwise-polynomial}

\begin{proof}[Proof of Theorem~\ref{thm:lgcy-graph-contraction}]
Put $k_v=2g(v)-2+n(v)$. Since $\sum_v k_v=2g-2$, we normalize each vertex by $(L/I_0)^{k_v}$. For insertions in the basis $\{\be_i\}$, Theorem~\ref{thm:twisted-polynomial} identifies the normalized ancestor polynomials at the $0$-vertices.

By Theorem~\ref{thm:stable-graph-localization}, the vertices over $0$ carry the ancestor forms $\Omega^{\bullet,\t,\tau^\bullet}$, the vertices over $\infty$ carry $\widehat\Omega^{\bullet,\eff}$, and every flag over $\infty$, at a mixed edge or at either end of a bridge, carries $\mathscr S^\bullet_\delta$.
By~\eqref{eq:special-S-common}, the column at an $\infty$-flag with input $\be_i$ is the evaluation of $\mathscr S_{\delta,\bar i}$ times $(t/L)^\delta$ on both sides, together with $1/(-5)$ on the LG side. Combining these factors with $(L/I_0)^{k_v}$ gives exactly the two normalizations in Proposition~\ref{prop:effective-vertices}.

The remaining denominators $-H_\delta-\bar\psi$, $z+w$ and $-5\t-\psi_{\min}$ are invertible over $\mathbb Q(\t)$ since their scalar parts are nonzero and the positive-degree classes are nilpotent.
The inverse pairing, gluing maps and symmetry factors agree, so the two contractions give the same polynomial.
\end{proof}

\begin{proof}[Proof of Theorem~\ref{mainthm1}\textup{(III)}]
Set
\[
 F^{\bullet,\infty}_{g,\vec\delta,\vec a}
 =\int_{\M_{g,n}}\widehat\Omega^{\bullet,\eff}_{g,\vec\delta}(H^{a_1},\ldots,H^{a_n})
\]
with the normalization of Theorem~\ref{thm:stable-graph-localization}. Sum over $0\le a_f\le 2-\delta_f$ at the $\infty$-flags by Remark~\ref{rmk_specialinsertions}. For a mixed edge dualize $H^{a_f}$ to $H^{4-a_f}$ as in the proof of Corollary~\ref{LGCYforcorrelators}, and use Lemma~\ref{lem:ancestor_conversion} to return from the ancestor form of the edge in Theorem~\ref{thm:stable-graph-localization} to the descendant insertions of \textup{(I)}. Since the CY flag weight is part of $\widehat\Omega^{\CY,\eff}$, this gives
\[
 c_\delta^\CY=-\frac{\delta}{(5\t)^{\delta-1}},
 \qquad c_\delta^\LG=\frac{\delta}{5(5\t)^{\delta-1}}.
\]
For an edge with both flags $f,f'$ over $\infty$, including a loop, take the coefficient of $H_f^{a_f}H_{f'}^{a_{f'}}$ in $(\mathscr S^\bullet_{\delta_f}\otimes\mathscr S^\bullet_{\delta_{f'}})\Delta^{\bullet,\t}/(z_{\delta_f}+z_{\delta_{f'}})$ of Theorem~\ref{thm:stable-graph-localization}. Integration of~\eqref{eq:bipartite-sum} followed by the non-equivariant limit gives \textup{(III)}, with $1/|\Aut(\Gamma)|$ outside the sum over the $a_f$.
\end{proof}
\begin{corollary}\label{cor:common-graph-polynomial}
For each $g\ge2$, there is a single polynomial $P_g\in\mathscr R$ such that
\[
 \left(\frac{L^\bullet}{I_0^\bullet}\right)^{2g-2}F_g^\bullet
 =\operatorname{ev}_\bullet(P_g),
 \qquad \bullet\in\{\CY,\LG\}.
\]
\end{corollary}
\begin{proof}
By Remark~\ref{rmk_specialinsertions}, all contacts are at most two. At each $\infty$-vertex, $m+5d=k-|\mu|$ as in Proposition~\ref{prop:effective-vertices}, so only finitely many decorated stable graphs contribute for fixed $g$.
Let $P_g$ be the constant term in $\t$ of the sum of the graph polynomials in Theorem~\ref{thm:lgcy-graph-contraction}. Taking this coefficient commutes with period evaluation and gives the non-equivariant limit of the full sum by Theorem~\ref{thm:stable-graph-localization}.
\end{proof}

\section{Independence of extra generators}
\label{sec:independence}

In this section we prove that the common graph polynomial $P_g$ of Corollary~\ref{cor:common-graph-polynomial} is independent of the four extra generators. More precisely, $P_g\in\mathbb Q[\X_1,\X_2,\X_3,\Y_1,L]$ for $g\ge2$.

\subsection{The holomorphic anomaly equation}\label{sec:abstract-hae}
We apply Lemma~\ref{lem:graph-differentiation} to graph sums of the form considered in~\cite[Theorem~4.4 and~Sect.~6]{GJR18P}. The vertices have labels $0$ and $\infty$, and a generalized $R$-matrix $\widehat R$ acts at the flags.
Write $\mathcal F_{g,n}$ for the integral of the normalized graph sum over $\M_{g,n}$ with the indicated insertions.

For a generator $S\ne L$, suppose that $\partial_S$ fixes the vertex contributions, including the forgotten tails, and that at each flag $f$ with signed argument $z_f$,
\begin{equation}\label{eq:R_PDE}
 \partial_S\widehat R_f(z_f)=\widehat R_f(z_f)\A_S(z_f).
\end{equation}
For an edge with flags $f_i=(v_i,e)$ and $z_i=z_{f_i}$, the edge contribution of~\cite[Sect.~4.2]{GJR18P} is
\begin{equation}\label{eq:V_diff}
 \mathcal V_e(z_1,z_2)=
 \frac{\sum_\alpha\widehat R_{f_1}(z_1)\be_\alpha\otimes
                    \widehat R_{f_2}(z_2)\be^\alpha
       -\delta_{v_1,v_2}\sum_\alpha e_\alpha\otimes e^\alpha}
      {z_1+z_2}.
\end{equation}
Here $\{\be^\alpha\}$ is dual to $\{\be_\alpha\}$, and $\sum_\alpha e_\alpha\otimes e^\alpha$ is the inverse pairing in normalized idempotent coordinates. The factor $\delta_{v_1,v_2}$ is $1$ if both vertices have label $0$ and $0$ otherwise.

\begin{theorem}[Holomorphic anomaly equation]
For $g\ge2$ and $S$ as above,
\begin{equation}\label{eq:HAE_Theorem}
{\partial_S\mathcal F_{g,0}
 =\frac{1}{2}\mathcal F_{g-1,2}(\mathcal B_S)
  +\frac{1}{2}\sum_{g_1+g_2=g}^{\rm stable}
    (\mathcal F_{g_1,1}\otimes\mathcal F_{g_2,1})(\mathcal B_S).}
\end{equation}
For $2g-2+n>0$, keep the $n$ markings in the first term when $g\ge1$ and distribute them over the ordered stable splittings in the second. Add the sum over replacements of one insertion $v$ by $\A_S(z_f)v$.
\end{theorem}
\begin{proof}
By Lemma~\ref{lem:graph-differentiation}, a cut inserts $\mathcal B_S(z_1,z_2)$ at the two new markings with the original flag arguments. Integrating the gluing pushforward gives the first term for a nonseparating cut and the second for a separating cut. Conversely, gluing the ordered markings recovers an oriented edge, giving the factor $1/2$. The same argument with the leg terms of the lemma gives the marked formula.
\end{proof}

\subsection{The generalized R-matrix action on localization graphs}
For $\bullet=\CY$ or $\LG$, Theorem~\ref{thm:stable-graph-localization} gives the graph sum for the full localization theory.
In the plus normalization, {applying Givental--Teleman reconstruction to the $\t$-twisted theory at each $0$-vertex} gives a generalized $R$-matrix action of the form described in the combinatorial structure theorem for the extended quintic~\cite[Theorem~4.4]{GJR18P}. At each flag $f$ we set
\[
 \widehat R_f(z_f)=
 \begin{cases}
  R^\bullet(z_f)^*, & f\text{ over }0,\quad z_f=-\bar\psi_f,\\[3pt]
  \mathscr S_\delta^\bullet, & f\text{ over }\infty,\quad z_f=z_\delta.
 \end{cases}
\]
Here $\delta$ is the contact order of $f$ over $\infty$. In the flat basis, $\mathscr S_\delta^\bullet(\e_i^\bullet)=\mathscr S_{\delta,i}^\bullet$ in the notation of Proposition~\ref{cor:S_matrix_corresp}. The CY flag weight $q^{\delta/5}$ is part of the effective vertex $\widehat\Omega^{\CY,\eff}$ of Theorem~\ref{thm:stable-graph-localization}.
{Here $\mathcal F_{g,n}$ uses the primary insertions $\be_i^\bullet$ and the normalization $(L^\bullet/I_0^\bullet)^{2g-2+n}$. For $g\ge2$, $P_g$ is the constant term in $\t$ of $\mathcal F_{g,0}$ by the proof of Corollary~\ref{cor:common-graph-polynomial}.}

\begin{lemma}\label{lem:QDE_solutions}
For every generator $S\ne L$, the vertex contributions are independent of $S$ and $\widehat R_f$ satisfies~\eqref{eq:R_PDE} at every flag.
\end{lemma}
\begin{proof}
At $0$, the normalized idempotent weights and the forgotten legs are fixed by~\eqref{eq:common-unit-row}. Only $\Kcal(z)$ depends on $S$ in~\eqref{eq:normalized-R-birkhoff}.
At $\infty$, Proposition~\ref{prop:effective-vertices} gives the same independence for the vertex with its $J$-tails. The $u$-derivatives of $\mathscr S_{\delta,\bar 0}$ in~\eqref{eq:special-S-birkhoff} involve no generator other than $L$, and $\partial_S$ fixes the scalar factors in~\eqref{eq:special-S-common}. Thus in both expansions $\partial_S$ acts only on $\Kcal$, giving~\eqref{eq:R_PDE}.
\end{proof}

\begin{proposition}\label{prop:extra-kernels}
For $S\in\{\QQ,\PP,\tQ,\tP\}$, the kernel is independent of $z,w$ and has the form
\[
 \mathcal B_S=
 c_S\t(\be_0\otimes\be_1+\be_1\otimes\be_0)
 +d_S\t^2\be_0\otimes\be_0,\qquad c_S,d_S\in\mathscr R.
\]
Moreover, $\A_S(z)\be_0=0$ and $\A_S(z)\be_1\in\t\mathscr R\,\be_0$.
\end{proposition}
\begin{proof}
Give $\t,z$ degree one and $\mathscr R$ degree zero. By~\eqref{QDEmatrix}, $(A_u)_{ij}$ has degree $j+1-i$. The recursion in Lemma~\ref{lem:normalized-birkhoff-matrix} gives $\deg\Kcal_{ij}=j-i$ for each nonzero entry. At $\t=0$ we have $A_u=\Lambda$, so the same recursion uses only the basic generators, which are closed under $d/du$ by Lemma~\ref{lem:diff_closure}. Hence $(\A_S)_{ij}$ is homogeneous of degree $j-i$ and divisible by $\t$. This proves the assertion about the legs.

The last column of $\Kcal$ is independent of $S$ by the proof of Lemma~\ref{lem:birkhoff-pairing}. Hence $\A_S(z)\be_4=0$, so the last term of
\[
 \eta^{-1}=\tfrac15\bigg(\sum_{i=0}^3\be_i\otimes\be_{3-i}
                       -\t^{-5}\be_4\otimes\be_4\bigg)
\]
drops out of $\A_S(z)\eta^{-1}$. Its remaining $(i,j)$-entries have degree $3-i-j$ and are divisible by $\t$. Only the $(0,0)$-entry could contain a term in $\t z^2$. This entry is odd in $z$ by Lemma~\ref{lem:graph-differentiation}, so no such term occurs. Hence $\A_S(z)\eta^{-1}$ is at most linear in $z$. Its constant term is skew-symmetric and its linear coefficient is symmetric, so the latter is exactly $\mathcal B_S$. The degrees give the stated form.
\end{proof}

\subsection{Proof of Independence}

\begin{theorem}\label{thm:ordinary-extra-independence}
For $g\ge2$, the common graph polynomial $P_g$ satisfies
\[
 \partial_{\QQ}P_g=\partial_{\PP}P_g=\partial_{\tQ}P_g=\partial_{\tP}P_g=0.
\]
In particular, $P_g\in\mathbb Q[\X_1,\X_2,\X_3,\Y_1,L]$.
\end{theorem}

\begin{proof}
Put $\mathscr R_0=\mathbb Q[L,\X_1,\X_2,\X_3,\Y_1]$. For $2g-2+n>0$ and $i_a\in\{0,1\}$, write
\[
 F=\mathcal F_{g,n}(\be_{i_1},\ldots,\be_{i_n})\in\mathscr R((\t))
\]
for the normalized CY graph sum before evaluation. As in Sect.~\ref{sec:graphwise-polynomial}, we use Theorem~\ref{thm:twisted-polynomial} for legs over $0$ and~\eqref{eq:special-S-common} for legs over $\infty$, counting their contacts in $\mu$.

We prove that $F$ is regular at $\t=0$ and $[\t^0]F\in\mathscr R_0$ by lexicographic induction on $(3g-3+n,\sum_a i_a)$.
In the marked form of~\eqref{eq:HAE_Theorem}, the new markings over $\infty$ carry their original contacts $\delta$ and weights $q^{\delta/5}$. Summing over cuts gives full marked graph sums or products of two such sums, of total dimension $3g-3+n-1$.
By Proposition~\ref{prop:extra-kernels}, every cut carries a factor $\t$ and inserts only $\be_0,\be_1$. A nonzero leg term replaces $\be_1$ by a multiple of $\t\be_0$, lowering $\sum_a i_a$. There are no terms for $(g,n)=(0,3)$ with all $i_a=0$. Induction therefore gives

\[
 \partial_S F\in\t\mathscr R[[\t]]
 \qquad\text{for }S\in\{\QQ,\PP,\tQ,\tP\}.
\]
Hence all four derivatives annihilate $[\t^j]F$ for $j\le0$, so these coefficients lie in $\mathscr R_0$.

By~\eqref{eq:bipartite-sum} and $I_0^{\CY,+}=I_0^\CY$,
\[
 \operatorname{ev}_{\CY}(F)
 =(L^\CY)^{2g-2+n}\int_{\M_{g,n}}
 F^{\CY,\t}_{g,n}(\be_{i_1}^\CY,\ldots,\be_{i_n}^\CY).
\]
The right-hand side is regular at $\t=0$ by Theorem~\ref{thm:stable-graph-localization} and the regularity of $\be_0^\CY,\be_1^\CY$. Thus the coefficients of negative powers of $\t$ vanish under $\operatorname{ev}_{\CY}$.

Finally, $\operatorname{ev}_{\CY}$ is injective on $\mathscr R_0$ by Movasati~\cite[Theorems~2 and~3, Sect.~12]{Mo11}. Indeed, with our $q=(5\psi)^{-5}$, write $x_{21}=T x_{11}$. Then $\psi x_{11}$ is proportional to $I_0$, $2\pi i DT=I_{1,1}$, and only $T'$ and $T''$ occur in his formulas after cancellation. By Definition~\ref{def:generators}, his seven algebraically independent functions $t_0,\ldots,t_6$ are therefore algebraic over $\mathbb C(L,I_0,I_{1,1},\X_1,\X_2,\X_3,\Y_1)$, whose seven generators must be algebraically independent.

Thus $[\t^j]F=0$ in $\mathscr R_0$ for $j<0$. This completes the induction. Taking $n=0$ gives $P_g=[\t^0]\mathcal F_{g,0}\in\mathscr R_0$ by Corollary~\ref{cor:common-graph-polynomial}.
\end{proof}

\begin{proof}[Proof of Theorem~\ref{mainthm} and Theorem~\ref{mainthm1}\textup{(IV)}]
By Theorem~\ref{thm:lgcy-graph-contraction}, each graph contributes the same polynomial on both sides.
By Corollary~\ref{cor:common-graph-polynomial}, the normalized CY and LG potentials are evaluations of $P_g$, the constant term in $\t$ of the sum of these polynomials.
Theorem~\ref{thm:ordinary-extra-independence} gives $P_g\in\mathbb Q[\X_1,\X_2,\X_3,\Y_1,L]$, as required.
\end{proof}

{The normalized CY potential has a homogeneous representative of degree $3g-3$ that specializes to $P_g$ at $Z=L^5$~\cite[Theorem~1.4 and Remark~1.3]{GJR18P} (see also the $3g-3$ bound for the holomorphic ambiguity in the BCOV Feynman rule~\cite[Sect.~0.2 and Theorem~3]{CGL26}).}

\raggedbottom

\end{document}